\documentclass[11pt,letterpaper,reqno]{amsart}
\IfFileExists{latexml.sty}{\usepackage{latexml}}{}
\providecommand{\iflatexml}{\iffalse}
\iflatexml
  \usepackage{amssymb,mathtools,mathrsfs,array,booktabs,longtable,graphicx}
  \providecommand{\Needspace}[1]{}
\else
\usepackage[T1]{fontenc}
\usepackage[margin=1in]{geometry}
\usepackage{amssymb,mathtools}
\IfFileExists{mathtime.sty}{\usepackage{mathtime}}{\usepackage{mathptmx}}
\usepackage[expansion=false]{microtype}
\usepackage{array,booktabs,longtable,needspace}
\DeclareFontFamily{OMS}{NVcal}{}
\DeclareFontShape{OMS}{NVcal}{m}{n}{<->cmsy10}{}
\DeclareSymbolFont{NVcalligraphic}{OMS}{NVcal}{m}{n}
\AtBeginDocument{\DeclareFontShape{U}{euf}{m}{n}{<->eufm10}{}}
\DeclareSymbolFontAlphabet{\mathcal}{NVcalligraphic}
\input glyphtounicode.tex
\InputIfFileExists{nv-published-symbols.tex}{}{}
\usepackage{mathrsfs}
\usepackage{tikz}
\usetikzlibrary{arrows.meta,calc}
\definecolor{winInk}{HTML}{18303A}
\definecolor{winTeal}{HTML}{227568}
\definecolor{winPale}{HTML}{E2F1ED}
\definecolor{winInner}{HTML}{B9DDD4}
\definecolor{winRust}{HTML}{9F4F2D}
\definecolor{winBand}{HTML}{F3D5C5}
\definecolor{winRule}{HTML}{CCDCD8}
\tikzset{annular figure/.style={color=winInk,>=Latex,line cap=round,line join=round,font=\small}}
\fi
\usepackage{float}
\usepackage[hidelinks,hypertexnames=false]{hyperref}
\newcommand{\R}{\mathbb R}
\newcommand{\indicator}{\mathbf{1}}
\newcommand{\av}{\mathop{\mathrm{avg}}\nolimits}
\newcommand{\graphheight}{\mathfrak t_{\mathcal T}}
\newcommand{\stopgraph}{\mathfrak r}
\newcommand{\stopgraphtau}{\mathfrak r_\tau}
\newcommand{\chordplane}{\mathcal L_{\mathrm{ch}}}
\newcommand{\pinch}[2]{#2\dot\vartheta(#1,#2)}
\newtheorem{theorem}{Theorem}[section]
\newtheorem{proposition}[theorem]{Proposition}
\newtheorem{lemma}[theorem]{Lemma}

\theoremstyle{definition}
\newtheorem{definition}[theorem]{Definition}
\theoremstyle{remark}
\newtheorem{remark}[theorem]{Remark}
\newtheorem*{remark*}{Remark}
\allowdisplaybreaks[1]
\numberwithin{equation}{section}
\title[$W^{2,1}$ estimate for stationary harmonic maps]{$W^{2,1}$ estimate for stationary harmonic maps}
\author{Zhiyuan Dai}
\address{School of Mathematical Sciences, Zhejiang University, Hangzhou 310058, China}
\email{12635038@zju.edu.cn}
\email{zydai2026@outlook.com}

\author{Huaijie Wang}
\address{School of Mathematical Sciences, Peking University, Beijing 100871, China}
\email{huaijie\_wang@163.com}

\author{Wei Wang}
\address{School of Mathematical Sciences, Peking University, Beijing 100871, China}
\email{wwmath166@outlook.com}
\email{2201110024@stu.pku.edu.cn}

\hypersetup{pdftitle={W2,1 estimate for stationary harmonic maps},
  pdfauthor={Zhiyuan Dai, Huaijie Wang, Wei Wang}}
\begin{document}
\begin{abstract}
We prove a uniform interior \(L^1\) bound for the Hessian of
stationary harmonic maps into any closed Riemannian manifold in
Euclidean domain dimensions \(m\ge3\). The main estimate
controls a sum of square roots of shell energies on a 
codimension-two annular region. It combines decay for the
tangential energy from the stress identity with an angular estimate
on circles whose centers and planes vary with scale. A covering
by annular regions and balls of smaller normalized energy then gives
the bound on the full interior ball.
\end{abstract}
\maketitle

\section{Introduction}\label{sec:problem}

\subsection{Defect measures, energy quantization, and the Hessian estimate}

Let \(N\) be a closed smooth Riemannian manifold with a fixed
isometric embedding into \(\R^Q\), where \(Q\) is the embedding
dimension. The domain dimension is \(m\). We use \(\mathrm{d}X\)
for Euclidean volume.

\begin{definition}\label{def:stationary-map}
Let \(\Omega\subset\R^m\) be open. A map \(u\in W^{1,2}(\Omega,N)\)
is \emph{weakly harmonic} if it is critical for the Dirichlet energy
under target variations. It is \emph{stationary harmonic} if it is
also critical under compactly supported smooth domain variations.
The two variational equations are
\begin{equation}\label{eq:harmonic-and-stationary}
 \begin{split}
 \Delta u &= A(u)(\nabla u,\nabla u),\\
 0 &= \int_\Omega
     \left(\langle\partial_i u,\partial_j u\rangle
              -\tfrac12|\nabla u|^2\delta_{ij}\right)
       \partial_iY_j\,\mathrm{d}X
       \qquad \bigl(Y\in C_c^\infty(\Omega,\R^m)\bigr).
 \end{split}
\end{equation}
 For tangent vectors \(V,W\) to \(N\), the form
\(A(V,W)=(D_VW)^\perp\) is the normal component of the ambient
derivative of a tangent extension of \(W\). The first equation
holds in distributions, and repeated indices are summed.
\end{definition}

Lin's blow-up analysis \cite{Lin} describes the loss of energy
in bounded-energy sequences of stationary harmonic maps.

\begin{definition}\label{def:defect-measure}
For a bounded-energy sequence \(u_j\rightharpoonup u\) in \(W^{1,2}_{\mathrm{loc}}\),
the \emph{defect measure} is the nonnegative Radon measure \(\nu\) determined,
after taking a subsequence, by
\[
 |\nabla u_j|^2\,\mathrm{d}X\rightharpoonup
 |\nabla u|^2\,\mathrm{d}X+\nu .
\]
\end{definition}

Lin's compactness theorem gives \(\nu=e\,\mathcal H^{m-2}\lfloor S\),
where \(\mathcal H^k\) denotes \(k\)-dimensional Hausdorff measure,
\(S\) is a rectifiable concentration set, and \(e\) is the \emph{defect density} \cite{Lin}. The \emph{energy identity} represents \(e(x)\) for
\(\mathcal H^{m-2}\)-almost every \(x\in S\) as
\[
 e(x)=\sum_{\ell=1}^{k(x)}\int_{S^2}|\nabla\omega_{x,\ell}|^2 ,
\]
where the \(\omega_{x,\ell}:S^2\to N\) are nonconstant harmonic spheres
arising from the sequence.

In dimension two, Sacks and Uhlenbeck developed the theory of
harmonic spheres, and Jost and Parker analyzed bubbling for
sequences of harmonic maps from surfaces
\cite{SacksUhlenbeck,Jost1991,Parker}. For the harmonic map heat
flow, Qing proved the energy identity at singularities for sphere
targets \cite{Qing1995}. Lin and Wang established the identity at
finite singular times for general closed targets
\cite{LinWangHeat1998}. Qing and Tian proved bubble-tree convergence
for sequences with uniformly bounded \(L^2\) tension fields and
applied it to bubbling at infinite time \cite{QingTian1997}.
For approximate harmonic maps from surfaces, Ding and Tian proved
the energy identity under a uniform \(L^2\) bound on the tension
fields and applied it to finite-time bubbling of the heat flow
\cite{DingTian1995}. Under a uniform \(L^p\) bound for any fixed
\(p>1\), Lin and Wang obtained the energy identity and no-neck
convergence for sphere targets \cite{LinWangSpheresII}.
Wang, Wei, and Zhang established the same conclusions for
general closed targets \cite{WangWeiZhang2017}.

In higher dimensions, Lin-Wang's parabolic work
established energy quantization for the density of the limiting
varifold associated with suitable weak flows \cite{LinWangSpheresIII}.
Lin and Rivi\`ere showed that an interior
\(W^{2,1}\) estimate implies the energy identity, by pairing
\(L^{2,1}\) control of the gradient on transverse slices with
small \(L^{2,\infty}\) neck norms. They obtained the requisite
Hessian bound for sphere targets \cite{LinRiv}. In his 2002 ICM
lecture, Rivi\`ere emphasized the role of the uniform \(W^{2,1}\) bound
in higher-dimensional quantization and raised its extension to
general targets \cite{RiviereICM}. The endpoint
difficulty is that the harmonic map equation only gives
\(\Delta u\in L^1\), where Calder\'on--Zygmund estimates are of weak
type \((1,1)\) \cite{CZ,Stein}. In the sphere case the conservation
laws of \cite{HeleinSpheres,Evans} and the div--curl estimate of
\cite{CLMS} give the stronger Hardy-space control used in
\cite{LinRiv}. For related endpoint estimates
in dimension two and for closed homogeneous targets, see
\cite{LS,HeleinSym,ZhangZhu}.

Naber and Valtorta proved the energy identity for general closed
targets through an annular energy estimate
\cite{NV}. We establish the interior
\(W^{2,1}\) estimate for general closed targets.

\Needspace{7\baselineskip}
\begin{theorem}\label{thm:main}
Let \(m\ge3\), let \(N\subset\R^Q\) be a closed isometrically embedded
Riemannian manifold, and let \(a\in\R^m\), \(R>0\).
If \(u\in W^{1,2}(B_{2R}(a),N)\) is stationary harmonic and
\[
 R^{2-m}\int_{B_{2R}(a)}|\nabla u|^2\,\mathrm{d}X\le\Lambda,
\]
then
\[
 u\in W^{2,1}(B_R(a),\R^Q),\qquad
 R^{2-m}\int_{B_R(a)}|\nabla^2u|\,\mathrm{d}X\le C(m,N,\Lambda).
\]
\end{theorem}

\subsection{The annular analysis}\label{subsec:annular-precedents}

Quantitative stratification and cone splitting locate scales and points
where symmetry improves. Rectifiable coverings and neck estimates
extend these methods from harmonic maps to related problems in
geometric analysis \cite{CheegerNaberRicci,CheegerNaber,NVrr,CheegerJiangNaber,JiangNaber}.

For stationary Yang--Mills connections, Naber and Valtorta
\cite{NVYM} cover the domain by annular and bubble regions whose
radii satisfy \(\sum_a r_a^{m-4}+\sum_b r_b^{m-4}\le C\).
On the annuli they construct harmonic \(\epsilon\)-gauges
\(\Delta_A V^a=0\). A Green potential defines a distance function
\(b\), and superconvexity gives an integral bound in logarithmic
scale for the gauge derivatives on its level sets. Where the
sections form an almost orthonormal frame, the curvature commutator
converts these estimates into curvature bounds. The exponent
\(m-4\) in the covering estimate is precisely the scaling exponent
of \(\int|\nabla_A^2F_A|\). This yields the global Hessian estimate. A quantitative bubble tree also gives the energy identity.

For stationary harmonic maps, Naber and Valtorta \cite{NV} retain
the annulus--bubble decomposition. In codimension two, the analogous
gauges can decay logarithmically to zero, and superconvexity for the
full energy fails. The logarithmic transverse Green function helps
explain this change from codimension four. The authors estimate the
three directional energies separately. The circle Poincar\'e inequality gives
angular superconvexity, a logarithmically improved estimate controls
the tangential energy, and a domain variation bounds the radial
energy. Small energy on the annuli and the bubble analysis on
transverse slices then give the energy identity.

We retain the reference center submanifold, stopping radii, heat-energy
pinching, and directional splitting of \cite{NV}. The Hessian
estimate requires summing the square roots of the shell energies.
We select centers by a first moment and control their motion by
pinching. On each fixed tangent plane, two integrations of the same
stationarity identity give tangential decay and recover the full
shell energy. The rest of the introduction explains these estimates
and how the covering argument extends them to the whole ball.

\subsection{Geometry of the annulus}\label{subsec:intro-geometry}

Set \(d=m-2\). The \emph{reference plane} \(L_{\mathcal A}\) gives the
orthogonal splitting \(\R^m=L_{\mathcal A}\oplus L_{\mathcal A}^{\perp}
\simeq\R^d\times\R^2\). Write \(X=(y,z)\), with
\(\pi_\parallel X=y\) and \(\pi_\perp X=z\). The
\emph{reference center submanifold} \(\mathcal T\) is the graph of a
Lipschitz map \(\graphheight:B_4^d\to\R^2\). Its point on the
\emph{vertical fiber} \(\{y\}\times\R^2\) is
\(a_y=(y,\graphheight(y))\). Lemma~\ref{lem:cap-graph} constructs this
graph from nearby centers of high energy.

For the cutoff kernel \(\rho_s\) of Definition~\ref{def:heat-pinching},
the \emph{heat-mollified energy} is
\(\vartheta(a,s)=s^2\int\rho_s(X-a)|\nabla u|^2\,\mathrm dX\).
Its logarithmic scale derivative \(s\partial_s\vartheta(a,s)\) is
the \emph{energy pinching}. Fix the annular smallness parameter \(\delta\). At \(a_y\), the \emph{stopping radius}
\(\stopgraph(y)=\mathfrak r_{a_y}\) is the lower endpoint of the
scales on which the annular data require
\(s\partial_s\vartheta(a_y,s)\le\delta\). The energy has a fixed
positive lower bound at the stopping radius
(Definition~\ref{def:annular-data}).

The \emph{vertical depth} \(\mathcal D(X)=|z-\graphheight(y)|\) measures the
position of \(X\) within its fiber. The radius \(\stopgraph(y)\)
marks the end of the pinching information at the center of that
fiber. For \(0<\eta_*\le1\), we estimate the Hessian on
\[
 \mathcal A_{\eta_*}^{\mathrm{vert}}
   =B_1\cap\{\mathcal D>0,\ \mathcal D\ge\eta_*\stopgraph(y)\}.
\]
This is the part of the ball outside the vertical \emph{stopped core}, with
the centers excluded. On it the pointwise estimate \eqref{jet:shell}
gives \(|\nabla^2u|\le C\mathcal D^{-2}\).

\begin{figure}[htbp]
\centering
\iflatexml
\includegraphics[width=\linewidth]{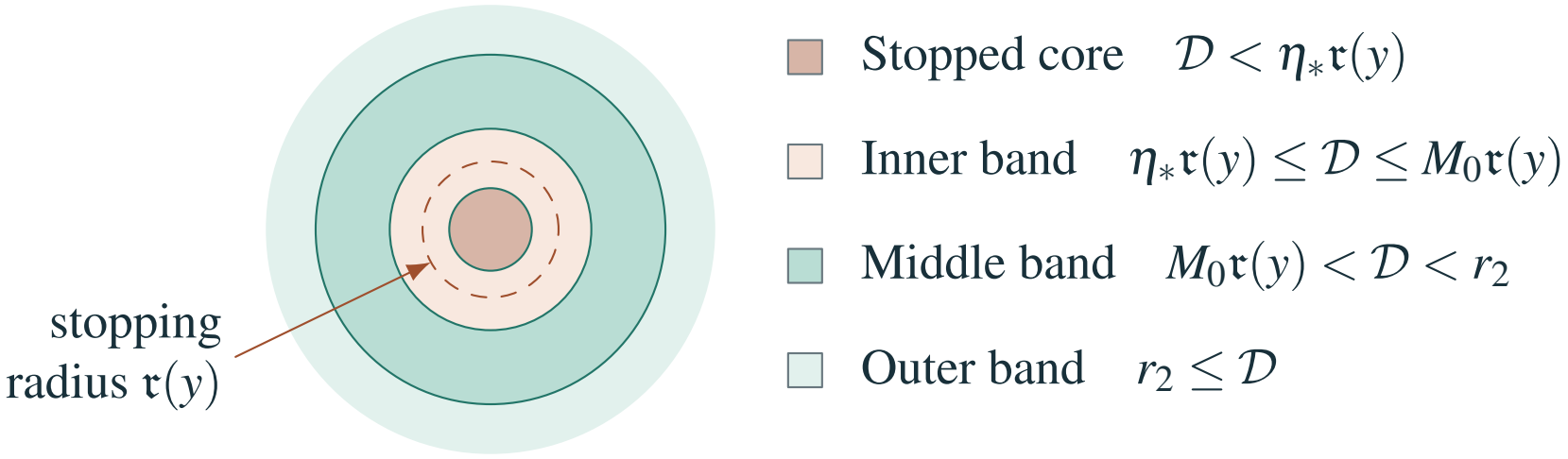}%
\else
\begin{tikzpicture}[annular figure,x=.85cm,y=.85cm,font=\small,line cap=round,line join=round]
 \fill[winPale] (0,0) circle[radius=1.85];
 \fill[winInner] (0,0) circle[radius=1.44];
 \fill[winBand!55!white] (0,0) circle[radius=.83];
 \fill[winRust!42!white] (0,0) circle[radius=.34];
 \draw[winTeal] (0,0) circle[radius=1.44];
 \draw[winTeal] (0,0) circle[radius=.83];
 \draw[winTeal] (0,0) circle[radius=.34];
 \draw[winRust,dashed] (0,0) circle[radius=.56];
 \draw[->,thin,winRust] (-2.1,-1.05) -- (-.49,-.27);
 \node[anchor=east,align=right] at (-2.05,-1.05) {stopping\\radius \(\mathfrak r(y)\)};
\foreach \p/\shade/\band/\threshold in {
  1.28/winRust!42!white/{Stopped core}/{\mathcal D<\eta_*\mathfrak r(y)},
  .42/winBand!55!white/{Inner band}/{\eta_*\mathfrak r(y)\le\mathcal D\le M_0\mathfrak r(y)},
  -.44/winInner/{Middle band}/{M_0\mathfrak r(y)<\mathcal D<r_2},
  -1.30/winPale/{Outer band}/{r_2\le\mathcal D}
} {
  \filldraw[fill=\shade,draw=winInk!65]
    (2.45,\p) rectangle ++(.28,.28);
  \node[anchor=west,inner sep=1pt] at (3.0,{\p+.14})
    {\band\quad\(\threshold\)};
}
\end{tikzpicture}
\fi
\caption{A two-dimensional vertical fiber over \(y\) normal to \(L_{\mathcal A}\)}
\label{fig:shell-decomposition}
\end{figure}

Fix a large dyadic \emph{scale ratio} \(B>1\), a top scale \(r_0\), and a
large stopping multiple \(M_0\). The scales are \(r_j=B^{-j}r_0\),
\(j\ge0\). Within \(\mathcal A_{\eta_*}^{\mathrm{vert}}\), the \emph{inner
band} has depth \(\mathcal D\le M_0\stopgraph(y)\). The \emph{middle band} has
\(M_0\stopgraph(y)<\mathcal D<r_2=r_0/B^2\). The \emph{outer band} consists
of the remaining depths, where \(\mathcal D>M_0\stopgraph(y)\) and
\(\mathcal D\ge r_2\). The inner-band integral on each fiber is bounded
by \(C\log(M_0/\eta_*)\) by polar integration. The outer-band depth
is bounded below by the fixed radius \(r_2\). The middle band can
extend over arbitrarily many scales and requires an estimate that
is uniform in their number. Figure~\ref{fig:shell-decomposition}
shows the bands on a fiber where all three occur.

\begin{figure}[htbp]
\centering
\iflatexml
\includegraphics[width=\linewidth]{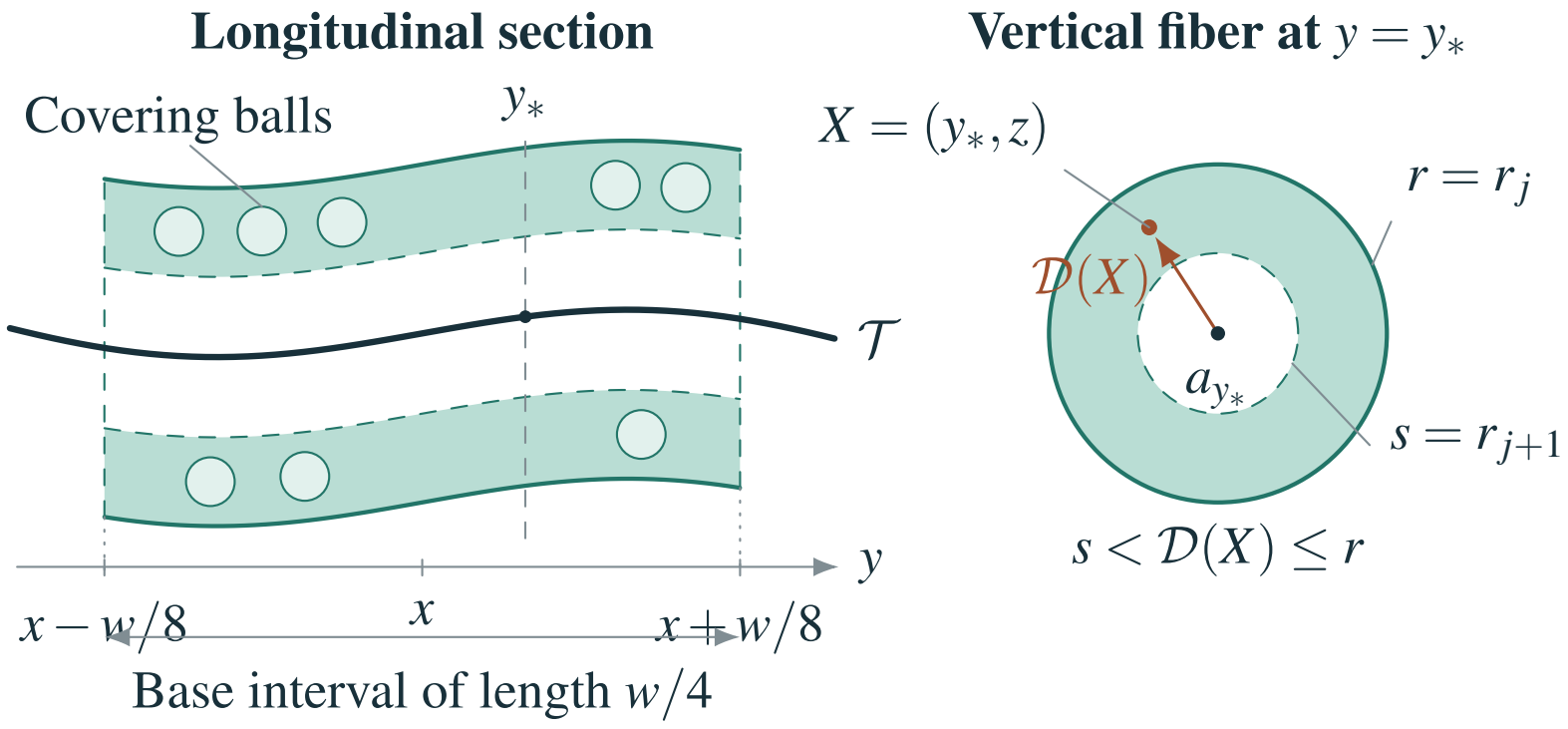}%
\else
\begin{tikzpicture}[annular figure,
  x=.95cm,y=.95cm,font=\small,variable=\u,
  line cap=round,line join=round,
  shell/.style={fill=winInner},
  outer/.style={draw=winTeal,thick},
  inner/.style={draw=winTeal,dashed},
  guide/.style={draw=winInk!55,thin},
  declare function={g(\u)=.23*sin(55*\u)-.042*\u;}
]
\def\outerrad{1.18}
\def\innerrad{.56}
\def\halfbase{2.22}
\def\fiber{.72}

% Longitudinal section
\node[font=\small\bfseries] at (0,2.08) {Longitudinal section};

\foreach \side in {1,-1} {
  \path[shell]
    plot[domain=-\halfbase:\halfbase,samples=60]
      (\u,{g(\u)+\side*\outerrad})
    -- plot[domain=\halfbase:-\halfbase,samples=60]
      (\u,{g(\u)+\side*\innerrad}) -- cycle;
  \draw[outer] plot[domain=-\halfbase:\halfbase,samples=60]
      (\u,{g(\u)+\side*\outerrad});
  \draw[inner] plot[domain=-\halfbase:\halfbase,samples=60]
      (\u,{g(\u)+\side*\innerrad});
}

\foreach \edge in {-\halfbase,\halfbase} {
  \draw[inner] (\edge,{g(\edge)-\outerrad})
    -- (\edge,{g(\edge)+\outerrad});
  \draw[guide,dotted] (\edge,{g(\edge)-\outerrad}) -- (\edge,-1.66);
}

\draw[guide,dashed] (\fiber,-1.43) -- (\fiber,1.34)
  node[above] {\(y_*\)};
\draw[very thick] plot[domain=-2.88:2.88,samples=60] (\u,{g(\u)})
  node[right] {\(\mathcal T\)};
\fill (\fiber,{g(\fiber)}) circle[radius=1.2pt];

% Representative sections of covering balls
\foreach \u/\side in {-1.70/1,-1.12/1,-.56/1,1.35/1,1.84/1,
                       -1.48/-1,-.82/-1,1.53/-1} {
  \filldraw[fill=winPale,draw=winTeal]
    (\u,{g(\u)+\side*(\innerrad+\outerrad)/2}) circle[radius=.17];
}
\node at (-1.70,1.49) {Covering balls};
\draw[guide] (-1.62,1.31)
  -- (-1.12,{g(-1.12)+(\innerrad+\outerrad)/2+.17});

\draw[->,guide] (-2.83,-1.63) -- (2.91,-1.63) node[right] {\(y\)};
\foreach \u/\marktext in {-\halfbase/{x-w/8},0/x,\halfbase/{x+w/8}} {
  \draw[guide] (\u,-1.58) -- (\u,-1.69)
    node[below=1pt] {\(\marktext\)};
}
\draw[<->,guide] (-\halfbase,-2.12) -- (\halfbase,-2.12)
  node[midway,below=2pt] {Base interval of length \(w/4\)};

% Two-dimensional vertical fiber at y_*
\begin{scope}[xshift=5.28cm]
  \node[font=\small\bfseries] at (0,2.08) {Vertical fiber at \(y=y_*\)};
  \path[shell,even odd rule]
    (0,0) circle[radius=\outerrad] (0,0) circle[radius=\innerrad];
  \draw[outer] (0,0) circle[radius=\outerrad];
  \draw[inner] (0,0) circle[radius=\innerrad];

  \coordinate (X) at (-.48,.74);
  \draw[->,winRust,semithick,shorten >=2pt]
    (0,0) -- (X) node[midway,left=2pt] {\(\mathcal{D}(X)\)};
  \fill (0,0) circle[radius=1.35pt]
    node[below=3pt] {\(a_{y_*}\)};
  \fill[winRust] (X) circle[radius=1.5pt];
  \draw[guide] (-1.07,1.14) -- (X)
    node[pos=0,above left=-1pt] {\(X=(y_*,z)\)};
  \draw[guide] (24:\outerrad) -- (1.21,.78)
    node[above right=-1pt] {\(r=r_j\)};
  \draw[guide] (-22:\innerrad) -- (1.06,-.78)
    node[right] {\(s=r_{j+1}\)};
  \node at (0,-1.51) {\(s<\mathcal{D}(X)\le r\)};
\end{scope}
\end{tikzpicture}
\fi
\caption{The true shell \(\mathcal S_j(x)\) for \(d=1\).
The shaded region is formed by stacking annuli along the base interval
\(x+(-w/8,w/8)\), where \(r=r_j\), \(s=r/B\), and \(w=\mathsf{L}r\).
Each annulus is centered at the point \(a_y\) of the reference graph
\(\mathcal T\). The small circles mark representative sections of
covering balls of radius comparable to \(r_j\).}
\label{fig:true-shell-geometry}
\end{figure}

At \emph{scale} \(r=r_j\), write \(s=r_{j+1}=r/B\) and \(w=\mathsf L r\)
with width factor \(\mathsf L\ge1\). A \emph{true shell}
\(\mathcal S_j(x)\) consists of points with \(s<\mathcal D(X)\le r\)
above the cube \(x+(-w/8,w/8)^d\), intersected with the chart and
the domain. It is a region on which we estimate the energy and place
regular covering balls of radius comparable to \(r_j\). See Figure~\ref{fig:true-shell-geometry}.

\begin{figure}[htbp]
\centering
\iflatexml
\includegraphics[width=\linewidth]{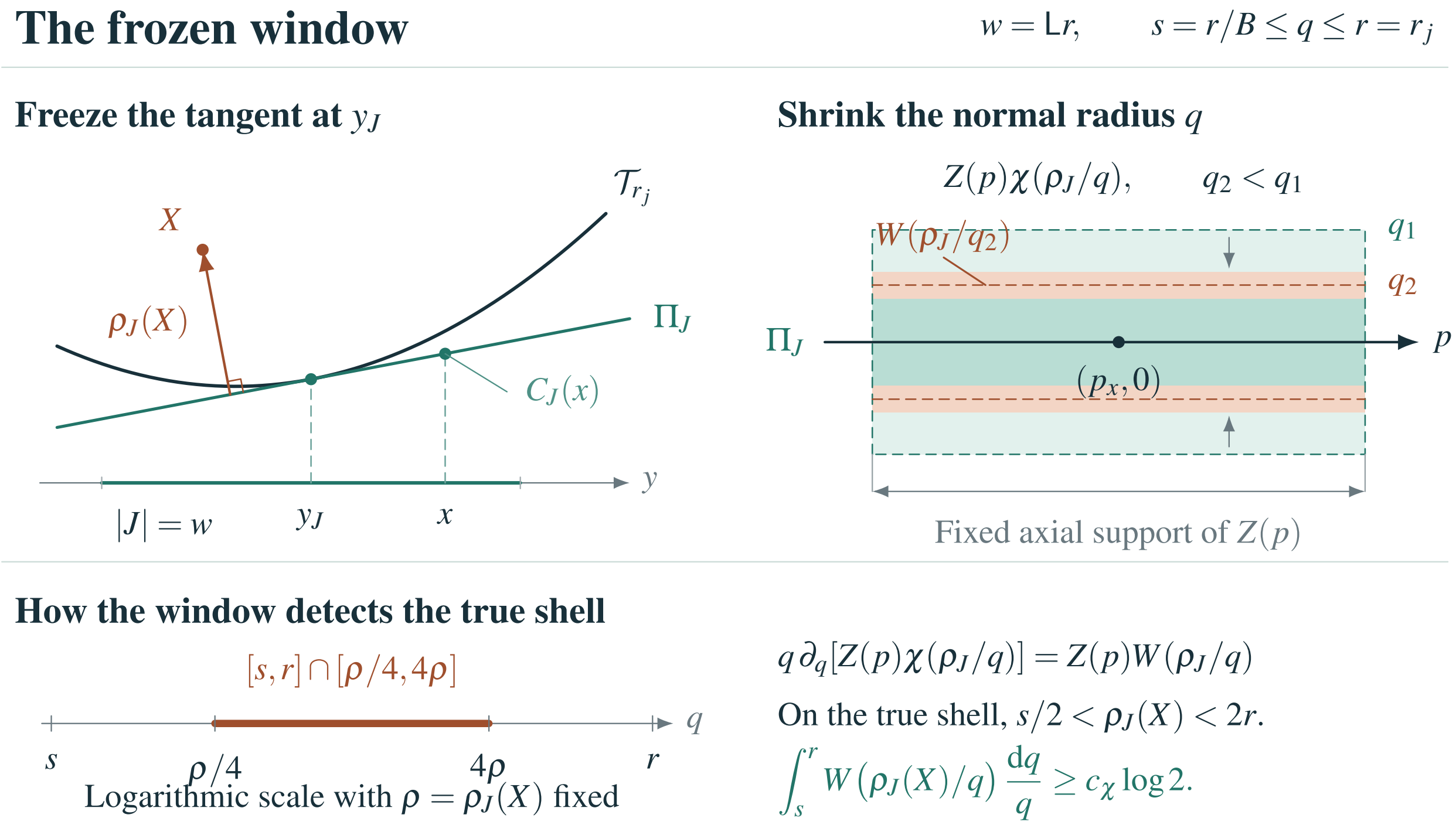}%
\else
\resizebox{\linewidth}{!}{%
\begin{tikzpicture}[annular figure,
  font=\small,
  line cap=round,
  line join=round,
  >=Latex,
  heading/.style={anchor=west,font=\normalsize\bfseries},
  guide/.style={densely dashed,line width=.45pt}
]
\color{winInk}

% Title
\node[anchor=west,font=\Large\bfseries] at (0,8.25)
  {The frozen window};
\node[anchor=east] at (15.2,8.25)
  {$w=\mathsf L r,\qquad s=r/B\le q\le r=r_j$};
\draw[winRule] (0,7.83) -- (15.2,7.83);

% Left panel: choose the tangent over the center of J.
\node[heading] at (0,7.30) {Freeze the tangent at \(y_J\)};

\begin{scope}[yshift=8mm]
  \coordinate (TangentPoint) at (3.25,3.75);
  \coordinate (CutoffCenter) at (4.66,4.0179);
  \coordinate (Foot) at (2.40,3.5885);
  \coordinate (TangentEnd) at (6.60,4.3865);
  \coordinate (Sample) at ($(Foot)!1.55cm!90:(TangentEnd)$);
  \coordinate (Along) at ($(Foot)!.14cm!(TangentEnd)$);
  \coordinate (Normal) at ($(Foot)!.14cm!(Sample)$);

  \draw[->,winInk!65] (.40,2.66) -- (6.60,2.66)
    node[right] {$y$};
  \draw[winTeal,line width=1.05pt] (1.05,2.66) -- (5.45,2.66);
  \foreach \a in {1.05,5.45} {
    \draw[winInk!40] (\a,2.60) -- (\a,2.72);
  }
  \node[below=4pt] at (1.70,2.66) {$|J|=w$};
  \node[below=4pt] at (3.25,2.66) {$y_J$};
  \node[below=4pt] at (4.66,2.66) {$x$};
  \draw[guide,winTeal!65] (3.25,2.66) -- (TangentPoint);
  \draw[guide,winTeal!65] (4.66,2.66) -- (CutoffCenter);

  \draw[winInk,line width=1pt]
    plot[domain=.58:6.35,samples=60,variable=\Y]
    (\Y,{3.75+.19*(\Y-3.25)+.12*(\Y-3.25)^2});
  \node[above right,inner sep=2pt] at (6.35,5.49)
    {$\mathcal T_{r_j}$};

  \draw[winTeal,line width=.9pt] (.58,3.2427) -- (TangentEnd)
    node[right=3pt] {$\Pi_J$};
  \fill[winTeal] (TangentPoint) circle[radius=1.8pt];
  \fill[winTeal] (CutoffCenter) circle[radius=1.8pt];
  \draw[winTeal!80] (CutoffCenter) -- ++(.65,-.40)
    node[right=2pt] {$C_J(x)$};

  \draw[->,winRust,line width=.75pt] (Foot) --
    node[midway,left=4pt] {$\rho_J(X)$} (Sample);
  \draw[winRust,line width=.45pt]
    (Along) -- ($(Along)+(Normal)-(Foot)$) -- (Normal);
  \fill[winRust] (Sample) circle[radius=1.8pt]
    node[above left=2pt] {$X$};
\end{scope}

% Right panel: vary q within a fixed axial support.
\node[heading] at (8.02,7.30) {Shrink the normal radius \(q\)};
\node at (11.80,6.66) {$Z(p)\chi(\rho_J/q),\qquad q_2<q_1$};

\fill[winPale]  (9.15,3.76) rectangle (14.33,6.12);
\fill[winInner] (9.15,4.34) rectangle (14.33,5.54);
\fill[winBand]  (9.15,5.40) rectangle (14.33,5.68);
\fill[winBand]  (9.15,4.20) rectangle (14.33,4.48);
\draw[guide,winTeal] (9.15,3.76) rectangle (14.33,6.12);
\draw[guide,winRust] (9.15,5.54) -- (14.33,5.54);
\draw[guide,winRust] (9.15,4.34) -- (14.33,4.34);
\node[right=3pt,text=winTeal] at (14.33,6.12) {$q_1$};
\node[right=3pt,text=winRust] at (14.33,5.54) {$q_2$};

\draw[->,winInk,line width=.75pt] (8.65,4.94) -- (14.90,4.94)
  node[right] {$p$};
\node[left=2pt,text=winTeal] at (8.65,4.94) {$\Pi_J$};
\fill (11.74,4.94) circle[radius=1.8pt]
  node[below=3pt] {$(p_x,0)$};

\draw[->,winInk!65] (12.90,6.04) -- (12.90,5.71);
\draw[->,winInk!65] (12.90,3.84) -- (12.90,4.17);
\draw[winRust,line width=.55pt] (10.34,5.54) -- (9.90,5.83)
  node[above,inner sep=1pt] {$W(\rho_J/q_2)$};

\draw[winInk!45] (9.15,3.76) -- (9.15,3.37)
                (14.33,3.76) -- (14.33,3.37);
\draw[<->,winInk!65] (9.15,3.37) --
  node[below=4pt] {Fixed axial support of \(Z(p)\)} (14.33,3.37);

% Full-width lower panel: integrate the transition weight in scale.
\draw[winRule] (0,2.63) -- (15.2,2.63);
\node[heading] at (0,2.12) {How the window detects the true shell};

\draw[->,winInk!65] (.42,.93) -- (7.06,.93)
  node[right] {$q$};
\draw[winRust,line width=2.2pt] (2.24,.93) --
  node[above=6pt] {$[s,r]\cap[\rho/4,4\rho]$} (5.12,.93);
\foreach \a/\ticklabel in {.52/s,2.24/{\rho/4},5.12/{4\rho},6.84/r} {
  \draw[winInk!65] (\a,.85) -- (\a,1.01);
  \node[below=3pt] at (\a,.85) {$\ticklabel$};
}
\node at (3.68,.14) {Logarithmic scale with \(\rho=\rho_J(X)\) fixed};

\node[anchor=west] at (8.02,1.61)
  {$q\,\partial_q[Z(p)\chi(\rho_J/q)]=Z(p)W(\rho_J/q)$};
\node[anchor=west] at (8.02,1.00)
  {On the true shell, \(s/2<\rho_J(X)<2r\).};
\node[anchor=west,text=winTeal] at (8.02,.31)
  {$\displaystyle
    \int_s^r W\bigl(\rho_J(X)/q\bigr)\,\frac{\mathrm dq}{q}
      \ge c_\chi\log 2.$};
\end{tikzpicture}%
}
\fi
\caption{The frozen window in three dimensions. The cell center
\(y_J\) determines the tangent line \(\Pi_J\), and \(x\) determines
the axial cutoff center \(C_J(x)\).}
\label{fig:frozen-window}
\end{figure}

To use stationarity on a true shell, we vary the normal radius while
keeping the tangential directions fixed. At scale \(r=r_j\), the
\emph{moment centers} \(b(x,r)=(x,c(x,r))\) form a graph
\(\mathcal T_r\), constructed in Lemma~\ref{lem:center}.
Let \(J\) be the horizontal cell of side \(w\) containing \(x\).
Take the affine tangent plane \(\Pi_J\) to \(\mathcal T_r\) above the
center of \(J\), and write \((p,n)\) for its tangential and normal
coordinates. The \emph{frozen window} uses the weights
\[
 Z(p)\chi(\rho_J/q),\qquad
 Z(p)=w^{-d}\phi((p-p_x)/w),\qquad
 \rho_J=|n|,\quad s\le q\le r .
\]
Here \(p_x\) is the cutoff center on \(\Pi_J\), \(\phi\) is a fixed
tangential profile, and \(\chi\) is a nonincreasing normal cutoff.
Only \(q\) varies, so scale differentiation gives
\[
 q\partial_q[Z\chi(\rho_J/q)]=ZW(\rho_J/q),
 \qquad W(v)=-v\chi'(v)\ge0 .
\]
On the shell, \(s/2<\rho_J<2r\). Thus the transition weight detects
each shell point for a uniformly positive interval of logarithmic
scales, as shown in Figure~\ref{fig:frozen-window}.
Definitions~\ref{def:stress-window} and~\ref{def:frozen-window}
give the support and comparison conditions.

\subsection{Summability of the geometric error of the center graph}
\label{subsec:intro-center-motion}

At scale \(r\), the \emph{moment center} above \(x\) is
\(b(x,r)=(x,c(x,r))\in\mathcal T_r\). The normal circle of radius
\(r\) at this center is parametrized by
\[
 Y(x,r,\theta)=b(x,r)+r\,n(x,r,\theta),
\]
where \(n\) is the unit vector at angle \(\theta\) in the normal
plane to \(\mathcal T_r\). To estimate the variation of \(u\)
around this circle, we study the angular derivative
\(V=\partial_\theta(u\circ Y)\). On a fixed affine plane,
differentiating the harmonic map equation in \(\theta\) gives an
equation for \(V\). On the moving circles, the second derivatives
in that equation also differentiate the center and the normal
frame. We need to control the resulting errors over all scales.

Fix a center and scale \((x_*,r_*)\), and let \(\widehat Y\)
parametrize the circles about the affine tangent plane to
\(\mathcal T_{r_*}\) at \(b(x_*,r_*)\). At \((x_*,r_*)\), the two
parametrizations agree for every \(\theta\). To compare their
scale derivatives, write \(t=\log(r_0/r)\), so that
\(\partial_t r=-r\). At the chosen center and scale,
\[
 Y_t=b_t-rn+r n_t,\qquad
 \widehat Y_t=-rn,\qquad
 Y_t-\widehat Y_t=b_t+r n_t.
\]
Thus the first error measures the displacement of the center and
the rotation of the normal plane. A second scale derivative also
involves \(b_{tt}\) and \(n_{tt}\). Since the normal frame depends
smoothly on the slope \(D_xc\), its scale derivatives involve
\(D_xc_t\) and \(D_xc_{tt}\), while its first two horizontal
derivatives involve \(D_x^2c\) and \(D_x^3c\).
Definition~\ref{def:center-beta} collects these terms in the
\emph{geometric error}
\[
 \beta(x,r)=
 \frac{|c_t|+|c_{tt}|}{r}
 +|D_xc_t|+|D_xc_{tt}|
 +r|D_x^2c|+r^2|D_x^3c|
 +r|D_x^2c_t|.
\]
The powers of \(r\) make each term in \(\beta\) dimensionless. The last term controls the change of \(D_x^2c\)
between scales and will be used to sum the curvature contribution
\(r|D_x^2c|\). Every term vanishes when the center graph is a
fixed affine plane.

To bound \(\beta\), consider an \emph{admissible window}
\((x,r)\), so that \(M_c\stopgraph(x)<r\le r_0\) as in
Definition~\ref{def:moment-window}. The \emph{averaged energy
pinching} \(P(x,r)\) in \eqref{jet:E} measures how rapidly the
heat-mollified energy changes with scale near \(a_x\). More
precisely, up to the fixed factor \(C_K\), it is the average of
\(s\partial_s\vartheta(v,s)\) over
\(v\in\mathcal T\cap B_{Kr/2}(a_x)\), evaluated at the common
scale \(s=3Kr/2\). Lemma~\ref{lem:envelope} controls the sum of
these quantities over scales, including the nearby windows needed
for plane comparison. We therefore seek bounds linear in \(P\).

The center is characterized by the vertical first-moment equation
\(\pi_\perp\mathfrak m(b(x,r),r)=0\). Its derivative with respect
to the center height is uniformly invertible
(Lemma~\ref{lem:center}). Thus a bound on the scale derivative
of the moment at a fixed center gives a bound on the motion of
its zero. The gain comes from stationarity: after scale
differentiation, the radial cutoff kernel restricted to the
comparison plane is a tangential Laplacian. Testing the stress
identity then bounds the relevant moment derivatives by \(CP\)
at unit scale (Lemma~\ref{lem:scale-moment}). Differentiating the
center equation and restoring the radius gives
\[
 \frac{|c_t|+|c_{tt}|}{r}
 +|D_xc_t|+|D_xc_{tt}|
 +r|D_x^2c_t|+r^2|D_x^3c_t|
 \le C P(x,r)
\]
by Lemma~\ref{lem:center-drift}. This controls all five terms of
\(\beta\) containing a scale derivative. The additional estimate
for \(D_x^3c_t\) is needed for the purely spatial terms.

It remains to sum \(r|D_x^2c|\) and \(r^2|D_x^3c|\). Their direct
bound \(C\sqrt{P(x,r)}\) gives smallness at each scale, but
summability of \(P\) alone does not give summability of
\(\sqrt P\). Instead, at fixed \(x\), integrate \(D_x^2c_t\)
and \(D_x^3c_t\) from the top scale \(r_0\) down to \(r\).
By \eqref{jet:convolution}, a contribution from scale \(s\ge r\)
then carries the factor \(r/s\) for the second spatial derivative
and \((r/s)^2\) for the third. Consequently,
\[
 \beta(x,r)\le C\left(
 P(x,r)+\frac r{r_0}
 +\int_r^{r_0}\frac rs\,P(x,s)\,\frac{\mathrm ds}{s}
 \right).
\]
For fixed \(s\), the weights \(r/s\) form a summable geometric
series over smaller dyadic radii. Combining this observation
with Lemma~\ref{lem:envelope}, Proposition~\ref{prop:center-sum}
gives
\[
 \sup_{(x,r)\,\mathrm{admissible}}\beta(x,r)\le C\sqrt\delta,
 \qquad
 \sum_{i\ge0}\sum_{I\in\mathcal I_{v_i}}
      |I|\,\beta_{v_i,I}^{[A]}\le C_A,
 \qquad v_i=2^{-i}r_0 .
\]
Here \(\beta_{v_i,I}^{[A]}\) is the supremum over admissible
windows near the horizontal cube \(I\) and comparable to its
scale \(v_i\), with \(A\) fixed as in
Definition~\ref{def:center-beta}. The first estimate controls
the error on each circle. The second controls its total
contribution when the superconvexity inequality for the angular
norm is integrated over centers and scales.

\subsection{Summing square roots of shell energies}\label{subsec:intro-square-roots}

On a regular ball \(B_{2h}\) with
\(h\|\nabla u\|_{L^\infty(B_{2h})}\le K_0\),
the interior elliptic estimate gives
\[
 \int_{B_h}|\nabla^2u|\,\mathrm{d}X
 \le C h^d
 \left(h^{-d}\int_{B_{2h}}|\nabla u|^2\,\mathrm{d}X\right)^{1/2},
\]
where \(C\) depends only on \(m\), \(N\), and \(K_0\).
The factor \(h^d\) is the volume of a horizontal covering cube.
Summing the ball estimates therefore requires taking the square
root of the normalized shell energy before summing over scales.

Let \(\mathrm{d}\mu=|\nabla u|^2\,\mathrm{d}X\). At scale
\(r=r_j\), the normalized energy of the true shell is
\[
 \vartheta_{\mathrm{sh},j}(x)
 :=w^{-d}\mu\bigl(\mathcal S_j(x)\bigr),
 \qquad w=\mathsf L r.
\]

In a fixed window, let \(\mathcal L_J\) be the linear direction of
\(\Pi_J\), and write \(\pi_{\mathcal L_J}\nabla u=\nabla u|_{\mathcal L_J}\),
with the Hilbert--Schmidt norm. For \(\rho_J(X)>0\), let
\(e_n=n/\rho_J(X)\) be the unit radial vector in \(\mathcal L_J^\perp\)
and let \(e_\alpha\) be its positive quarter turn in the
oriented normal plane. For \(s\le q\le r\), define the
tangential energy in the tube by
\[
 \vartheta_{\mathcal L}(x,q)
 :=\int_\Omega Z(p)\chi\bigl(\rho_J(X)/q\bigr)
       |\pi_{\mathcal L_J}\nabla u|^2\,\mathrm{d}X .
\]
With the common weight \(ZW=Z(p)W(\rho_J/q)\), the radial, angular,
and tangential \emph{transition energies} are
\[
 (\widehat\vartheta_n,\widehat\vartheta_\alpha,
   \widehat\vartheta_{\mathcal L})(x,q)
 =\int_\Omega ZW\,
   \bigl(|\nabla u[e_n]|^2,|\nabla u[e_\alpha]|^2,
         |\pi_{\mathcal L_J}\nabla u|^2\bigr)\,\mathrm dX .
\]
The weight vanishes near \(\Pi_J\), where the two unit normal
directions are undefined. See Definition~\ref{def:frozen-energies}.

Write \(t=-\log q\) and let \(G(x,t)\) be the \emph{mixed stress flux} from
the tangential cutoff, defined in \eqref{eq:stress-flux-direct}.
Set \(t_0=-\log r\), \(t_s=-\log s\), \(q_*=512s\), and
\(t_*=-\log q_*\). At each \(x,j\), define the two signed flux integrals
\[
 \mathcal G_{\phi,a_*}=\int_{t_0}^{t_*}e^{-2(t_*-t)}G(x,t)\,\mathrm{d}t,
 \qquad
 \mathcal G_{\phi,1}=\int_{t_0}^{t_s}G(x,t)\,\mathrm{d}t.
\]
Let
\[
 X_j=\{x\in B_4^d:M(\stopgraph(x)+\tau)\le r_j\}
\]
be the set of \emph{active centers} at scale \(r_j\), where \(M\) is a fixed
large stopping multiple and \(\tau>0\) makes the scale range finite.
Let \(\eta\) be the horizontal cutoff of
Definition~\ref{def:curved-chart-parameters}. In each summand the
center \(x\in X_j\) and scale \(r_j\) specify the window. With
\(z_+=\max\{z,0\}\), the four sums are
\begin{align*}
 U_{\mathrm{sh}}
 &=\sum_{j\ge0}\int_{X_j}\eta(x)
     \sqrt{\vartheta_{\mathrm{sh},j}(x)}\,\mathrm{d}x,\\
 U_L
 &=\sum_{j\ge0}\int_{X_j}\eta(x)
     \sqrt{\vartheta_{\mathcal L}(x,r_j)}\,\mathrm{d}x,\\
 U_\alpha
 &=\sum_{j\ge0}\int_{X_j}\eta(x)
     \left(
       \int_{r_{j+1}}^{r_j}
         \widehat\vartheta_\alpha(x,q)\,
         \frac{\mathrm{d}q}{q}
     \right)^{1/2}\mathrm{d}x,\\
 U_G
 &=\sum_{j\ge0}\int_{X_j}\eta(x)
     \left[
       \sqrt{\bigl(\mathcal G_{\phi,a_*}(x)\bigr)_+}
       +\sqrt{\bigl(\mathcal G_{\phi,1}(x)\bigr)_+}
     \right]\mathrm{d}x .
\end{align*}
Thus \(U_{\mathrm{sh}}\) collects the full energy on the true shells,
\(U_L\) the tangential bulk energy at the top of each window,
and \(U_\alpha\) the angular energy accumulated across the window.
For \(U_G\), the scale integral keeps the sign of the flux before
taking its positive part and square root.

\begin{proposition}\label{prop:intro-shell-sums}
Assume the annular data of Definition~\ref{def:annular-data} and
the chart, margin conditions, and parameter choices of
Proposition~\ref{prop:shell-sums}. For sufficiently small \(\delta,r_0\),
\[
 U_{\mathrm{sh}}+U_L\le C .
\]
The bound depends only on the fixed annular, chart, cutoff, and stopping
data, and is uniform in \(\tau\) and the admissible cutoff smoothing.
\end{proposition}

We follow the angular \emph{superconvexity} argument of Naber and
Valtorta \cite[Section~9]{NV} and apply it at the square-root
energy level required for the Hessian estimate. Let
\(t=\log(r_0/r)\) and let \(w_\alpha(x,t)\) be the normalized
\(L^2(S^1)\) norm of the angular derivative on the moving
normal circle. The angular derivative has zero circle average,
so the circle Poincar\'e inequality supplies the positive term in
Proposition~\ref{prop:circle-equation},
\[
 \partial_t^2 w_\alpha
   +r^2G^{ij}\partial_i\partial_j w_\alpha
 \ge \tfrac12 w_\alpha-C\epsilon\beta.
\]
Here \((G^{ij})\) is the inverse metric of the center graph and
\(\epsilon\) bounds the scaled derivatives of \(u\). The error
\(C\epsilon\beta\) is summable by \eqref{jet:betasum}. Integrating
above the stopping scale and comparing the moving circles with the
fixed normal circles gives \(U_\alpha\le C\), uniformly in the
stopping shift (Lemmas~\ref{lem:circle-sum} and~\ref{lem:frozen-angular}).

On a true shell the integrated normal cutoff detects the depth
\(\mathcal D\). The unweighted stress identity bounds the radial
contribution by the tangential energy at the outer radius, the
angular energy and the integrated flux. Taking square roots and
summing gives, under the chart hypotheses of
Lemma~\ref{lem:true-shell-recovery},
\[
 U_{\mathrm{sh}}\le C(U_L+U_\alpha+U_G).
\]

Angular summation and shell recovery reduce the square-root shell
bound to estimates for \(U_L\) and \(U_G\). In the next subsection,
we first use a normal domain variation to derive an energy identity
on a fixed plane. We then use a tangential domain variation to
rewrite the mixed flux in that identity.

\subsection{Stationarity, decay, and the mixed flux}
\label{subsec:intro-stationarity}

Fix a window at scale \(r=r_j\), with \(s=r/B\). Let
\(\mathcal L_J\) be the direction of the fixed plane \(\Pi_J\).
For every smooth compactly supported vector field \(Y\),
the stationarity identity \eqref{eq:harmonic-and-stationary} reads
\[
 \int_\Omega S:DY\,\mathrm{d}X=0,
 \qquad
 S_{ij}=\langle\partial_i u,\partial_j u\rangle
       -\tfrac12|\nabla u|^2\delta_{ij}.
\]
We first take the normal dilation
\[
 Y_q^{\mathrm{nor}}(X)=Z(p)\chi(\rho_J/q)n,
 \qquad s\le q\le r .
\]
The product rule gives
\[
 S:DY_q^{\mathrm{nor}}
 =Z\chi(\rho_J/q)\operatorname{tr}_{\mathcal L_J^\perp}S
 -ZW(\rho_J/q)S(e_n,e_n)
 +\chi(\rho_J/q)S(n,\nabla_{\mathcal L_J}Z).
\]
Since the normal plane is two-dimensional,
\[
 \operatorname{tr}_{\mathcal L_J^\perp}S
 =-|\pi_{\mathcal L_J}\nabla u|^2,
 \qquad
 2S(e_n,e_n)
 =|\nabla u[e_n]|^2-|\nabla u[e_\alpha]|^2
  -|\pi_{\mathcal L_J}\nabla u|^2.
\]
The three terms in the product rule account for the tangential bulk
energy, the transition energies, and the mixed flux
\[
 G=2\int_\Omega
       \chi(\rho_J/q)S(n,\nabla_{\mathcal L_J}Z)\,\mathrm{d}X .
\]
Set \(t=-\log q\). The plane and \(Z\) are fixed, so
\(\partial_t\chi(\rho_J/q)=-W(\rho_J/q)\) and
\(\widehat\vartheta_{\mathcal L}=-\partial_t\vartheta_{\mathcal L}\).
Substitution gives the fixed-plane identity of
Proposition~\ref{prop:fixed-plane-stress},
\[
 \partial_t\vartheta_{\mathcal L}+2\vartheta_{\mathcal L}
 =\widehat\vartheta_\alpha-\widehat\vartheta_n+G.
\]
The term \(2\vartheta_{\mathcal L}\) produces decay as the normal
radius decreases. The radial term has a favorable sign when we
estimate the tangential energy from above.

At \(q_*=512s\) the normal cutoff is still one on nearby windows of
scale \(s\). Integrate the identity against \(a_*(t)=e^{-2(t_*-t)}\)
from \(t_0=-\log r\) to \(t_*=-\log q_*\). The initial energy
acquires the factor \((q_*/r)^2\). Drop the nonpositive radial term
and use \(a_*\le1\) on the angular term. Taking square roots gives

\begin{equation}\label{eq:intro-fixed-plane-decay}
 \sqrt{\vartheta_{\mathcal L}(x,q_*)}
 \le \frac{512}{B}\sqrt{\vartheta_{\mathcal L}(x,r)}
  +\left(\int_s^r\widehat\vartheta_\alpha(x,q)
                   \frac{\mathrm{d}q}{q}\right)^{1/2}
  +\left(\int_{t_0}^{t_*}a_*(t)G(x,t)\,\mathrm{d}t\right)_+^{1/2}.
\end{equation}

The smaller windows have tangential weight of size
\(O((\mathsf Ls)^{-d})\). At each point their centers range over
a set of volume \(O((\mathsf Ls)^d)\), so averaging compensates
for this factor. Lemma~\ref{lem:child-transfer} compares the
planes with a summable error. Jensen's inequality and summation
over scales give the recurrence below.

\begin{proposition}\label{prop:intro-tangential}
Under the chart and parent cutoff plateau conditions of
Proposition~\ref{prop:radial-recurrence}, there is a constant
\(C_{d,\phi}\), independent of \(B\) and \(\mathsf L\), such that
\[
 U_L\le C_{B,\mathsf L}+\lambda U_L+C_{d,\phi}(U_\alpha+U_G),
 \qquad \lambda=\frac{512C_{d,\phi}}{B}.
\]
In particular, \(B\) can be chosen so that \(\lambda<1\).
The additive constant also depends on the fixed chart data.
The constants are uniform in the admissible smoothing and
stopping shift.
\end{proposition}

Unweighted integration over the full window gives the radial
bound used in Lemma~\ref{lem:true-shell-recovery}.

It remains to control the flux terms in both integrations. We use
stationarity a second time in the same window, now with the
tangential test field
\[
 Y_q^{\mathrm{tan}}(X)
 =\rho_J(X)^2\chi\!\left(\frac{\rho_J(X)}q\right)
  \nabla_{\mathcal L_J}Z(p).
\]
The factor \(\rho_J^2\) is chosen because its normal gradient is
\(2n\). When the derivative falls on this factor, the stationarity
identity reproduces \(G\). The remaining terms contain either
second tangential derivatives of \(Z\) or a normal derivative of
\(\chi(\rho_J/q)\). Thus stationarity expresses the flux through
derivatives of the two cutoffs (Proposition~\ref{prop:fixed-plane-stress}).

In both flux terms we integrate with the sign before taking the
positive part and square root. After fixing \(B\), choose the cutoff
correction small and the width large. Proposition~\ref{prop:stress-flux}
and Section~\ref{geo:section} then give, for any \(\varepsilon>0\),

\begin{equation}\label{eq:intro-flux-bound}
 U_G\le C_\varepsilon+\varepsilon(U_L+U_{\mathrm{sh}}).
\end{equation}
The bound is uniform in the smoothing and stopping shift under
the margins of Proposition~\ref{prop:shell-sums}. Absorb
\(\lambda U_L\) in Proposition~\ref{prop:intro-tangential} and use
angular summation and shell recovery to obtain
\(U_L+U_{\mathrm{sh}}\le C_0+C_1U_G\), with \(C_1\) fixed before
choosing the correction and width. Taking \(C_1\varepsilon<1\) in
\eqref{eq:intro-flux-bound} proves Proposition~\ref{prop:intro-shell-sums}.

\subsection{\texorpdfstring
 {From the annular estimate to the \(W^{2,1}\) bound}
 {From the annular estimate to the W2,1 bound}}
\label{subsec:intro-cover}
\label{subsec:intro-proof}

The annular estimate bounds the Hessian
integral outside the stopped core. To control the core,
we cover it by balls and rescale each ball to unit radius.
The induction parameter is the \emph{energy ceiling} \(E\),
an upper bound for the heat-mollified energy \(\vartheta\)
at the centers and scales under consideration. The cover
either lowers this ceiling by a fixed amount \(\kappa\) or
makes the sum of the scaling factors \(s^d\) small, where
\(s\) is the ball radius and \(d=m-2\). Write \(E_0\) for the bound
on normalized ball energy, \(E_\dagger\) for the small-energy
threshold in this induction, and \(E_{\max}\) for its upper ceiling.

 \begin{proposition}
\label{prop:intro-cover}
For every \(\zeta>0\), there are \(W>10\), \(\epsilon>0\),
\(0<\kappa<E_\dagger/4\), and \(a_0,C>0\), depending only on
\(m,N,E_0,\rho,\zeta\), with the following property. Suppose
\(E_\dagger<E\le E_{\max}\) and \(u\) satisfies
Definition~\ref{def:covering-data} with these choices of
\(W\) and \(\epsilon\). For every \(0<a<a_0\), \(B_{1/2}\)
is covered by
\begin{enumerate}
 \item a region \(\mathcal G\) where \(u\) is smooth and
       \(\int_{\mathcal G}|\nabla^2u|\,\mathrm{d}X\le C\);
 \item balls \(B_s(b)\) with \(\sum s^d\le C\) and
       \(\vartheta(b',h)\le E-\kappa\) for all
       \(b'\in B_{2s}(b)\) and \(0<h\le s\);
 \item balls \(B_s(b)\) with \(\sum s^d\le\zeta\);
 \item a remainder \(S_a\) with \(\mathcal L^m(S_a)\le Ca^2\).
\end{enumerate}
Both ball families have centers in \(B_1\) and radii less
than one. The bounds are uniform in \(a\).
\end{proposition}

Small-energy regularity gives the Hessian bound whenever
\(E\le E_\dagger\). For the induction step, assume the bound
at \(E-\kappa\) and truncate the Hessian integrand at height
\(H\). The annular estimate controls (1), and the induction
hypothesis controls (2) after rescaling. Each ball in (3)
contributes at most \(s^d\) times the bound sought at \(E\),
so choosing \(\zeta\) small allows us to absorb their total
contribution. The cost of (4) is at most \(CHa^2\), which is
bounded by choosing \(a\) after \(H\).

The rest of the paper is organized as follows. Section~\ref{jet:centers}
establishes regularity outside the stopped core, controls the variation
of the heat energy, and constructs the moment centers.
Section~\ref{sec:center-error} derives the geometric error
\(\beta\) from the motion of the normal circles and proves that it is
summable. Section~\ref{jet:angular} uses this bound to integrate
the angular superconvexity inequality down to the stopping scale.
Section~\ref{sec:audit-signed} derives the fixed-plane stress identity
and reduces the integrated flux estimate to bounds on the cutoffs.
Section~\ref{geo:section} proves these bounds, transfers tangential
decay to the next scale, and recovers the true shell energy.
Section~\ref{sec:closure} combines the scale estimates to bound the
Hessian on the annular region. Section~\ref{sec:global} extends the
bound to the interior ball by induction on the energy ceiling and
identifies the distributional Hessian.

\section{Annular data}\label{jet:centers}

The reference graph \(\mathcal T\) specifies where the annular estimates
stop. To follow the map at a radius above the stopping scale, we also
need a center chosen from the energy at that radius. We first use
nearby points of \(\mathcal T\) to obtain regularity away from the core.
We then bound the variation of the heat energy across scales and
construct the center \(b(x,r)\) by a localized first-moment condition.
These are the inputs for estimating the motion of the centers in
Section~\ref{sec:center-error}.

\subsection{Energy pinching and annular data}

Throughout, \(u\) is stationary harmonic on a Euclidean domain
\(\Omega\), and \(\mathrm{d}\mu=|\nabla u|^2\,\mathrm{d}X\).

For \(x\in\Omega\) and \(0<r<\operatorname{dist}(x,\R^m\setminus\Omega)\),
write
\[
 \theta(x,r)=\theta(u;x,r)\coloneqq
 r^{2-m}\int_{B_r(x)}|\nabla u|^2\,\mathrm{d}X
\]
for the \emph{normalized ball energy}. Radial tests in the domain-stationarity
identity \eqref{eq:harmonic-and-stationary} give
\begin{equation}\label{eq:ball-monotonicity}
 \frac{\mathrm{d}}{\mathrm{d}r}\theta(x,r)
 =2r^{2-m}\int_{\partial B_r(x)}|\partial_r u|^2\,\mathrm{d}S
 \qquad\text{for almost every }r,
\end{equation}
where \(\partial_r u(X)=\nabla u(X)[(X-x)/r]\) and \(\mathrm{d}S\)
is Euclidean surface measure. Thus \(\theta(x,r)\) is nondecreasing in \(r\).

Let \(\rho:[0,\infty)\to[0,\infty)\) be the smooth cutoff profile
from \cite[Definition~2.4]{NV}. It is nonincreasing and convex, and
\(\rho(v)\) agrees with a positive multiple of \(e^{-v}\) for \(0\le v\le2\).
In the notation of \cite[(2.14)]{NV}, put
\[
 \rho_s(Y)\coloneqq s^{-m}\rho\!\left(\frac{|Y|^2}{2s^2}\right),
 \qquad
 \dot\rho_s(Y)\coloneqq s^{-m}\rho'\!\left(\frac{|Y|^2}{2s^2}\right).
\]
These kernels are supported in \(B_{Q_\rho s}\), with \(Q_\rho\ge2\) fixed.
\begin{definition}\label{def:heat-pinching}
For \(s>0\) with \(B_{Q_\rho s}(a)\) in the domain, define the \emph{heat-mollified energy} by
\[
 \vartheta(u;a,s)\coloneqq s^2\int_{B_{Q_\rho s}(a)}
       \rho_s(X-a)\,\mathrm{d}\mu(X).
\]
For a fixed \(u\), write \(\vartheta(a,s)=\vartheta(u;a,s)\).
A dot on \(\vartheta\) denotes differentiation in the radius. The
\emph{energy pinching} is the logarithmic scale derivative
\[
 \pinch{a}{s}\coloneqq s\partial_s\vartheta(a,s).
\]
\end{definition}
The kernel support makes
\(Y(X)=\rho(|X-a|^2/(2s^2))(X-a)\) a compactly supported smooth
test for stationarity. This test gives \cite[(2.13)]{NV}
\begin{equation}\label{jet:heat-identity}
 \pinch{a}{s}=-2\int_{B_{Q_\rho s}(a)}
       \dot\rho_s(X-a)|\nabla u(X)[X-a]|^2\,\mathrm{d}X.
\end{equation}
In particular \(\vartheta(a,s)\) is nondecreasing in \(s\).

Write \(X=(y,z)\in\R^d\times\R^2\) in the splitting
\(L_{\mathcal A}\oplus L_{\mathcal A}^{\perp}\), where
\(L_{\mathcal A}=\R^d\times\{0\}\).
For \(\graphheight :B_4^d\to\R^2\), define the reference center submanifold by
\[
 a_x\coloneqq(x,\graphheight (x)),\quad
 \mathcal T\coloneqq\{a_x:x\in B_4^d\}.
\]
Write \(\mathfrak r_{a_x}\) for the stopping radius at \(a_x\), as in
\cite[Definition~3.1]{NV}, and put \(\stopgraph(x)=\mathfrak r_{a_x}\) for its
pullback to the horizontal coordinates.
\begin{definition}\label{def:annular-data}
The pair \((\mathcal T,\stopgraph )\) forms \emph{annular data} with parameters
\(\delta\) and \(\epsilon_0^{\mathrm{ann}}>0\) if
\begin{equation}\label{jet:annular-data}
 \|\graphheight \|_{L^\infty(B_4^d)}+\operatorname{Lip}(\graphheight )+\|\stopgraph \|_{L^\infty(B_4^d)}
      +\operatorname{Lip}(\stopgraph )\le\delta,
 \quad
 \begin{cases}
   \pinch{a_x}{s}\le\delta & (\stopgraph (x)<s\le20),\\
   \vartheta(a_x,\stopgraph (x))\ge\epsilon_0^{\mathrm{ann}} & (|x|<4),
 \end{cases}
\end{equation}
At radius zero use
\[
 \vartheta(a_x,0)\coloneqq\lim_{s\downarrow0}\vartheta(a_x,s).
\]
The map is stationary harmonic on a fixed ball \(\Omega\) containing
the enlarged balls in the annular estimates, including all the
heat-kernel supports. For those balls \(B_s(b)\subset\Omega\), assume
\[
 \mu(B_s(b))\le\Lambda_*s^d.
\]
By \eqref{eq:ball-monotonicity}, it suffices that \(\theta(b,R)\le\Lambda_*\) at a larger interior radius \(R\).
\end{definition}

\begin{remark*}
Definition~\ref{def:annular-data} uses the center submanifold, the
stopping radius, and the two heat-mollified energy conditions of
\cite[Definition~3.1]{NV}. The data are Lipschitz and the density
threshold is prescribed here. The region estimated below is specified
through vertical distance in Definition~\ref{def:normal-depth}.
The removed core in \cite[(3.2)]{NV} is the union of the stopping balls
\(B_{\mathfrak r_a}(a)\), \(a\in\mathcal T\).
\end{remark*}

In the annular estimates we fix \(\epsilon_0^{\mathrm{ann}}\), the energy bound
\(\Lambda_*\), and the heat profile. The constants may depend on
these fixed data, on \(m\), and on \({N}\). We first estimate
the energy away from a plane through nearby centers. We then use
this estimate to construct and differentiate a center at each scale.

\subsection{Quantitative cone splitting from nearby centers}

We first use radial estimates at nearby centers to bound the
energy in the directions of their chords. This step applies to
any \(W^{1,2}\) map. We then use stationarity to bound the energy
away from the chord plane.

\begin{lemma}\label{lem:chord-energy}
\emph{(i) Directional estimates.}
Let \(d=m-2\ge1\), \(r>0\), and \(q_0,\ldots,q_d\in\R^m\).
Let \(V:\R^d\to\R^m\) be the \(m\times d\) matrix with columns
\((q_i-q_0)/r\) for \(1\le i\le d\). For fixed \(c>0\), assume
\[
 \sigma_{\min}(V)\coloneqq\min_{v\in\R^d,\ |v|=1}|Vv|\ge c.
\]
The image \(L\coloneqq\operatorname{im}V\) is a \(d\)-plane. Write \(X-q_0=p+n\)
with \(p\in L\) and \(n\in L^\perp\). Let \(a\ge1\) and let \(u\) be a
\(W^{1,2}\) map on \(B_{6ar}(q_0)\). Suppose that
\[
 \int_{B_{6ar}(q_0)} |\nabla u(X)[X-q_i]|^2\,\mathrm{d}X\le A r^{d+2}
 \quad(0\le i\le d).
\]
Let \(\pi_L\nabla u=\nabla u|_L\). There are constants \(C\) and \(C_a\), depending
only on \(m,c\) and on \(m,c,a\), respectively, such that
\[
 \int_{B_{6ar}(q_0)} |\pi_L\nabla u|^2\,\mathrm{d}X\le CAr^d,
 \quad
 \int_{B_{6ar}(q_0)} |\nabla u(X)[n]|^2\,\mathrm{d}X\le C_aAr^{d+2}.
\]

\emph{(ii) Weighted energy.}
Let \(u\) be stationary harmonic on \(B_{6ar}(q_0)\), with
\(a\ge1\) and \(r>0\). For a \(d\)-plane \(L\), write \(X-q_0=p+n\)
in \(L\oplus L^\perp\). If
\[
 \int_{B_{6ar}(q_0)}\bigl(|\pi_L\nabla u|^2+r^{-2}|\nabla u(X)[n]|^2\bigr)\,\mathrm{d}X
 \le A r^d,
\]
then there is a constant \(C_a\), depending only on \(m,a\), such that
\begin{equation}\label{jet:chord-stress}
 \int_{B_{2ar}(q_0)}\frac{|n|^2}{r^2}|\nabla u|^2\,\mathrm{d}X
       \le C_a A r^d .
\end{equation}
\end{lemma}

\begin{proof}
For (i), put \(v_i=(q_i-q_0)/r\). Subtracting the two radial
derivatives gives
\[
 r\nabla u[v_i]=\nabla u[X-q_0]-\nabla u[X-q_i].
\]
Each \(\nabla u[v_i]\) therefore has squared \(L^2\) norm at most
\(4Ar^d\) on \(B_{6ar}(q_0)\). The singular value bound gives
\(|\pi_L\nabla u|^2\le c^{-2}\sum_i|\nabla u[v_i]|^2\).
Writing \(n=X-q_0-p\) and using \(|p|\le6ar\) gives the second
directional estimate.

For (ii), use the domain variation identity in \eqref{eq:harmonic-and-stationary}
with the test field
\[
 Y\coloneqq\zeta_r(p)\chi(b)n,\quad
 b\coloneqq |n|/r,\quad
 \zeta_r(p)\coloneqq\zeta(p/r).
\]
Choose \(\zeta(p)=\zeta_1(p/a)\), where \(\zeta_1\in C_c^\infty(L)\),
\(0\le\zeta_1\le1\), \(\zeta_1=1\) on \(L\cap B_2\), and
\(\operatorname{supp}\zeta_1\subset L\cap B_4\).
 Let \(\chi_1\) be a smooth nonincreasing function on
\([0,\infty)\), with \(\chi_1(b)=0\) for \(b\ge4\) and
\(-\chi_1'(b)=2b\) for \(b\le2\). Set \(\chi(b)=a^2\chi_1(b/a)\).
Then
\[
 \chi(b)=0\quad(b\ge4a),\quad -\chi'(b)=2b\quad(b\le2a).
\]
The support of \(Y\) lies within \(4\sqrt2 ar<6ar\) of \(q_0\).
The normal trace of \(\tfrac12|\nabla u|^2 I-\nabla u^T\nabla u\) is \(|\pi_L\nabla u|^2\).
Thus
\begin{align*}
 \frac12\int_{B_{6ar}(q_0)}\zeta_r(-b\chi'(b))|\nabla u|^2\,\mathrm{d}X
  ={}&\int_{B_{6ar}(q_0)}\zeta_r\chi(b)|\pi_L\nabla u|^2\,\mathrm{d}X\\
     &-\int_{B_{6ar}(q_0)}\zeta_r\frac{\chi'(b)}{r|n|}|\nabla u(X)[n]|^2\,\mathrm{d}X\\
     &-\int_{B_{6ar}(q_0)}\chi(b)\big\langle \nabla u(X)[\nabla\zeta_r],\nabla u(X)[n]\big\rangle\,\mathrm{d}X .
\end{align*}
The quotient extends to \(n=0\). The cutoff derivatives satisfy
\[
 \left|\frac{\chi'(b)}{r|n|}\right|\le C_a r^{-2},
 \quad |\nabla\zeta_r|\le C_a r^{-1},
 \quad \nabla\zeta_r\in L.
\]
The hypothesis bounds the first two terms by \(C_aAr^d\).
For the last term, use the tangential gradient bound and apply
Cauchy--Schwarz to \(r^{-1}|\pi_L\nabla u||\nabla u(X)[n]|\).

The weight on the left is nonnegative and equals \(|n|^2/r^2\)
on \(B_{2ar}(q_0)\). This proves \eqref{jet:chord-stress}.
\end{proof}

\subsection{Regularity outside the \texorpdfstring{\(\eta\)}{eta}-stopped core}
We work with the stationary harmonic map \(u\) and annular data of
Definition~\ref{def:annular-data}. The fixed heat profile \(\rho\) in
Definition~\ref{def:heat-pinching} agrees with \(\rho(0)e^{-t}\) on \([0,2]\).
On a ball that stays away from the chord plane, the weight in
\eqref{jet:chord-stress} has a positive lower bound. We use this
to show that the ball has small normalized energy.
\begin{definition}\label{def:normal-depth}
Let \(\graphheight ,\stopgraph \) be the graph height and stopping radius in
\eqref{jet:annular-data}. For \(X=(y,z)\) with \(y\in B_4^d\), define
the \emph{vertical depth} relative to the center submanifold by
\[
 \mathcal D(X)\coloneqq |z-\graphheight (y)|.
\]
For \(0<\eta\le1\), the \emph{vertical stopped core} is the region
\(\mathcal D(X)<\eta\stopgraph(y)\). The corresponding regular
portion of \(B_1\) is
\[
 \mathcal A_\eta^{\mathrm{vert}}
 \coloneqq B_1\cap\{\mathcal D>0,\ \mathcal D\ge\eta\stopgraph\}.
\]
The superscript indicates the use of vertical distance. The
region \(\mathcal A_\epsilon\) in \cite[Remark~3.2]{NV} is defined
by removing a union of balls.
\end{definition}

We first obtain a small normalized energy on a ball about each point
outside the stopped core. Small-energy regularity \cite{Bethuel,RivStruwe} gives smoothness
on \(B_{r/2}(x)\) when \(B_r(x)\Subset\Omega\) and
\(\theta(x,r)<\epsilon_{\mathrm{reg}}\).
Throughout, choose a threshold depending only on \(m\) and \(N\) with
\begin{equation}\tag{\ref*{eq:harmonic-and-stationary}a}\label{eq:small-energy-threshold}
 0<\epsilon_{\mathrm{reg}}\le
 \min\{2^{2-m}\epsilon_{\mathrm{NV}},\epsilon_{\mathrm{Lin}}\},
\end{equation}
where \(\epsilon_{\mathrm{NV}}\) and \(\epsilon_{\mathrm{Lin}}\) are the
thresholds in \cite[Theorem~2.1]{NV} and \cite[Lemmas~1.5--1.6]{Lin},
respectively. The NV estimate on \(B_{r/2}(x)\) uses the normalization
\((r/2)^{2-m}\int_{B_r(x)}|\nabla u|^2=2^{m-2}\theta(x,r)\).

\begin{lemma}\label{lem:shell-regularity}
Assume the annular bounds \eqref{jet:annular-data} and the energy
growth bound of Definition~\ref{def:annular-data}. Fix \(0<\eta\le1\)
and take \(X=(y,z)\) with normal depth
\(\mathcal D\) as in Definition~\ref{def:normal-depth}. Suppose
\[
 |y|\le2,\quad 0<\mathcal D(X)\le2,\quad \mathcal D(X)\ge\eta \stopgraph (y).
\]
Set \(s\coloneqq\max\{\mathcal D(X),\stopgraph (y)\}\). There is a constant
\(c>0\), depending only on \(m\), and a constant \(C_\eta>0\),
depending only on \(m,\eta,\Lambda_*,\rho\), such that
\[
 (c\eta s)^{-d}\int_{B_{c\eta s}(X)} |\nabla u|^2\,\mathrm{d}X\le C_\eta\delta .
\]
There are also a threshold \(\delta_*>0\) and constants
\(C_{j,\eta}\) depending only on \(m,N,\eta,\Lambda_*,\rho\) such that,
if \(\delta\le\delta_*\), the map is smooth near \(X\) and
\begin{equation}\label{jet:shell}
 \mathcal D(X)^j|D^j u(X)|\le C_{j,\eta}\sqrt\delta
           \quad (1\le j\le3).
\end{equation}
\end{lemma}

\begin{proof}
Let \(q_0=a_y\) and choose dimensional constants \(c,\delta_0>0\)
with \(\delta_0\le1\) and \(C_d\delta_0+c\le1/2\), where \(C_d\)
bounds the slope of the chord plane below.
The ball \(B_{c\eta s}(X)\) lies in \(B_{2s}(q_0)\).
If \(\delta\ge\delta_0\), this latter ball is in the domain by
the heat support at radius \(s\) when \(s=\stopgraph(y)\), and at
radius \(8s\le16\) when \(s=\mathcal D(X)\).
Energy growth gives \(\theta(X,c\eta s)\le(\Lambda_*/\delta_0)\delta\).

For \(\delta<\delta_0\), we have \(s\le2\). Take the reference centers
\(q_i=a_{y+(s/4)e_i}\), \(1\le i\le d\). Their stopping radii are
less than \(2s\), and \(|q_i-q_0|\le s/2\). On \(B_{6s}(q_0)\)
the heat weight \(-\rho'(|X'-q_i|^2/(2(8s)^2))\) is at least
\(e^{-2}\rho(0)\), also for \(i=0\). By \eqref{jet:heat-identity},
\[
 \int_{B_{6s}(q_0)}|\nabla u[X'-q_i]|^2\,\mathrm{d}X'
 \le C s^{d+2}\pinch{q_i}{8s}\le C\delta s^{d+2}.
\]
The normalized chords have horizontal block \(I_d/4\), and their
span \(L\) has slope at most \(C_d\delta\). Both parts of
Lemma~\ref{lem:chord-energy}, with \(a=1\), give
\[
 \int_{B_{2s}(q_0)}\frac{|\pi_{L^\perp}(X'-q_0)|^2}{s^2}
                          |\nabla u|^2\,\mathrm{d}X'\le C\delta s^d.
\]
Since \(X-q_0\) is vertical and \(\mathcal D(X)\ge\eta s\), the
normal distance on \(B_{c\eta s}(X)\) is at least
\((1-C_d\delta)\mathcal D(X)-c\eta s\ge\eta s/2\).
Restricting the integral to this ball and dividing by \((c\eta s)^d\)
proves the normalized energy estimate.

For regularity, write \(v(Y)=u(X+sY)\) and \(b=c\eta/2\).
Then \(b^{-d}\int_{B_{2b}}|\nabla v|^2\le 2^d C_\eta\delta\).
Choose \(\delta_*\) so this is below \(\epsilon_{\mathrm{NV}}\).
By \cite[Theorem~2.1]{NV}, \(v\) is smooth on \(B_b\) with
\(\|\nabla v\|_\infty\le C_\eta\sqrt\delta\).
For \(p=m+1\), the equation bounds \(\|\Delta v\|_{L^p(B_b)}\)
by \(C_\eta\delta\), while \(\|v-v(0)\|_{L^p(B_b)}\le C_\eta\sqrt\delta\).
Interior \(W^{2,p}\) estimates and Sobolev embedding give
\(\|\nabla v\|_{C^{0,1-m/p}(B_{b/2})}\le C_\eta\sqrt\delta\).
The interior Schauder estimate, applied first to the equation and then
to its first derivative on smaller balls, gives
\(|D^2v(0)|+|D^3v(0)|\le C_\eta\sqrt\delta\)
\cite[Chapter~6 and Theorem~9.11]{GT}. Since \(\mathcal D(X)\le s\),
rescaling gives \eqref{jet:shell}.
\end{proof}

The same bound in terms of \(r\) holds on fixed enlargements of
shells where \(\mathcal D(X)\) is comparable to \(r\) and \(\mathcal D(X)\ge\eta \stopgraph (y)\).

\subsection{Summability of heat-mollified energy pinching}
\label{subsec:window-envelope}
An average of the pinching over neighboring centers controls changes
of scale in the moment construction.
Fix \(u\in W^{1,2}(\Omega,{N})\) stationary harmonic on the larger
ball \(\Omega\) of Definition~\ref{def:annular-data}. We use the annular
data \((\mathcal T,\stopgraph )\), with energy growth bound \(\Lambda_*\) and
smallness parameter \(\delta\). For the fixed heat profile \(\rho\) in
Definition~\ref{def:heat-pinching}, the kernel centered at \(v\) at
scale \(s\) is supported in \(B_{Q_\rho s}(v)\), where \(Q_\rho\ge2\)
depends only on \(\rho\). The number
\(\ell_{\mathcal T}\coloneqq(1+\operatorname{Lip}(\graphheight )^2)^{1/2}\) is a Lipschitz bound
for the parametrization of this center submanifold.

The factor \(K\) sets the graph ball radius and heat scale used in
the average. The stopping multiple \(M_c\) and upper radius \(r_0\)
give the condition \(M_c\stopgraph (x)<r\le r_0\).
The factor \(A\ge1\) sets the range of scales and distances for
comparison with a grid cube. We choose \(r_0\) after fixing these factors.

Recall that \(\graphheight :B_4^d\to\R^2\) defines the \emph{reference center submanifold} by
\[
 a_x=(x,\graphheight (x)),\quad \mathcal T=\{a_x:x\in B_4^d\}.
\]
The map \(x\mapsto a_x\) parametrizes \(\mathcal T\) with inverse
\(\pi_\parallel|_{\mathcal T}\) and satisfies
\[
 |x-y|\le |a_x-a_y|\le \ell_{\mathcal T}|x-y|\quad(x,y\in B_4^d).
\]
The centers \((x,c(x,r))\) in Lemma~\ref{lem:center} will be
constructed from these data at each scale.

Choose horizontal open sets \(U_0,U_1\) with
\[
 \overline{U_0}\subset U_1,\quad \overline{U_1}\subset B_4^d .
\]
The grid cubes meet \(U_0\), and the window labels lie in \(U_1\).
The radius bounds in Lemma~\ref{lem:envelope} keep the projected
graph balls in \(U_1\). The horizontal
margin between the two sets is
\[
 b\coloneqq\operatorname{dist}(\overline{U_0},\R^d\setminus U_1)>0.
\]

\begin{definition}\label{def:moment-window}
Fix \(M_c\ge 1\) and \(r_0>0\). For a horizontal label \(x\in U_1\),
let \(a_x=(x,\graphheight(x))\in\mathcal T\) be its reference center
and let \(\stopgraph(x)\) be the stopping radius at \(a_x\).
We call the pair \((x,r)\) an \emph{admissible window} if
\[
 M_c\stopgraph(x)<r\le r_0.
\]

Fix an enlargement factor \(K\ge 1\) and a constant \(C_K>0\)
depending only on \(K\). For an admissible window \((x,r)\), define
its \emph{averaged energy pinching} by
\begin{equation}\label{jet:E}
 P(x,r)\coloneqq
 \frac{C_K}{\mathcal H^d\bigl(\mathcal T\cap B_{Kr/2}(a_x)\bigr)}
 \int_{\mathcal T\cap B_{Kr/2}(a_x)}
   \left.s\,\partial_s\vartheta(v,s)\right|_{s=3Kr/2}
   \,\mathrm{d}\mathcal H^d(v).
\end{equation}
Here \(Kr/2\) is the radius of the ball over which the centers
\(v\in\mathcal T\) are averaged. At each such center, the
heat-energy pinching of Definition~\ref{def:heat-pinching}
is evaluated at the common scale \(3Kr/2\).
\end{definition}

The average in \eqref{jet:E} uses the portion of \(\mathcal T\) in
\(B_{Kr/2}(a_x)\).

Lemma~\ref{lem:center} uses \(M_c>2Q_\rho\) to choose
an intermediate scale divisor \(C_R\) with \(2Q_\rho<C_R<M_c\).

Define the two positive distances
\begin{align*}
 b_1&\coloneqq\operatorname{dist}(\overline{U_1},\R^d\setminus B_4^d),\\
 b_\Omega&\coloneqq\operatorname{dist}(\{a_x:x\in\overline{U_1}\},
                                          \R^m\setminus\Omega).
\end{align*}
Choose \(r_0\) so that
\begin{equation}\label{jet:window-margins}
 \frac{Kr_0}{2}<b_1,\quad
 \left(\frac12+\frac{3Q_\rho}{2}\right)Kr_0<b_\Omega,\quad
 \frac{3Kr_0}{2}\le20.
\end{equation}
For \(v\in\mathcal T\cap B_{Kr/2}(a_x)\), the second inequality
in \eqref{jet:window-margins} gives
\[
 B_{Q_\rho 3Kr/2}(v)\subset B_{(1/2+3Q_\rho/2)Kr}(a_x)\subset\Omega.
\]
For the comparison plane in Lemma~\ref{lem:window-plane}, the moment
supports lie in \(B_{R_1r}(a_x)\) and its condition \(3R_1<K/2\)
places this ball inside \(B_{Kr/2}(a_x)\).

On the graph ball in \eqref{jet:E}, if \(\delta\le1\) then
\[
 \stopgraph (\pi_\parallel v)\le \stopgraph (x)+\delta\frac{Kr}{2}
 <\frac{r}{M_c}+\delta\frac{Kr}{2}\le\frac{3Kr}{2}.
\]
The pinching bound in \eqref{jet:annular-data} therefore gives
\begin{equation}\tag{\ref*{jet:window-margins}a}\label{jet:pointwise-pinching}
 P(x,r)\le C_K\delta .
\end{equation}

The scale comparison used below follows from \eqref{jet:heat-identity}.
For \(0<s\le t\) with both heat supports in \(\Omega\), convexity of
\(\rho\) gives
\begin{equation}\label{jet:mon}
 s^m\pinch{v}{s}\le t^m\pinch{v}{t}.
\end{equation}
Indeed, the factor
\(-\rho'(|X-v|^2/(2s^2))\) increases as \(s\) increases.

For \(r/A\le s\le Ar\), we compare \(3Ks/2\) with the interval
\([2KAr,4KAr]\) and integrate in \(\mathrm{d}t/t\).

\begin{lemma}\label{lem:envelope}
Assume the annular data of Definition~\ref{def:annular-data}
and the window margins \eqref{jet:window-margins}. Let \(K,M_c,r_0\)
be the parameters in Definition~\ref{def:moment-window}, and
let \(\ell_{\mathcal T}=(1+\operatorname{Lip}(\graphheight )^2)^{1/2}\).
Fix \(A\ge1\) and set
\[
 R_{A,K}\coloneqq\frac{KA}{2}+\ell_{\mathcal T}\left(A+\frac{\sqrt d}{2}\right).
\]
Choose \(r_0\) small enough that
\[
 (R_{A,K}+\sqrt d/2)r_0<b,\quad
 4Q_\rho KAr_0<b_\Omega,\quad 4KAr_0\le20.
\]
For a horizontal cube \(I\) of side \(0<r\le r_0\) meeting \(U_0\),
let \(x_I\) be its center and define the \emph{pinching envelope} by
\[
 \mathcal P_{r,I}^{[A]}\coloneqq r^{-d}
 \int_{\mathcal T\cap B_{R_{A,K}r}(a_{x_I})}
 \int_{2KAr}^{4KAr} \pinch{v}{t}\,\frac{\mathrm{d}t}{t}\,\mathrm{d}\mathcal H^d(v).
\]
For any admissible \((y,s)\) satisfying
\[
 r/A\le s\le Ar,\quad \operatorname{dist}(y,I)<Ar,
\]
there is a constant \(C\), depending only on \(m,A,K,\ell_{\mathcal T}\), such that
\begin{equation}\label{jet:envelope}
 P(y,s)\le C\mathcal P_{r,I}^{[A]}.
\end{equation}
When \(\delta\le1\), the constant can be chosen to depend only on
\(m,A,K\).

Set \(v_j\coloneqq2^{-j}r_0\), \(j\ge0\), and fix a nested grid
of half-open dyadic cubes with top side \(r_0\).
At each such scale \(r\), let \(\mathcal I_r\) consist of the grid
cubes \(I\) of side \(r\) that meet \(U_0\), with horizontal volume
\(|I|=r^d\). Here and below \(|I|\) denotes the Lebesgue measure of a horizontal cube. There is a constant \(C\), depending only on
\(m,A,K,\ell_{\mathcal T},\rho,\Lambda_*\), such that
\begin{equation}\label{jet:envelope-sum}
 \sum_{j\ge0}\sum_{I\in\mathcal I_{v_j}}
   |I|\mathcal P_{v_j,I}^{[A]}
 \le C\mathcal L^d(U_1).
\end{equation}
\end{lemma}

\begin{proof}
The distance from \(y\) to \(x_I\) is at most
\((A+\sqrt d/2)r\). The graph Lipschitz bound and \(s\le Ar\) give
\(\mathcal T\cap B_{Ks/2}(a_y)\subset
\mathcal T\cap B_{R_{A,K}r}(a_{x_I})\). The first two margins keep
the larger graph ball over \(U_1\) and the enlarged heat supports
inside \(\Omega\). Projection of the graph ball contains
\(B^d_{Ks/(2\ell_{\mathcal T})}(y)\), so its \(\mathcal H^d\)-measure
is at least \(c_{d,K,A,\ell_{\mathcal T}}r^d\).

For \(2KAr\le t\le4KAr\) we have \(3Ks/2<t\) and
\(t/(3Ks/2)\le 8A^2/3\). By \eqref{jet:mon},
\(\left. h\partial_h\vartheta(v,h)\right|_{h=3Ks/2}\le(8A^2/3)^m\pinch{v}{t}\).
Average in \(\mathrm{d}t/t\) on this interval and apply the preceding
inclusion and measure bound in \eqref{jet:E}.

At fixed \(r\), each graph point lies in at most
\(C_d(1+R_{A,K})^d\) of the enlarged graph balls: the corresponding
cube centers are within \(R_{A,K}r\) of its projection.
The intervals \([2KAr,4KAr]\) have disjoint interiors over the
dyadic radii. Since \(|I|=r^d\), Tonelli therefore
bounds the sum by
\[
 C\int_{\mathcal T\cap\pi_\parallel^{-1}(U_1)}
     \int_0^{4KAr_0}\pinch{v}{t}\,\frac{\mathrm{d}t}{t}\,
       \mathrm{d}\mathcal H^d(v).
\]
For \(T=4KAr_0\), the inner integral is at most
\(\vartheta(v,T)\le\rho(0)Q_\rho^d\Lambda_*\), by monotonicity
and the energy growth bound. The graph area bound
\(\mathcal H^d(\mathcal T\cap\pi_\parallel^{-1}(U_1))
 \le\ell_{\mathcal T}^d\mathcal L^d(U_1)\) proves the claim.
\end{proof}

\subsection{Local chord planes and the approximating submanifold}
Keep the map \(u\), the annular data and the admissible windows of
Section~\ref{subsec:window-envelope}. We select graph points whose
radial estimates determine a comparison plane.

\begin{lemma}\label{lem:window-plane}
Fix \(R_1\ge3\) so that \(B_{R_1r}(a_x)\) contains the supports
in the moment estimates. Assume the enlargement \(K\) in
\eqref{jet:E} satisfies \(K/2>\max\{3R_1,\ell_{\mathcal T}\}\).
Assume the margins \eqref{jet:window-margins}.

For each admissible \((x,r)\) there is an affine \emph{chord plane}
\(b'+\chordplane\) of dimension \(d\) meeting the vertical fiber
\(\{x\}\times\R^2\) exactly at \(b'\).
Its slope over the horizontal plane and the intercept satisfy
\[
 \operatorname{slope}(b'+\chordplane )\le C_d\delta,\quad
 |b'-a_x|\le C_d\delta r .
\]
The splitting estimate is
\begin{equation}\label{jet:splitting}
 r^{-d}\int_{B_{R_1r}(a_x)}
 \left(|\pi_{\chordplane}\nabla u|^2+r^{-2}|\pi_{\chordplane ^\perp}(X-b')|^2|\nabla u|^2\right)\mathrm{d}X
 \le C_K P(x,r).
\end{equation}
On the same ball,
\[
  r^{-d-2}\int_{B_{R_1r}(a_x)}|\nabla u(X)[X-b']|^2\,\mathrm{d}X
       \le C_K P(x,r).
\]
The constant \(C_d\) is dimensional and \(C_K\) depends only on \(m,K\),
and \(\rho\).
\end{lemma}

\begin{figure}[htbp]
\centering
\iflatexml
\includegraphics[width=\linewidth]{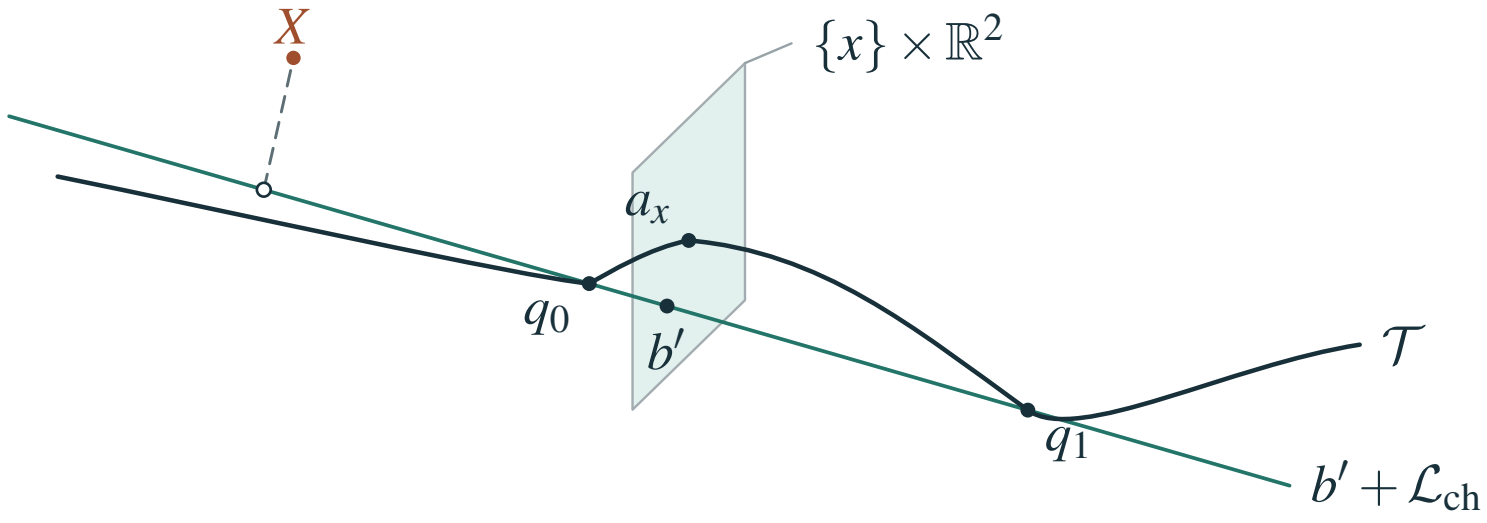}%
\else
\begin{tikzpicture}[annular figure,
  x={(.90631cm,-.19186cm)},y={(0cm,.89101cm)},z={(-.42262cm,-.41146cm)},
  line cap=round,line join=round,font=\small]
  \coordinate (reference) at (0,0,0);
  \coordinate (intercept) at (0,-.33,.34);
  \coordinate (q0) at (-.55,-.264,.3785);
  \coordinate (q1) at (2.55,-.636,.1615);
  \coordinate (foot) at (-2.85,.012,.5395);
  \coordinate (test-point) at (-2.76615,.877,.2545);

  \draw[fill=winPale,draw=winInk!40,line width=.45pt]
    (0,-.85,-.88) -- (0,.91,-.88) -- (0,.91,.88)
    -- (0,-.85,.88) -- cycle;
  \draw[winInk!45,line width=.45pt]
    (0,.91,-.88) -- ++(.34,.22,0)
    node[right,winInk] {$\{x\}\times\R^2$};

  \draw[winTeal,line width=.7pt] (-4.65,.228,.6655) -- (4.4,-.858,.032)
    node[right,winInk] {$b'+\chordplane $};
  \draw[winInk,line width=.85pt]
    (-4.55,-.45,.12)
    .. controls (-3.35,-.40,.19) and (-1.05,-.31,.40) .. (q0)
    .. controls (-.42,-.17,.34) and (-.22,-.04,.13) .. (reference)
    .. controls (.88,.01,-.20) and (1.60,-.31,-.05) .. (q1)
    .. controls (2.95,-.773,.25) and (3.91,-.12,-.08) .. (4.78,.14,-.25)
    node[right] {$\mathcal T$};

  \draw[densely dashed,winInk!70,line width=.55pt] (foot) -- (test-point);
  \draw[fill=white,line width=.5pt] (foot) circle[radius=1.3pt];
  \fill[winRust] (test-point) circle[radius=1.35pt]
    node[above=1.5pt,inner sep=1pt] {$X$};
  \fill (q0) circle[radius=1.4pt]
    node[below left=2pt,inner sep=1pt] {$q_0$};
  \fill (q1) circle[radius=1.4pt]
    node[below right=2pt,inner sep=1pt] {$q_1$};
  \fill (reference) circle[radius=1.4pt]
    node[above left=2pt,inner sep=1pt] {$a_x$};
  \fill (intercept) circle[radius=1.4pt]
    node[below=3pt,inner sep=1pt] {$b'$};
\end{tikzpicture}
\fi
\caption{For \(m=3\), the chord through the selected centers
\(q_0,q_1\) determines the comparison line \(b'+\chordplane\).
The point \(b'\) is its intercept over \(x\), \(a_x\) is the
reference center, and \(X\) is a point at which the distance to
the line is measured.}
\label{fig:comparison-plane}
\end{figure}

\begin{proof}
We first choose the points that span the plane. For
\(1/2\le\ell\le1\) and \(\epsilon>0\) with
\(\ell\ell_{\mathcal T}+\epsilon<K/2\), write
\(x_i=x+\ell r e_i\) for the standard horizontal vectors
\(e_1,\ldots,e_d\), with \(e_0=0\). Set
\[
 S=\mathcal T\cap B_{Kr/2}(a_x),\qquad
 S_i=\mathcal T\cap B_{\epsilon r}(a_{x_i}).
\]
The window margins give \(B_{\epsilon r}^d(x_i)\subset B_4^d\).
The graph Lipschitz bound gives \(S_i\subset S\). Projection of
\(S_i\) contains \(B_{\epsilon r/\ell_{\mathcal T}}^d(x_i)\);
the graph area bound on \(S\) therefore gives
\[
 \frac{\mathcal H^d(S)}{\mathcal H^d(S_i)}
 \le \ell_{\mathcal T}^{2d}\Big(\frac{K}{2\epsilon}\Big)^d .
\]
Averaging \eqref{jet:E} at \(s=3Kr/2\) selects \(q_i\in S_i\)
with \(\pinch{q_i}{s}\le C_{m,K,\epsilon}P(x,r)\). Here
\(\ell_{\mathcal T}<K\) follows from the choice of \(\ell\).
For \(X\in B_{Kr}(a_x)\) we have \(|X-q_i|\le s\), so the heat
weight \(-\rho'\) is bounded below by \(e^{-1/2}\rho(0)\).
Equation~\eqref{jet:heat-identity} gives
\begin{equation}\label{jet:selected-centers}
 \int_{B_{Kr}(a_x)}|\nabla u(X)[X-q_i]|^2\,\mathrm{d}X
 \le C_{K,\epsilon}r^{d+2} P(x,r)\quad(0\le i\le d).
\end{equation}
The constant \(C_{K,\epsilon}\) depends only on \(m,K,\epsilon\), and \(\rho\).

\emph{The chord plane and its intercept.}
Set \(\epsilon_0\coloneqq(32\sqrt d)^{-1}\). Since
\(\ell_{\mathcal T}<K/2\) and \(K/2>3R_1\ge9\), we have
\(\ell_{\mathcal T}/2+\epsilon_0<K/2\).
Use this selection with \(\ell=1/2\) and \(\epsilon=\epsilon_0\).
The points \(q_i=(y_i,\graphheight(y_i))\) satisfy
\(|y_i-x_i|\le |q_i-a_{x_i}|<\epsilon_0r\), where
\(x_i=x+\tfrac r2 e_i\) and \(e_0=0\).
Let \(V\) have columns \((q_i-q_0)/r\) for \(1\le i\le d\).
Write its horizontal block as \(\mathsf A:\R^d\to\R^d\) and its
vertical block as \(\mathsf N:\R^d\to\R^2\). We have
\begin{align*}
 \left|\mathsf A e_i-\tfrac12 e_i\right|
 &=\left|\frac{y_i-y_0}{r}-\tfrac12 e_i\right|
 \le\frac{|y_i-x_i|+|y_0-x|}{r}\le2\epsilon_0 ,\\
 |\mathsf N e_i|
 &=\frac{|\graphheight (y_i)-\graphheight (y_0)|}{r}
 \le(\tfrac12+2\epsilon_0)\operatorname{Lip}(\graphheight ).
\end{align*}
The column estimates give
\[
 \|\mathsf A-\tfrac12 I_d\|_{\mathrm{op}}\le2\sqrt d\,\epsilon_0\le\tfrac14,
 \quad
 \|\mathsf N\|_{\mathrm{op}}\le C_d\operatorname{Lip}(\graphheight ).
\]
For \(w\in\R^d\), we have
\[
 |Vw|\ge|\mathsf A w|\ge\tfrac14|w|.
\]
Thus \(\mathsf A\) is invertible with
\(\|\mathsf A^{-1}\|_{\mathrm{op}}\le4\), and
\(\sigma_{\min}(V)\ge1/4\).
The plane \(\chordplane \coloneqq\operatorname{im}V\) is the graph of
\(\mathsf N\mathsf A^{-1}\). Its slope satisfies
\[
 \|\mathsf N\mathsf A^{-1}\|_{\mathrm{op}}
 \le C_d\operatorname{Lip}(\graphheight )\le C_d\delta.
\]
Let \(b'\) be the intersection of \(q_0+\chordplane \) with the vertical fiber
above \(x\), as in Figure~\ref{fig:comparison-plane}. We have
\[
 b'\coloneqq\bigl(x,\graphheight (y_0)+\mathsf N\mathsf A^{-1}(x-y_0)\bigr).
\]
Since \(|x-y_0|<\epsilon_0 r\), we obtain
\[
 |b'-a_x|
 \le |\graphheight (y_0)-\graphheight (x)|+\|\mathsf N\mathsf A^{-1}\|_{\mathrm{op}}|x-y_0|
 \le C_d\operatorname{Lip}(\graphheight )\epsilon_0 r\le C_d\delta r .
\]

\emph{The splitting estimate.}
Take \(a\coloneqq(R_1+\epsilon_0)/2\ge1\).
For \(X\in B_{R_1r}(a_x)\) one has
\[
 |X-q_0|\le |X-a_x|+|a_x-q_0|<(R_1+\epsilon_0)r=2ar .
\]
For \(X\in B_{6ar}(q_0)\) one has
\[
 |X-a_x|\le |X-q_0|+|q_0-a_x|
 <(6a+\epsilon_0)r=(3R_1+4\epsilon_0)r<Kr .
\]
These bounds and the window margins give
\[
 B_{R_1r}(a_x)\subset B_{2ar}(q_0),\quad
 B_{6ar}(q_0)\subset B_{Kr}(a_x)\subset\Omega.
\]
Thus \eqref{jet:selected-centers} gives
\[
 \int_{B_{6ar}(q_0)}|\nabla u(X)[X-q_i]|^2\,\mathrm{d}X
 \le C_{K,\epsilon_0}r^{d+2}P(x,r)\quad(0\le i\le d).
\]
Set \(n\coloneqq\pi_{\chordplane ^\perp}(X-q_0)\).
Part~(i) of Lemma~\ref{lem:chord-energy} and \(\sigma_{\min}(V)\ge1/4\) give
\[
 \int_{B_{6ar}(q_0)}
 \left(|\pi_{\chordplane}\nabla u|^2+r^{-2}|\nabla u(X)[n]|^2\right)\mathrm{d}X
 \le C_K r^d P(x,r).
\]
Here \(\epsilon_0\) is dimensional and \(a<K/6\).
Part~(ii) of the same lemma gives
\[
 \int_{B_{2ar}(q_0)} r^{-2}|n|^2|\nabla u|^2\,\mathrm{d}X
 \le C_K r^d P(x,r).
\]
Since \(b'-q_0\in \chordplane \), we have \(n=\pi_{\chordplane ^\perp}(X-b')\).
Adding the tangential estimate on \(B_{R_1r}(a_x)\) gives
\eqref{jet:splitting}.

\emph{The radial estimate.}
On \(B_{R_1r}(a_x)\), the intercept bound and \(\ell_{\mathcal T}<K/2\) give
\[
 |X-b'|\le (R_1+C_d\operatorname{Lip}(\graphheight )\epsilon_0)r\le C_{m,K}r .
\]
Splitting \(X-b'\) into its tangential and normal components gives
\begin{align*}
 |\nabla u(X)[X-b']|^2
 &\le 2|\pi_{\chordplane}(X-b')|^2|\pi_{\chordplane}\nabla u|^2
       +2|\pi_{\chordplane ^\perp}(X-b')|^2|\nabla u|^2\\
 &\le C_K r^2\left(
 |\pi_{\chordplane}\nabla u|^2+r^{-2}|\pi_{\chordplane ^\perp}(X-b')|^2|\nabla u|^2\right).
\end{align*}
Integrating and using \eqref{jet:splitting} gives
\[
 r^{-d-2}\int_{B_{R_1r}(a_x)}|\nabla u(X)[X-b']|^2\,\mathrm{d}X
 \le C_K P(x,r).
\]
This is the radial estimate.
\end{proof}

Fix a nonnegative radial \(k\in C_c^\infty(\R^m)\). Let \(k=1\)
on \(B_1\) and take its support in \(B_2\). For \(B_{2r}(b)\subset\Omega\),
define the \emph{localized first moment} of \(\mathrm{d}\mu=|\nabla u|^2\,\mathrm{d}X\) at \(b\) by
\begin{equation}\tag{\ref*{jet:splitting}a}\label{jet:moment-definition}
 \mathfrak m(b,r)\coloneqq r^{-d}\int_{B_{2r}(b)}(X-b)k((X-b)/r)\,\mathrm{d}\mu(X).
\end{equation}
Write \(\mathfrak m_u\) when identifying the map matters.

For a smooth radial function \(H(X)=H_b(|X-b|)\) supported in a
concentric ball compactly contained in \(\Omega\), put
\(\varphi(X)=-\int_{|X-b|}^{\infty}sH_b(s)\,\mathrm{d}s\).
Then \(\nabla\varphi=(X-b)H\), and \(\varphi\) is smooth and
supported in the same ball. Testing \eqref{eq:harmonic-and-stationary}
with \(\varphi e\), for any constant vector \(e\), gives
\begin{equation}
  \int_{\Omega}(X-b)\cdot e\,H\,\mathrm{d}\mu
    =2\int_{\Omega}H\big\langle \nabla u(X)[X-b],\nabla u(X)[e]\big\rangle\,\mathrm{d}X .
 \label{jet:moment}
\end{equation}

To select a center on each fiber, we solve for the zero of the
vertical moment near the reference center. Its vertical derivative
is uniformly negative there.
\begin{lemma}\label{lem:center}
Assume \(M_c>2Q_\rho\) and the hypotheses of Lemma~\ref{lem:window-plane},
including \eqref{jet:window-margins}. Fix \(c_*>0\) sufficiently small.
For sufficiently small \(\delta\), every admissible \((x,r)\) has
a unique \emph{moment center} \(b(x,r)=(x,c(x,r))\) in the
vertical disk of radius \(c_*r\) about \(a_x\), characterized by
\begin{equation}
 \pi_\perp\mathfrak m(b,r)=0 .
 \label{jet:root}
\end{equation}
The center depends smoothly on \(x,r\). For the intercept \(b'\) in
Lemma~\ref{lem:window-plane}, one has 
\[
|b-b'|\le Cr\sqrt{P(x,r)}.
\]
The constant \(C\) and the smallness threshold for \(\delta\) depend
only on \(m,K,\epsilon_0^{\mathrm{ann}},\Lambda_*,\rho,k\).
\end{lemma}

\begin{proof}
Put \(P=P(x,r)\). We first prove that for vertical \(\omega\) and
\(b\in\{x\}\times\R^2\) with \(|b-a_x|<2c_*r\),
\begin{equation}\label{eq:vertical-moment-derivative}
 \langle\pi_\perp D_b\mathfrak m(b,r)[\omega],\omega\rangle
 \le -c|\omega|^2 .
\end{equation}
Here \(D_\perp\mathfrak m\) denotes differentiation in
the vertical variable at fixed \(r\). The constant \(c>0\) and the
thresholds depend only on the data in the statement.
Choose \(2Q_\rho<C_R<\min\{M_c,4Q_\rho\}\). Then
\[
 B_{Q_\rho r/C_R}(a_x)\subset B_{r/2}(a_x),\quad
 \stopgraph (x)<r/M_c<r/C_R.
\]
Monotonicity and Definition~\ref{def:annular-data} give
\(\vartheta(a_x,r/C_R)\ge\epsilon_0^{\mathrm{ann}}\). The heat profile satisfies
\(0\le\rho(t)\le\rho(0)\) for \(t\ge0\).
For \(|b-a_x|<2c_*r\) and \(c_*<1/8\), the heat support
ball lies in \(B_r(b)\), where \(k((X-b)/r)=1\). It follows that
\[
 r^{-d}\int_{B_{2r}(b)}k((X-b)/r)\,\mathrm{d}\mu(X)
 \ge\frac{\epsilon_0^{\mathrm{ann}}}{\rho(0)C_R^d}
 \ge\frac{\epsilon_0^{\mathrm{ann}}}{\rho(0)(4Q_\rho)^d}\eqqcolon c_0>0.
\]

Write \(b=b'+(0,v)\) on this disk.
For small enough \(\delta\), Lemma~\ref{lem:window-plane} gives
\(|b'-a_x|\le c_*r\), so \(|v|\le3c_*r\).

Write \(\xi=(X-b)/r\), \(z_b=\pi_\perp(X-b)\), and
\(\nabla k(\xi)=\kappa_k(\xi)\xi\) with \(\kappa_k\) bounded.
Set \(m_k=r^{-d}\int_{B_{2r}(b)}k(\xi)\,\mathrm{d}\mu\).
Differentiating \eqref{jet:moment-definition} on \(L_{\mathcal A}^{\perp}\) gives
\[
 \pi_\perp D_\perp\mathfrak m+m_k I_2
 =-r^{-d-2}\int_{B_{2r}(b)}\kappa_k(\xi)z_b\otimes z_b\,\mathrm{d}\mu .
\]

The slope bound, the radius bound, and the shift give
\[
 \|\pi_\perp-\pi_{\chordplane ^\perp}\|_{\mathrm{op}}\le C\delta,\quad
 B_{2r}(b)\subset B_{R_1r}(a_x),\quad X-b=(X-b')-(0,v).
\]
Thus \eqref{jet:splitting} and the energy growth bound give
\[
 \left|\pi_\perp D_\perp\mathfrak m+m_k I_2\right|
 \le C r^{-d-2}\int_{B_{2r}(b)}|\pi_\perp(X-b)|^2\,\mathrm{d}\mu
 \le C(P+\delta+|v/r|^2).
\]
Choose \(c_*\) so that \(9Cc_*^2<c_0/4\). By \eqref{jet:pointwise-pinching},
\(P\le C_K\delta\). Decrease \(\delta\) so that \(C(P+\delta)\le c_0/4\).

This proves \eqref{eq:vertical-moment-derivative}, with \(c=c_0/2\).

Set \(\mathcal B=B_{2r}(b')\), which lies in
\(B_{R_1r}(a_x)\) for small \(\delta\). The two bounds of
Lemma~\ref{lem:window-plane} and the energy growth bound give
\[
 |\pi_{\chordplane^\perp}\mathfrak m(b',r)|
 \le C r^{-d}\left(\int_{\mathcal B}
      |\pi_{\chordplane^\perp}(X-b')|^2\,\mathrm{d}\mu\right)^{1/2}
      \mu(\mathcal B)^{1/2}
 \le Cr\sqrt{P}.
\]
For the tangential projection use \eqref{jet:moment} with
\(H=k((X-b')/r)\). The radial and tangential \(L^2\) estimates
in Lemma~\ref{lem:window-plane} bound this projection by \(CrE\).
By \eqref{jet:pointwise-pinching} we can take \(P\le1\).
Thus the vertical moment \(F=\pi_\perp\mathfrak m(\cdot,r)\)
satisfies \(|F(b')|\le Cr\sqrt P\).

Write \(k(\xi)=k_0(|\xi|)\), set \(K_0(s)=\int_s^\infty t k_0(t)\,\mathrm{d}t\),
and let
\[
 \Phi(b)=r^{-d}\int K_0(|X-b|/r)\,\mathrm{d}\mu(X).
\]
On the fixed vertical fiber \(\nabla_{\mathrm{vert}}\Phi=r^{-2}F\).
Estimate~\eqref{eq:vertical-moment-derivative} makes \(\Phi\) strictly concave on the
vertical disk of radius \(c_*r\) about \(a_x\). If \(P=0\), \(b'\) is
its critical point. Otherwise choose \(A>C/c\), where \(c\) is the
constant in the derivative bound. For \(\delta\) small,
\(\overline B_{Ar\sqrt P}(b')\) in the fiber lies in that disk by the
intercept and pinching bounds. On its boundary the derivative along
the outward vector \(v=b-b'\) has the sign of
\[
 \langle F(b'+v),v\rangle
 \le (Cr\sqrt P-c|v|)|v|<0.
\]
The maximum on the closed smaller disk is therefore interior.
It is the unique critical point in the original disk and satisfies
\(|b-b'|\le Ar\sqrt P\). The kernels are smooth with support compactly
inside \(\Omega\) near each root. The vertical derivative of \(F\) is
invertible there, so the implicit function theorem gives a smooth
local center in \((x,r)\). Uniqueness on the disks identifies these
local centers on the admissible windows.
\end{proof}

The same estimates hold with the radial vector based at the moment
center. More precisely, set \(v=X-b\) and use the plane and radius
\(R_1\) of Lemma~\ref{lem:window-plane}. Then
\begin{equation}\label{jet:moment-bounds}
 r^{-d}\int_{B_{R_1r}(a_x)}\left(|\pi_{\chordplane}\nabla u|^2+r^{-2}|\nabla u(X)[v]|^2
           +r^{-2}|\pi_{\chordplane ^\perp}v|^2 |\nabla u|^2\right)\mathrm{d}X\le CP(x,r).
\end{equation}
Indeed, write \(v=(X-b')+(b'-b)\). Lemma~\ref{lem:window-plane}
bounds the terms based at \(b'\), and the additional terms are bounded by
\[
 Cr^{-d-2}|b-b'|^2\mu(B_{R_1r}(a_x))\le CP(x,r)
\]
by Lemma~\ref{lem:center} and energy growth. The constant has the
same dependence as in Lemma~\ref{lem:center}.

\section{Geometric error and summability for the moving centers}
\label{sec:center-error}

Throughout we assume the annular and window hypotheses of
Lemma~\ref{lem:center}. At each admissible scale the center equation \eqref{jet:root} gives a
graph \(\mathcal T_r\) parametrized by \(b(x,r)=(x,c(x,r))\).
The angular equation in Section~\ref{jet:angular} differentiates its
normal circles twice, both in the horizontal variables and in
the logarithmic scale \(t=\log(r_0/r)\). We identify the resulting errors
and show that their sum over scales is bounded by the energy pinching
from Section~\ref{jet:centers}. Throughout, \(D_x\) holds \(r\) fixed
and \(\partial_t=-r\partial_r\) holds \(x\) fixed for functions of \((x,r)\).

\subsection{Geometric error in the normal circle parametrization}

\begin{definition}\label{def:circle-geometry}
For each admissible \((x,r)\), the vectors \(\partial_i b=(e_i,\partial_i c)\)
span the tangent plane to \(\mathcal T_r\) at \(b(x,r)\).
Writing \(\mathsf A=D_xc(x,r)\), their Gram matrix and its inverse are
\[
 G=(\langle\partial_i b,\partial_j b\rangle)_{i,j=1}^d
   =I_d+\mathsf A^T\mathsf A,
 \qquad (G^{ij})=G^{-1}.
\]
The columns of
\[
 \mathsf E(x,r)=
 \begin{pmatrix}-\mathsf A^T\\ I_2\end{pmatrix}
 (I_2+\mathsf A\mathsf A^T)^{-1/2}
\]
form an oriented orthonormal basis of the normal plane, where the
inverse square root is positive definite. For
\(q(\theta)=(\cos\theta,\sin\theta)^T\), set
\[
 n(x,r,\theta)=\mathsf E(x,r)q(\theta),
 \qquad Y(x,r,\theta)=b(x,r)+r\,n(x,r,\theta).
\]
As \(\theta\) ranges over \(\mathbb R/2\pi\mathbb Z\), \(Y\) traces the \emph{normal circle} of radius \(r\) centered at \(b(x,r)\).
\end{definition}

Fix an admissible \((x_*,r_*)\). A subscript \(*\) denotes evaluation
there. Keep its affine tangent plane fixed and vary the radius, setting
\[
 \widehat Y(x,t,\theta)
 =b_*+(D_xb)_*(x-x_*)+r(t)n_*(\theta),\qquad r(t)=r_0e^{-t}.
\]
Put \(Z=Y(x,r(t),\theta)-\widehat Y(x,t,\theta)\). At the chosen
window \(Z=0\) for every \(\theta\), and direct differentiation gives
\[
 \begin{aligned}
 Z_t&=b_t+r n_t, & Z_{tt}&=b_{tt}-2r n_t+r n_{tt},\\
 Z_i&=r n_i,      & Z_{ij}&=b_{ij}+r n_{ij}.
 \end{aligned}
\]
Here \(r=r_*\), and subscripts \(i,j\) denote horizontal derivatives.
The common radial velocity \(-rn\) has canceled. Dividing the scale
derivatives by \(r\) gives the center terms \(|c_t|/r,|c_{tt}|/r\).
Since \(n\) depends smoothly on \(D_xc\), its scale derivatives
involve \(D_xc_t,D_xc_{tt}\). Applying the horizontal derivatives
in units of \(r\) gives \(rD_x^2c\) and \(r^2D_x^3c\).
To sum the spatial errors, we also measure \(rD_x^2c_t\), which
controls the change of \(D_x^2c\) between scales. Every term
vanishes when the center graph is a fixed affine plane.

\begin{definition}\label{def:center-beta}
On each admissible window, define the \emph{geometric error} by
\begin{equation}\label{jet:beta}
 \beta(x,r)=
 \frac{|c_t|+|c_{tt}|}{r}
 +|D_xc_t|+|D_xc_{tt}|
 +r|D_x^2c|+r^2|D_x^3c|+r|D_x^2c_t|.
\end{equation}
For \(A\ge1\) and a horizontal cube \(I\in\mathcal I_r\) of
Lemma~\ref{lem:envelope}, let \(\beta_{r,I}^{[A]}\) be the
supremum of \(\beta(y,s)\) over admissible \((y,s)\) with
\(\operatorname{dist}(y,I)<Ar\) and \(r/A<s<Ar\).
We take an empty supremum to be zero.
\end{definition}

\begin{lemma}\label{lem:circle-derivatives}
At the chosen window, for \(k=0,1\),
\[
 |\partial_\theta^k L(Y-\widehat Y)|\le C_m r_*\beta(x_*,r_*),
 \qquad L\in\{\partial_t,\partial_t^2,r_*\partial_i,
                         r_*^2\partial_i\partial_j\},
\]
provided \(|D_xc|+\beta\le1\) there. For sufficiently small
\(\delta\) this condition holds at every admissible window by
Lemma~\ref{lem:center-drift} below and \eqref{jet:pointwise-pinching}.
\end{lemma}

\begin{proof}
For \(|D_xc|\le1\), the first two derivatives of the frame as a
function of \(D_xc\) are dimensionally bounded. The chain rule gives
\[
 |n_t|+|n_{tt}|+r|D_xn|+r^2|D_x^2n|\le C_m(\beta+\beta^2).
\]
The quadratic terms come from differentiating the frame twice.
The same bound holds with \(q(\theta)\) replaced by \(q'(\theta)\).
Inserting these bounds into the four formulas for \(Z\) proves the
claim, since \(\partial_\theta\) annihilates the center terms.
\end{proof}

\subsection{The gain from differentiating the moment in scale}

Write \(P=P(x,r)\) for the averaged pinching in \eqref{jet:E}.
Section~\ref{jet:centers} controls its sum over scales. We need a
bound linear in \(P\) for derivatives containing \(\partial_t\), since
summing a bound of order \(\sqrt P\) would lose this control.
We first prove the linear bound for the moment at a fixed center,
then transfer it to its moving zero.

At a given window hold the comparison plane \(\chordplane\) of
Lemma~\ref{lem:window-plane} fixed and write
\(v=X-b=p+z\in\chordplane\oplus\chordplane^\perp\).
Subscripts on \(D_b\) indicating a plane restrict the center
derivatives to directions in that plane. With the center held fixed,
\(\partial_t^\ell\mathfrak m=r^{-d}\int vK_\ell(v/r)\,\mathrm d\mu\),
where \(K_0=k\) and \(K_\ell=(d+v\cdot\nabla)K_{\ell-1}\) for
\(\ell=1,2\). These kernels are radial and supported in \(B_2\).
For \(\widetilde u(X)=u(b+rX)\), a change of variables gives
\begin{equation}\tag{\ref*{jet:moment-bounds}a}\label{jet:moment-rescaling}
 \mathfrak m_{\widetilde u}(h,\sigma)
     =r^{-1}\mathfrak m_u(b+rh,r\sigma).
\end{equation}
We therefore work at unit radius, retaining \(P\) from the original
window.

\begin{lemma}\label{lem:scale-moment}
Under the hypotheses of Lemmas~\ref{lem:window-plane} and
\ref{lem:center}, take the plane and moment center of an admissible
window \((x,r)\). Rescale to \(r=1\) and evaluate at that center,
holding \(b\) fixed in the time derivatives. Then
\begin{equation}
 |D_{\chordplane}^j\partial_t \mathfrak m|+|D_{\chordplane}^j\partial_t^2 \mathfrak m|\le CP
 \quad(0\le j\le3).\label{jet:pure}
\end{equation}
Without a scale derivative the bound is
\[
 |D_{\chordplane}^j \mathfrak m|\le C\sqrt P\quad(1\le j\le3).
\]
With one normal direction or arbitrary ambient directions, respectively,
we have for \(\ell=1,2\)
\begin{equation}
 \begin{aligned}
 |D_{\chordplane ^\perp}D_{\chordplane}^j\partial_t^\ell \mathfrak m|&\le C\sqrt P\quad(0\le j\le2),\\
 |D_b^j \mathfrak m|+|D_b^j\partial_t^\ell \mathfrak m|&\le C_j\quad(0\le j\le4).
 \end{aligned}
 \label{jet:mixed}
\end{equation}
The constant \(C\)
depends only on \(m,K,\epsilon_0^{\mathrm{ann}},\Lambda_*,\rho,k\). The constants
\(C_j\) depend only on \(m,j,\Lambda_*,k\) and are uniform over the
windows and comparison directions.
\end{lemma}

\begin{proof}
Write \(D_p^j\) for any product of \(j\) derivatives in unit
tangential directions in the kernel variable. For a unit
\(e\in\chordplane\), apply \eqref{jet:moment} with \(H=K_\ell\)
and differentiate in the center. Each term is the integral of a
bounded kernel times \(\langle\nabla u[e],\nabla u[v]\rangle\)
or \(\langle\nabla u[e],\nabla u[w]\rangle\) with \(w\in\chordplane\)
a unit vector. Both factors have \(L^2\) norm at most \(C\sqrt P\)
by \eqref{jet:moment-bounds}. This gives \(CP\) for the tangential
components, also when \(\ell=0\).

For a normal component the differentiated integrand, up to sign, is
\(z_\gamma D_p^j K_\ell(p,z)\). The height bound
\(\int |z|^2\,\mathrm d\mu\le CP\) on the comparison ball and the
mass bound give \(C\sqrt P\) directly. For \(\ell=1,2\) we gain
the second factor of \(\sqrt P\) from stationarity. Take
\(g(z)=z_\gamma\chi(z)\), with \(\chi=1\) on \(B_{1/4}\) and
\(\chi\in C_c^\infty(B_{1/2})\). Evenness of the kernel in \(z\)
and Taylor's formula give
\[
 |z_\gamma D_p^jK_\ell(p,z)-g(z)D_p^jK_\ell(p,0)|\le C|z|^2.
\]
All tests here lie in the comparison ball of \eqref{jet:moment-bounds},
since \(\sqrt{4+1/4}+c_*<3\le R_1\). The integrated error is thus
\(O(P)\).

To estimate the remaining integral, let \(T\) be the negative of
the stress in \eqref{eq:harmonic-and-stationary}. For tangential
indices \(i,j\), write
\begin{equation}\tag{\ref*{jet:moment-bounds}b}\label{jet:moment-stress-blocks}
 T_{ab}=\tfrac12|\nabla u|^2\delta_{ab}-\langle\partial_a u,\partial_b u\rangle,
 \quad \bar T=d^{-1}\textstyle\sum_i T_{ii},\quad
 T^\circ_{ij}=T_{ij}-\bar T\delta_{ij}.
\end{equation}
Stationarity gives \(\operatorname{div}T=0\). Differentiating this identity gives
\(\partial_i\partial_jT_{ij}=\partial_\alpha\partial_\nu T_{\alpha\nu}\),
where the indices \(\alpha,\nu\) are normal. Testing against a smooth
compactly supported normal function \(g\) gives the horizontal
distributional identity
\begin{equation}\label{jet:stress}
 \Delta_p\int g\bar T\,\mathrm dz
 =\int (\partial_\alpha\partial_\nu g)T_{\alpha\nu}\,\mathrm dz
   -\partial_i\partial_j\int g T^\circ_{ij}\,\mathrm dz .
\end{equation}
For a scale derivative we can write \(K_\ell(p,0)=\Delta_p\Psi(p)\)
with a smooth compactly supported primitive. Indeed, if
\(k_{\ell-1}\) is the radial profile of \(K_{\ell-1}\), take
\(\Psi(p)=-\int_{|p|}^\infty s k_{\ell-1}(s)\,\mathrm ds\).
Then \(\nabla_p\Psi=pK_{\ell-1}(p,0)\).
Use \(g(z)=z_\gamma\chi(z)\) in \eqref{jet:stress} and test with \(D_p^j\Psi\).
The derivatives of \(g\) of order two are supported on \(|z|\ge1/4\),
where the height bound controls the stress integral by \(CP\).
Moreover,
\[
 |T^\circ|+\big|\bar T-\tfrac12|\nabla u|^2\big|
 \le C|\pi_{\chordplane}\nabla u|^2 .
\]
The tangential energy bound therefore controls both the trace-free term
and the error in replacing \(\bar T\) by \(|\nabla u|^2/2\).
This proves \eqref{jet:pure} for the normal components.

Finally apply one normal center derivative in a unit direction
\(\nu\). In a tangential component one factor \(\nabla u[e]\)
still has norm \(O(\sqrt P)\), and energy growth controls the other.
In a normal component, differentiating the kernel leaves a factor
\(z_\gamma\), handled by the height bound. Differentiating
\(z_\gamma\) instead gives a multiple of \(\int D_p^jK_\ell\,\mathrm d\mu\).
Testing stationarity with \(vK_{\ell-1}(v)\) gives
\begin{equation}\label{jet:scalar}
 \int K_\ell\,\mathrm d\mu
 =2\int \lambda_\ell(v)|\nabla u[v]|^2\,\mathrm dX,
 \qquad \nabla K_{\ell-1}(v)=\lambda_\ell(v)v .
\end{equation}
After up to two tangential center derivatives the right-hand side is
still \(O(P)\), since each factor is a radial or tangential derivative
of \(u\) as above. This proves the first bound in \eqref{jet:mixed}.
For arbitrary center directions, differentiate the smooth compactly
supported kernel \(vK_\ell(v)\) and use the mass bound.
\end{proof}

\subsection{From the center equation to the sum over scales}

We now differentiate \(\pi_\perp\mathfrak m(b(x,r),r)=0\).
Its vertical derivative is uniformly invertible by
Lemma~\ref{lem:center}. This transfers the linear gain
from the moment to every term of \(\beta\) containing a scale
derivative. We keep one additional estimate, for \(D_x^3c_t\),
to sum the purely spatial term \(r^2|D_x^3c|\).

\begin{lemma}\label{lem:center-drift}
Let \(c(x,r)\) be the height of the center satisfying \eqref{jet:root}
on an admissible window \((x,r)\), and set \(t=\log(r_0/r)\).
The quantities \(c_t\) and \(c_{tt}\) are
the first and second \(t\)-derivatives at fixed \(x\). Then
\begin{equation}\label{jet:drift}
\begin{aligned}
 \frac{|c_t|}{r}
 + |D_x c_t|
 + r|D_x^2 c_t|
 + r^2|D_x^3 c_t|
 &{}+ \frac{|c_{tt}|}{r}
 + |D_x c_{tt}|
 \le C P(x,r).
\end{aligned}
\end{equation}
The spatial derivatives satisfy
\[
 |D_xc|\le C\sqrt\delta,\quad
 r^{j-1}|D_x^jc|\le C\sqrt P\quad(j=2,3).
\]
The constant \(C\) and the smallness threshold for \(\delta\) depend
only on \(m,K,\epsilon_0^{\mathrm{ann}},\Lambda_*,\rho,k\).
\end{lemma}

\begin{proof}
Work at unit radius using \eqref{jet:moment-rescaling}. Set
\(J=\pi_\perp D_b\mathfrak m|_{L_{\mathcal A}^\perp}\), and identify
vertical vectors with their last two coordinates. Then
\(\|J^{-1}\|\le C\). Let \(p_i\in\chordplane\) project horizontally
to \(e_i\). Lemma~\ref{lem:window-plane} gives
\(|p_i|\le C\) and \(|\pi_\perp p_i|\le C\delta\).
Since \(b_i-p_i\) is vertical, horizontal differentiation gives
\[
 J(b_i-p_i)=-\pi_\perp D_b\mathfrak m[p_i],\qquad |b_i-p_i|\le C\sqrt P .
\]
Thus \(|D_xc|\le C\sqrt\delta\) by \eqref{jet:pointwise-pinching},
and the component of \(b_i\) normal to \(\chordplane\) is
\(O(\sqrt P)\). Differentiating again gives
\(Jc_{ij}=-\pi_\perp D_b^2\mathfrak m[b_i,b_j]\). The purely tangential
term is \(O(\sqrt P)\) by Lemma~\ref{lem:scale-moment}, and every
other term has a normal argument of this size. Hence
\(|b_{ij}|\le C\sqrt P\). A third derivative adds
\(D_b^3\mathfrak m[b_i,b_j,b_k]\) and the three terms of the form
\(D_b^2\mathfrak m[b_{ij},b_k]\), all bounded in the same way.
This gives \(|b_{ijk}|\le C\sqrt P\).

For scale derivatives, \(\partial_t\mathfrak m\) denotes the
partial derivative at fixed center. Total differentiation along its
zero gives
\[
 \begin{aligned}
 Jc_t&=-\pi_\perp\partial_t\mathfrak m,\\
 Jc_{tt}&=-\pi_\perp\bigl(\partial_t^2\mathfrak m+
       2D_b\partial_t\mathfrak m[b_t]+D_b^2\mathfrak m[b_t,b_t]\bigr).
 \end{aligned}
\]
For \(\ell=1,2\), the composition
\((\partial_t^\ell\mathfrak m)(b(x,r),r)\) and its first three
horizontal derivatives are \(O(P)\). Indeed, the chain rule inserts
derivatives of \(b\) of total order at most three. Split each argument
along \(\chordplane\oplus\chordplane^\perp\). Purely tangential
terms use \eqref{jet:pure}. With one normal argument its
\(O(\sqrt P)\) size multiplies the \(O(\sqrt P)\) tensor
bound in \eqref{jet:mixed}. With two or more, the arguments already
supply \(O(P)\). The same counting applies to \(b_{ij},b_{ijk}\),
whose full norms are \(O(\sqrt P)\).

The ambient bounds through order four in \eqref{jet:mixed} give
bounded horizontal derivatives of \(J\) and \(J^{-1}\) through
order three. The first identity for \(Jc_t\) therefore gives
\(|D_x^jc_t|\le CP\) for \(0\le j\le3\). In the second identity,
the last two terms and their first horizontal derivatives contain
\(b_t\) or \(D_x b_t\), both \(O(P)\). Thus
\(|c_{tt}|+|D_xc_{tt}|\le CP\). Returning to radius \(r\)
multiplies the physical derivative of order \(j\) in \(x\) by
\(r^{j-1}\) in unit-scale coordinates, proving \eqref{jet:drift}.
\end{proof}

It remains to sum \(r|D_x^2c|\) and \(r^2|D_x^3c|\).
Their pointwise bound \(C\sqrt P\) suffices for smallness on one
window. For summability, fix \(x\) and use the stronger bound on
\(D_x^j c_t\) from \eqref{jet:drift}. Every \(s\in[r,r_0]\) is admissible and
\(\partial_sD_x^jc=-s^{-1}D_x^jc_t\). Integrating and using the
spatial bound at \(r_0\) gives, for \(j=2,3\),
\begin{equation}\label{jet:convolution}
 r^{j-1}|D_x^jc(x,r)|\le
 C(r/r_0)^{j-1}
 +C\int_r^{r_0}(r/s)^{j-1}P(x,s)\,\frac{\mathrm ds}{s}.
\end{equation}
In particular, both weights are bounded by \(r/s\). Combining
\eqref{jet:drift} and \eqref{jet:convolution} gives the single estimate
\[
 \beta(x,r)\le C\left(P(x,r)+\frac r{r_0}
            +\int_r^{r_0}\frac rs\,P(x,s)\,\frac{\mathrm ds}{s}\right).
\]
The weight \(r/s\) is summable as \(r\) runs through dyadic scales
below \(s\). The final step makes this observation uniform over
the nearby windows in each cube.

\begin{proposition}\label{prop:center-sum}
Fix \(A\ge1\) and impose \eqref{jet:window-margins} and the margins of
Lemma~\ref{lem:envelope} with \(A'=1+\max\{2,A(A+\sqrt d)\}\).
For the dyadic radii \(v_i=2^{-i}r_0\) and the cubes of that lemma,
\begin{equation}\label{jet:betasum}
 \sup_{(x,r)\ \mathrm{admissible}}\beta(x,r)\le C\sqrt\delta,
 \qquad
 \sum_{i\ge0}\sum_{I\in\mathcal I_{v_i}}
       |I|\,\beta_{v_i,I}^{[A]}\le C_A .
\end{equation}
The first supremum is zero if the admissible set is empty.
The constant \(C\) depends only on the data of
Lemma~\ref{lem:center-drift}. The constant \(C_A\) also depends on
\(A,\ell_{\mathcal T},\mathcal L^d(U_1)\). Both estimates are
uniform in \(r_0\) subject to the stated margins.
\end{proposition}

\begin{proof}
The first bound follows directly from Lemma~\ref{lem:center-drift}
and \eqref{jet:pointwise-pinching}. For the sum fix \(r=v_i\), and consider a window
\((y,s)\) in the supremum for \(I\in\mathcal I_r\).
Lemma~\ref{lem:envelope} gives \(P(y,s)\le C_A\mathcal P_{r,I}^{[A']}\).
Split the integral from \(s\) to \(r_0\) into dyadic intervals
\((v/2,v]\). Only \(v>r/A\) contribute. If \(v\ge r\), let
\(J_v(I)\) be the ancestor of \(I\) of side \(v\). If \(v<r\),
use its subcube of side \(v\) containing a chosen point of \(I\cap U_0\).
In either case this cube meets \(U_0\) and
\[
 \operatorname{dist}(y,J_v(I))<(A+\sqrt d)r<A'v .
\]
For \(q\in[s,r_0]\cap(v/2,v]\), Lemma~\ref{lem:envelope} therefore
gives \(P(y,q)\le C_A\mathcal P_{v,J_v(I)}^{[A']}\).
Since \(s/q\le2Ar/v\) and each interval has logarithmic length
at most \(\log2\), the preceding estimate for \(\beta\) yields
\[
 \beta_{r,I}^{[A]}\le C_A\left(
   \mathcal P_{r,I}^{[A']}+\frac r{r_0}
   +\sum_{v>r/A}\frac rv\,\mathcal P_{v,J_v(I)}^{[A']}\right),
\]
where the sum is over dyadic radii up to \(r_0\).

For fixed \(r,v,J\), the cubes assigned to \(J\) have total volume
at most \(A^d|J|\). When \(r\le v\) they are disjoint subcubes of
\(J\). Otherwise only its ancestor of side \(r\le Av\) can occur.
Thus summing first in \(I\) and then using
\(\sum_{r\le Av}r/v\le2A\) bounds the last term by the pinching
sum of Lemma~\ref{lem:envelope}. That lemma also controls the
first term. Finally the chart margins give
\(\sum_{I\in\mathcal I_r}|I|\le\mathcal L^d(U_1)\), and
\(\sum_i v_i/r_0=2\). Using \eqref{jet:envelope-sum} proves \eqref{jet:betasum}.
\end{proof}

\section{Superconvexity of angular energy on annular regions}
\label{jet:angular}

We estimate the \(L^2\) norm of the angular derivative on the normal
circles of Section~\ref{sec:center-error}. Rotation about a fixed
plane gives the model equation. Comparing it with the equation on
the moving circles costs an error controlled by \(\beta\). The
Poincar\'e inequality on each circle gives the positive term in
\eqref{jet:angular-A}, and \eqref{jet:betasum} permits us to integrate
the resulting inequality to obtain \eqref{jet:angular-l1}.

\subsection{The angular field above the stopping scale}

Throughout this section, \(u:\Omega\to N\) is stationary
harmonic with the annular data of
Definition~\ref{def:annular-data}. In the splitting
\(\R^m=\R^d\times\R^2\), \(d=m-2\), the center submanifold is given by
\[
 \graphheight :B_4^d\to\R^2,\quad a_x=(x,\graphheight (x)).
\]
Here \(\stopgraph (x)\) is the stopping radius at \(a_x\). We use
\(\delta,\epsilon_0^{\mathrm{ann}},\Lambda_*\) from the annular data and the heat profile
\(\rho\) from Definition~\ref{def:heat-pinching}.

Let \(U_0,U_1\) be the horizontal open sets of
Section~\ref{subsec:window-envelope}. We require
\[
 \overline{U_0}\subset U_1,\quad
 \overline{U_1}\subset B_4^d,\quad
 \overline{U_0}\subset B_2^d .
\]
The centers are defined for labels in \(U_1\), and we study the
circles for labels in \(U_0\). Let \(K,M_c,r_0\) be as in
Definition~\ref{def:moment-window}. Assume the margins
\eqref{jet:window-margins} and the hypotheses of
Lemma~\ref{lem:center}, including \(M_c>2Q_\rho\).
For the shell estimates we also require
\[
 B_{2r_0}(\overline{U_0})\subset B_2^d,\quad 2r_0<2 .
\]
The windows for the circle estimates are
\[
 \mathcal W_0\coloneqq\{(x,r):x\in U_0,\ M_c\stopgraph (x)<r\le r_0\}.
\]
For derivatives use the logarithmic scale variable \(t\), with
\[
 t=\log(r_0/r),\quad r(t)=r_0e^{-t},\quad \partial_t=-r\partial_r .
\]
The open domain in \((x,t)\) coordinates is
\[
 \mathcal Q_0\coloneqq\{(x,t):x\in U_0,\ t>0,\ M_c\stopgraph (x)<r(t)\}.
\]
Horizontal derivatives hold \(r\) fixed. Differential identities at
the upper radius follow from the interior identities by smoothness.

\begin{definition}\label{def:normal-circles}
For \((x,r)\in\mathcal W_0\), let \(Y\) and \(G^{ij}\) be the circle
parametrization and inverse tangent metric of Definition~\ref{def:circle-geometry}.
With \(r=r(t)\), define the restriction to the circle, its \emph{angular derivative}, and its \emph{normalized angular norm} by
\begin{align*}
 U(x,t,\theta)&\coloneqq u(Y(x,r(t),\theta)),\quad
 V(x,t,\theta)\coloneqq\partial_\theta U(x,t,\theta),\\
 w_\alpha(x,t)&\coloneqq
 \left(\frac{1}{2\pi}\int_0^{2\pi}|V(x,t,\theta)|^2\,\mathrm{d}\theta\right)^{1/2}.
\end{align*}
The shell estimate \eqref{jet:shell} applies near each circle,
as proved next. Thus \(U\) is smooth and \(V\) is a tangent
vector to \({N}\) at \(U(x,t,\theta)\).
\end{definition}

We check that \(u\) is smooth near every circle in
Definition~\ref{def:normal-circles}. Let \(b'\) be the intercept
on the fiber \(\{x\}\times\R^2\) from Lemma~\ref{lem:window-plane}.
That lemma and Lemma~\ref{lem:center} give
\[
 |b'-a_x|\le C_d\delta r,\quad |b(x,r)-b'|\le Cr\sqrt{P(x,r)}.
\]
The averaged pinching \(P(x,r)\) in \eqref{jet:E} satisfies
\eqref{jet:pointwise-pinching}. Thus
\[
 |c(x,r)-\graphheight (x)|=|b(x,r)-a_x|
 \le |b(x,r)-b'|+|b'-a_x|\le C\sqrt\delta\,r .
\]
Write \(Y=(y,z)\). Since \(|\mathsf A|=|D_xc|\le C\sqrt\delta\)
by Lemma~\ref{lem:center-drift}, the horizontal block of
\(\mathsf E\) has norm at most \(C\sqrt\delta\), and its vertical
block differs from \(I_2\) by at most \(C|\mathsf A|^2\). Thus
\[
 |y-x|\le C\sqrt\delta\,r,\qquad
 |z-c(x,r)-r q(\theta)|\le C\delta r.
\]
Let \(\mathcal D\) be the normal depth in
Definition~\ref{def:normal-depth}. The slope bounds
\(\operatorname{Lip}(\graphheight ),\operatorname{Lip}(\stopgraph )\le\delta\) in
Definition~\ref{def:annular-data} give
\begin{align*}
 |\mathcal D(Y)-r|&\le C\sqrt\delta\,r,\\
 \stopgraph (y)&\le \stopgraph (x)+\delta|y-x|\le r/M_c+C\delta^{3/2}r .
\end{align*}
If \(X'=(y',z')\in B_{r/8}(Y)\), the same Lipschitz bounds give
\[
 |\mathcal D(X')-\mathcal D(Y)|\le (1+\delta)r/8,\quad
 |\stopgraph (y')-\stopgraph (y)|\le\delta r/8 .
\]
For small \(\delta\) these imply
\[
 r/2\le\mathcal D(X')\le2r,\quad \stopgraph (y')\le2r .
\]
The choice of \(r_0\) gives \(y'\in B_2^d\) and
\(\mathcal D(X')\le2\). Apply Lemma~\ref{lem:shell-regularity}
with \(\eta=1/4\) to get smoothness near the circle and
\[
 r^j|\nabla^j u|\le\epsilon,\quad 1\le j\le3,\quad
 \epsilon=C\sqrt\delta .
\]

\subsection{Comparison with the frozen angular field}
At each window in \(\mathcal W_0\), use the affine tangent plane and
the parametrization \(\widehat Y\) of Lemma~\ref{lem:circle-derivatives}.
Rotation around this plane gives an angular vector field with an exact
Jacobi equation. We compare that equation with the one for \(V\)
on the moving circle, using the derivative bounds for
\(Y-\widehat Y\) from the same lemma.

For a smooth map \(W\) into the embedded target \({N}\), let
\(dW\) be its differential. In coordinates, the ordinary derivative
\(DW\) has columns \(W_a=dW(\partial_a)=\partial_aW\) in \(\R^Q\).

For a tangent field \(Z\) along \(W\), the pullback connection gives
\[
 \nabla_a^W Z=P_W\partial_a Z ,
\]
where \(P_W\) projects at each point onto the tangent space of
\({N}\) at \(W\). For ordinary derivatives of order \(j\) in
the embedding, we write \(D^j u\).

We compare the two Jacobi operators at the common circle. The
error is controlled by the derivatives of the center graph.

\begin{lemma}\label{lem:moving-jacobi}
Let \(U,V,G^{ij}\) be as in Definition~\ref{def:normal-circles},
and let \(\beta(x,r)\) be defined by \eqref{jet:beta}. Let
\(\epsilon=C\sqrt\delta\) bound \(r^j|\nabla^j u|\), \(1\le j\le3\),
near the circles by \eqref{jet:shell}. Assume \(\delta\) is small
enough that
\[
 \epsilon\le1,\quad |D_xc|+\beta\le1 .
\]
For \((x,r)\in\mathcal W_0\), with \(t=\log(r_0/r)\), and every
\(\theta\), we have
\begin{equation}
 \left|\nabla_t^U\nabla_t^U V+r^2G^{ij}\nabla_i^U\nabla_j^U V+
            \nabla_\theta^U\nabla_\theta^U V\right|
       \le C\epsilon^2 |V|+C\epsilon\beta .
 \label{jet:jacobi}
\end{equation}
The constant \(C\) in \eqref{jet:jacobi} depends only on
\(m,{N}\).
\end{lemma}

\begin{figure}[H]
\centering
\iflatexml
\includegraphics[width=\linewidth]{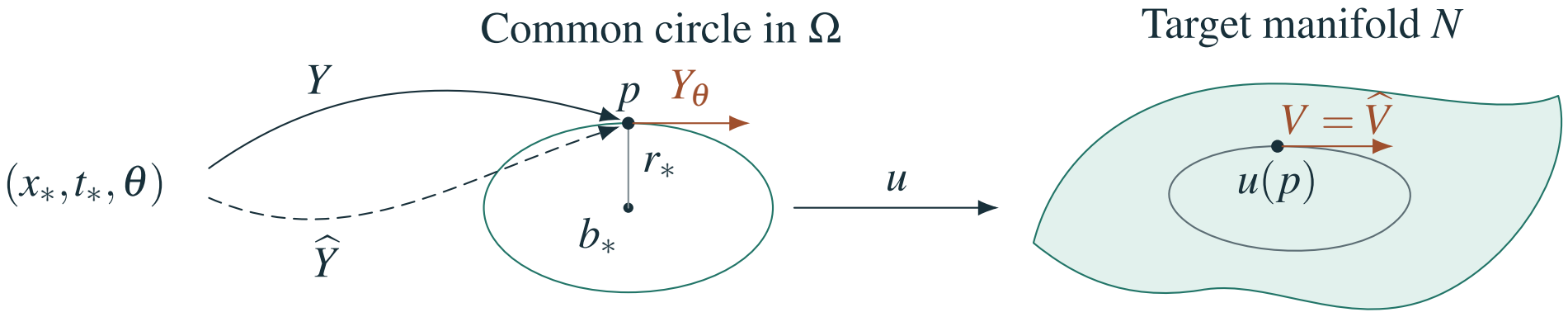}%
\else
\begin{tikzpicture}[annular figure,x=.95cm,y=.88cm,font=\small,line cap=round,line join=round]
 \node at (1.17,1.73) {\((x_*,t_*,\theta)\)};
 \node[anchor=west] at (4.37,3.16) {Common circle in \(\Omega\)};
 \draw[winTeal] (5.76,1.52) ellipse (1.22 and .77);
 \fill (5.76,1.52) circle (1.15pt) node[below left,inner sep=2pt] {\(b_*\)};
 \draw[winInk!55] (5.76,1.52) -- (5.76,2.29)
    node[midway,right,inner sep=3pt,winInk] {\(r_*\)};
 \draw[->] (2.22,1.88) .. controls (3.20,2.64) and (4.25,2.76) .. (5.70,2.32)
   node[pos=.31,above] {\(Y\)};
 \draw[->,densely dashed] (2.22,1.61)
   .. controls (3.37,1.07) and (4.33,1.78) .. (5.69,2.26)
   node[pos=.30,below] {\(\widehat Y\)};
 \fill (5.76,2.29) circle (1.45pt) node[above,inner sep=2.5pt] {\(p\)};
 \draw[->,winRust] (5.80,2.29) -- (6.79,2.29) node[above,midway] {\(Y_\theta\)};
 \draw[->] (7.16,1.52) -- (8.89,1.52) node[above,midway] {\(u\)};

 \path[draw=winTeal,fill=winPale] (9.18,1.20)
   .. controls (9.36,1.97) and (10.03,2.66) .. (11.22,2.65)
   .. controls (12.16,2.65) and (13.11,2.31) .. (13.61,2.54)
   .. controls (13.76,1.92) and (13.27,1.06) .. (12.61,.73)
   .. controls (11.87,.36) and (11.19,.89) .. (10.59,.77)
   .. controls (9.94,.66) and (9.51,.91) .. (9.18,1.20) -- cycle;
 \node at (11.45,3.16) {Target manifold \({N}\)};
 \draw[winInk!70] (11.24,2.08)
   .. controls (12.18,2.08) and (12.66,1.71) .. (12.16,1.33)
   .. controls (11.80,1.06) and (10.99,1.06) .. (10.54,1.34)
   .. controls (10.03,1.68) and (10.49,2.08) .. (11.24,2.08);
 \fill (11.24,2.08) circle (1.45pt) node[below,inner sep=3pt] {\(u(p)\)};
 \draw[->,winRust] (11.28,2.08) -- (12.22,2.08)
    node[above,midway,inner sep=2.5pt] {\(V=\widehat V\)};
\end{tikzpicture}
\fi
\caption{The two parametrizations of the common circle and the
image of their shared angular vector under \(du_p\).
The fixed window is \((x_*,t_*)\), with center \(b_*\) and radius \(r_*\).
The maps \(Y,\widehat Y\) and angular fields \(V,\widehat V\) are
specified in the proof of Lemma~\ref{lem:moving-jacobi}.
The arrow \(Y_\theta\) is \(\partial_\theta Y\).}
\label{fig:angular-common-circle}
\end{figure}

\begin{proof}
We divide the proof into two steps. First we derive the Jacobi
equation on the fixed chart. Then we compare the covariant
derivatives of the angular field in the two charts.

Fix \((x_*,r_*)\in\mathcal W_0\) and take \(\widehat Y\) from
Lemma~\ref{lem:circle-derivatives}. Both charts take values in the
smooth region of \(u\) near their common circle.

\textit{Step 1. The Jacobi equation on the fixed chart.}
Set
\[
 \widehat U=u\circ\widehat Y,\quad
 \widehat V=\partial_\theta\widehat U,\quad
 \widehat\nabla_a=\nabla_a^{\widehat U}.
\]
The tangent and normal coordinate vectors are
\[
 \partial_i\widehat Y=(\partial_i b)_*,\quad
 \partial_t\widehat Y=-r n_*,\quad
 \partial_\theta\widehat Y=r\partial_\theta n_* .
\]
The last two vectors are orthogonal and have length \(r=r(t)\).
Let \(G_*\) be the Gram matrix of the tangent vectors, and put
\(G_*^{ij}=(G_*^{-1})_{ij}\). The metric and volume density are
\[
 \operatorname{diag}(G_*,r^2,r^2),\quad J=r^2\sqrt{\det G_*}.
\]
The harmonic map equation in these coordinates is
\[
 0=J^{-1}\bigl(
 \widehat\nabla_t(Jr^{-2}\widehat U_t)
 +\widehat\nabla_i(JG_*^{ij}\widehat U_j)
 +\widehat\nabla_\theta(Jr^{-2}\widehat U_\theta)\bigr).
\]
Since \(Jr^{-2}\) is constant and \(JG_*^{ij}\) is independent of
\(x\), multiplying this equation by \(r^2\) gives
\[
 \widehat\nabla_t\widehat U_t+
 r^2G_*^{ij}\widehat\nabla_i\widehat U_j+
 \widehat\nabla_\theta\widehat U_\theta=0 .
\]

The coefficients are independent of \(\theta\). We differentiate
with \(\widehat\nabla_\theta\). For a tangent field \(Z\) along
\(\widehat U\), the torsion and curvature identities give
\begin{align*}
 \widehat\nabla_\theta\widehat U_a&=\widehat\nabla_a\widehat V,\\
 [\widehat\nabla_\theta,\widehat\nabla_a]Z
 &=R^{{N}}(\widehat V,\widehat U_a)Z ,
\end{align*}
where \(R^{{N}}\) is the curvature tensor of \({N}\).
Since \(R^{{N}}(\widehat V,\widehat V)=0\), we obtain
\begin{align*}
 &\widehat\nabla_t\widehat\nabla_t\widehat V+
   r^2G_*^{ij}\widehat\nabla_i\widehat\nabla_j\widehat V+
   \widehat\nabla_\theta\widehat\nabla_\theta\widehat V=-R^{{N}}(\widehat V,\widehat U_t)\widehat U_t
        -r^2G_*^{ij}R^{{N}}(\widehat V,\widehat U_i)\widehat U_j .
\end{align*}
On the common circle \(\widehat V=V\). Since
\(\widehat U_a=du(\widehat Y_a)\) and \(r|\nabla u|\le\epsilon\), we have
\[
 |\widehat U_t|+r\left(\sum_i|\widehat U_i|^2\right)^{1/2}
 \le C\epsilon .
\]
Hence the right side is bounded by \(C\epsilon^2|V|\).

\textit{Step 2. Comparison on the common circle.}
We evaluate both charts at \((x_*,t_*,\theta)\) and write
\(r=r_*\), \(\beta=\beta(x_*,r_*)\). Their common point is
\begin{align*}
 p&=Y(x_*,r_*,\theta)=\widehat Y(x_*,t_*,\theta),\\
 V&=du_p(\partial_\theta Y)
   =du_p(\partial_\theta\widehat Y)=\widehat V .
\end{align*}
See Figure~\ref{fig:angular-common-circle} for the two
parametrizations at \(p\) and their common image under \(u\).

The tensors \(\nabla^u du\) and \((\nabla^u)^2du\) are the first
and second covariant derivatives of \(du\). They use the Euclidean
connection on the domain and the pullback connection along \(u\).

For coordinate directions \(a,b\) in \((x,t,\theta)\), write
\(Y_a=\partial_aY\). The chain rule for \(V=du(Y_\theta)\) gives
\[
 \nabla_a^U V=(\nabla^u du)(Y_a,Y_\theta)+du(Y_{a\theta}).
\]
A second differentiation gives
\begin{align*}
 \nabla_b^U\nabla_a^U V
  ={}&((\nabla^u)^2du)(Y_b,Y_a,Y_\theta)
    +(\nabla^u du)(Y_{ab},Y_\theta)
    +(\nabla^u du)(Y_a,Y_{b\theta})\\
   &+(\nabla^u du)(Y_b,Y_{a\theta})+du(Y_{ab\theta}).
\end{align*}
The same formula holds for \(\widehat Y,\widehat V\), with the
tensors of \(u\) still evaluated at \(p\). Differentiating the
projection onto \(T_{u(p)}{N}\) gives
\begin{align*}
 \nabla^u du&=P_u\nabla^2 u,\\
 |(\nabla^u)^2du|&\le |D^3u|+C|\nabla u||\nabla^2 u| .
\end{align*}
The shell bounds and \(\epsilon\le1\) therefore give
\[
 r|du|+r^2|\nabla^u du|+r^3|(\nabla^u)^2du|\le C\epsilon .
\]

For two scale derivatives the chain rule uses
\(Y_t,Y_{tt},Y_\theta,Y_{t\theta},Y_{tt\theta}\).
For two horizontal derivatives multiply the formula by \(r^2\);
the corresponding arguments are \(rY_i,rY_j,r^2Y_{ij},Y_\theta,
rY_{i\theta},rY_{j\theta},r^2Y_{ij\theta}\).
In either case each argument is \(O(r)\) and differs from its
fixed-chart counterpart by \(O(r\beta)\), by
Lemma~\ref{lem:circle-derivatives}. Since the tensors of \(u\) are
evaluated at the same point, subtracting one argument at a time gives
\[
 \begin{aligned}
 &|\nabla_t^U\nabla_t^U V-\widehat\nabla_t\widehat\nabla_t\widehat V|
 +r^2|\nabla_i^U\nabla_j^U V-\widehat\nabla_i\widehat\nabla_j\widehat V|\\
 &\qquad\le C\beta
 \bigl(r|du|+r^2|\nabla^u du|+r^3|(\nabla^u)^2du|\bigr)
 \le C\epsilon\beta
 \end{aligned}
\]
for each \(i,j\).
The angular terms agree because both maps give the same curve in
\(\theta\). At this window \(G^{ij}=G_*^{ij}\). Since
\(G=I_d+\mathsf A^T\mathsf A\), we have \(\|G^{-1}\|_{\mathrm{op}}\le1\).
The two difference bounds and Step 1 now give \eqref{jet:jacobi}.
\end{proof}

\subsection{Angular superconvexity inequality}
The angular derivative has zero ambient mean. The circle Poincar\'e
inequality therefore gives a positive term in the equation for its norm.

\begin{proposition}\label{prop:circle-equation}
Let \(w_\alpha\) be the normalized angular \(L^2\) norm and \(G^{ij}\) the
inverse metric in Definition~\ref{def:circle-geometry}. Let
\(\beta(x,r)\) and \(\epsilon\) be as in \eqref{jet:beta} and
Lemma~\ref{lem:moving-jacobi}, respectively. Assume \(\delta\)
is sufficiently small.
On the open set \(\mathcal Q_0\) from the start of this section,
that is, for
\[
 x\in U_0,\quad M_c\stopgraph (x)<r=r_0e^{-t}<r_0 ,
\]
we have, in the sense of distributions,
\begin{equation}\label{jet:angular-A}
 \partial_t^2w_\alpha+r^2G^{ij}\partial_i\partial_jw_\alpha
 \ge \frac{w_\alpha}{2}-C\epsilon\beta.
\end{equation}
The constant \(C\) depends only on \(m,{N}\). The threshold
for \(\delta\) uses the data in \eqref{jet:shell} and
Lemma~\ref{lem:center-drift}.
\end{proposition}

\begin{proof}
We first estimate the angular derivative using Poincar\'e's inequality.
We then apply Lemma~\ref{lem:moving-jacobi} to a smooth approximation of \(w_\alpha\).

\noindent\textit{Step 1. The circle Poincar\'e inequality.}
Let \(V=\partial_\theta U\) be as in Definition~\ref{def:normal-circles}.
Write \(\langle\,\cdot\,\rangle\) for the normalized angular average.
Since \(U\) is periodic,
\[
 \langle V\rangle=0,\quad
 \langle|\partial_\theta V|^2\rangle\ge\langle|V|^2\rangle=w_\alpha^2 .
\]
The normal part of \(\partial_\theta V\) is \(A(U)(V,V)\).
The shell bound gives \(|V|=|du(\partial_\theta Y)|\le\epsilon\).
Consequently,
\[
 \langle|\nabla^U_\theta V|^2\rangle
 =\langle|\partial_\theta V|^2-|A(U)(V,V)|^2\rangle
 \ge(1-C\epsilon^2)w_\alpha^2 .
\]

\textit{Step 2. The scalar inequality.}
For \(a>0\), set \(w_a=(w_\alpha^2+a^2)^{1/2}\). Metric compatibility
gives, for each time or horizontal coordinate direction \(\alpha\),
\[
 w_a\,\partial_\alpha w_a=\langle V\cdot\nabla^U_\alpha V\rangle .
\]
By Cauchy--Schwarz and \(w_\alpha\le w_a\), we have
\[
 |\partial_\alpha w_a|^2\le\langle|\nabla_\alpha^U V|^2\rangle .
\]
This bound also holds in each horizontal direction of an eigenbasis
of \(G^{-1}\) at the point. Thus
\[
 G^{ij}\partial_i w_a\,\partial_j w_a
 \le G^{ij}\langle\nabla_i^U V\cdot\nabla_j^U V\rangle .
\]
Differentiate \(w_a\partial_\alpha w_a\) once more, using the product
rule for the two time derivatives and for the two horizontal derivatives.
The preceding inequalities yield
\begin{align*}
 &w_a\bigl(\partial_t^2 w_a+r^2G^{ij}\partial_i\partial_jw_a\bigr)\\
 &\quad\ge\Big\langle V\cdot
    \big(\nabla_t^U\nabla_t^U V+r^2G^{ij}\nabla_i^U\nabla_j^U V\big)
 \Big\rangle\\
 &\quad\ge\langle|\nabla_\theta^U V|^2\rangle
       -C\epsilon^2 w_\alpha^2-C\epsilon\beta w_\alpha .
\end{align*}
The last line uses \eqref{jet:jacobi}, integration by parts in
\(\theta\), and \(\langle|V|\rangle\le w_\alpha\). Use Step 1 and divide by \(w_a\)
to obtain
\[
 \partial_t^2 w_a+r^2G^{ij}\partial_i\partial_jw_a
 \ge (1-C\epsilon^2)\frac{w_\alpha^2}{w_a}-C\epsilon\beta .
\]
Choose \(\delta\) so that \(1-C\epsilon^2\ge1/2\). As \(a\downarrow0\),
both \(w_a\) and \(w_\alpha^2/w_a\) converge locally uniformly to \(w_\alpha\).
When testing the inequality, move the derivatives onto the test
times the corresponding smooth coefficient. Local uniform
convergence then gives \eqref{jet:angular-A} in distributions.
\end{proof}

\subsection{Integration down to the stopping scale}
Fix an open set \(V_{\mathrm{ang}}\) with
\(\overline{V_{\mathrm{ang}}}\subset U_0\). We test
\eqref{jet:angular-A} with a cutoff supported in \(\mathcal Q_0\).

The adjoint of the horizontal operator differentiates \(G^{-1}\).
Differentiate \(GG^{-1}=I_d\) twice, using
\(G=I_d+\mathsf A^T\mathsf A\), \(\|G^{-1}\|_{\mathrm{op}}\le1\),
and \(|\mathsf A|+\beta\le1\). The terms in \eqref{jet:beta} give
\begin{equation}\tag{\ref*{jet:angular-A}a}\label{jet:inverse-metric-derivatives}
 r|D_xG^{-1}|+r^2|D_x^2G^{-1}|\le C\beta .
\end{equation}

We choose a cutoff supported above the stopping scale. For the
stopping radius \(\stopgraph\) of \eqref{jet:annular-data} and
\(M_c,r_0\) of Definition~\ref{def:moment-window}, take
\(\eta_{\mathrm{ang}}\in C_c^\infty(U_0)\) and \(M_1\) satisfying
\begin{equation}\label{eq:circle-cutoff-margins}
 \begin{gathered}
 M_1\ge8M_c,\qquad M_1\operatorname{Lip}(\stopgraph)<1/10,\qquad
 0\le\eta_{\mathrm{ang}}\le1,\qquad \eta_{\mathrm{ang}}|_{V_{\mathrm{ang}}}=1,\\
 r_0<\operatorname{dist}(\operatorname{supp}\eta_{\mathrm{ang}},\R^d\setminus B_4^d).
 \end{gathered}
\end{equation}
Let \(\varrho\) be a smooth probability kernel supported in \(B_1^d\).
The standing margin \(B_{2r_0}(\overline{U_0})\subset B_2^d\) gives
\(x-rz\in B_4^d\) for \(x\in U_0\), \(z\in B_1^d\), and \(0<r<r_0\).
Choose smooth \(0\le\bar\eta_0,\psi\le1\) and fix
\(0<\kappa_0<1/2\). Set \(\eta_0(r)\coloneqq\bar\eta_0(r/r_0)\), with
\[
 \bar\eta_0|_{[0,1/2]}=1,\quad
 \bar\eta_0|_{[1-\kappa_0,\infty)}=0,\quad
 \psi|_{[0,1]}=1,\quad \psi|_{[2,\infty)}=0 .
\]
For \(x\in U_0\), \(0<r=r_0e^{-t}<r_0\), and \(\tau>0\), define
\begin{equation}\label{jet:test-cutoff}
 \begin{aligned}
 H_r(x)&\coloneqq\int_{B_1^d}\stopgraph (x-rz)\varrho(z)\,\mathrm{d}z,\\
 S_h(x,r)&\coloneqq\psi(M_1H_r(x)/r),
 \quad S_\tau(r)\coloneqq\psi(\tau/r),\\
 \phi_\tau(x,t)&\coloneqq
   \eta_{\mathrm{ang}}(x)\eta_0(r)S_h(x,r)S_\tau(r).
 \end{aligned}
\end{equation}

\begin{lemma}\label{lem:circle-sum}
Assume the cutoff conditions and profiles in
\eqref{eq:circle-cutoff-margins}--\eqref{jet:test-cutoff}
and the margins of Proposition~\ref{prop:center-sum} with \(A=2\).
Let \(w_\alpha\) be the circle norm in
Definition~\ref{def:normal-circles}. There is a constant \(C\)
such that
\begin{equation}\label{jet:angular-l1}
 \int_{V_{\mathrm{ang}}}\int_{2M_1\stopgraph (x)<r<r_0/2}
              w_\alpha(x,\log(r_0/r))\,\frac{\mathrm{d}r}{r}\,\mathrm{d}x\le C .
\end{equation}
The constant \(C\) depends only on the data in \eqref{jet:betasum}
with \(A=2\), the data in \eqref{jet:shell}, the fixed cutoff profiles,
and \(\|\eta_{\mathrm{ang}}\|_{C^2(U_0)}\). The smallness threshold
for \(\delta\) also depends on \(M_1\).
\end{lemma}

\begin{proof}
\emph{The cutoff.}
Let \(\ell=\operatorname{Lip}(\stopgraph)\). Since \(H_r\) is an
average over \(B_r^d(x)\), we have \(|H_r-\stopgraph(x)|\le\ell r\).
Each differentiated convolution kernel has integral zero and
\(L^1\) norm at most \(C_jr^{-j}\), for \(j=1,2\) and derivatives in
\(x\) or \(r\). Subtracting \(\stopgraph(x)\) under the integral gives
\[
 |D_xH_r|+|\partial_rH_r|+
 r\bigl(|D_x^2H_r|+|\partial_r^2H_r|\bigr)\le C\ell .
\]
On the support of \(\phi_\tau\), \(r\ge\tau/2\) and
\(M_c\stopgraph(x)/r\le (M_c/M_1)(2+1/10)\le21/80\).
The horizontal cutoff is compactly supported in \(U_0\) and
\(\eta_0\) vanishes near \(r_0\). Thus
\(\phi_\tau\in C_c^\infty(\mathcal Q_0)\).

For \(a=M_1H_r/r\), we have
\(a_t=a-M_1\partial_rH_r\) and
\(a_{tt}=a_t+M_1r\partial_r^2H_r\).
Derivatives of \(\psi(a)\) occur only for \(1\le a\le2\), where
\(9/10\le M_1\stopgraph(x)/r\le21/10\). The chain rule,
\(M_1\ell<1/10\), and the bounds on \(H_r\) imply, for \(j=1,2\),
\[
 |\partial_t^j\eta_0|+|\partial_t^jS_\tau|
 +|\partial_t^jS_h|+r^j|D_x^jS_h|\le C .
\]
Here \(C\) depends only on the dimension and the fixed profiles.
The derivatives of the three factors are supported, respectively, in
\[
 I_0=[r_0/2,r_0],\quad I_\tau=[\tau/2,\tau],\quad
 I_h(x)=[(10/21)M_1\stopgraph(x),(10/9)M_1\stopgraph(x)].
\]
For \(\stopgraph(x)=0\) take \(I_h(x)=\varnothing\). Each interval
has logarithmic length at most \(\log(7/3)\), uniformly in \(\tau\).

\emph{Integration of the angular inequality.}
Let \(\phi=\phi_\tau\) from \eqref{jet:test-cutoff}. Its compact
support in \(\mathcal Q_0\) gives
\[
 \frac12\int_{\mathcal Q_0}w_\alpha\phi\,\mathrm{d}x\,\mathrm{d}t
 \le \int_{\mathcal Q_0}w_\alpha\,\partial_t^2\phi\,\mathrm{d}x\,\mathrm{d}t
 +\int_{\mathcal Q_0}w_\alpha r^2\partial_i\partial_j(G^{ij}\phi)\,\mathrm{d}x\,\mathrm{d}t
 +C\epsilon\int_{\mathcal Q_0}\phi\beta\,\mathrm{d}x\,\mathrm{d}t .
\]

\emph{Bounds on the cutoff and geometry terms.}
The product rule and the cutoff bounds above give
\[
 |\partial_t^2\phi|
 \le C\bigl(\indicator_{I_0}(r)+\indicator_{I_h(x)}(r)+\indicator_{I_\tau}(r)\bigr).
\]
By \eqref{jet:inverse-metric-derivatives}, the terms with derivatives
of \(G^{-1}\) are bounded by \(C\beta\), using
\(r|D_x\phi|\le C\) for the mixed product.
A derivative of \(S_h\) restricts \(r\) to \(I_h(x)\).
Two derivatives on \(\eta_{\mathrm{ang}}\) leave the factor \(r^2\).
For \(x\in\operatorname{supp}\eta_{\mathrm{ang}}\), this gives
\[
 \big|r^2\partial_i\partial_j(G^{ij}\phi)\big|
 \le C\bigl(\beta+\indicator_{I_h(x)}(r)+r^2\bigr) .
\]
Since \(w_\alpha\le\epsilon\) by the normalized circle norm and
\(|V|\le\epsilon\), the interval length bounds and
\(\int_0^\infty r(t)^2\,\mathrm{d}t=r_0^2/2\) control the terms without
\(\beta\).

For the remaining terms use the dyadic radii \(v_j=2^{-j}r_0\)
and the cubes \(\mathcal I_{v_j}\) in Proposition~\ref{prop:center-sum}.
When \(x\in I\) and \(v_j/2<r\le v_j\), Definition~\ref{def:center-beta}
gives \(\beta(x,r)\le\beta_{v_j,I}^{[2]}\). Therefore
\[
 \int_{\mathcal Q_0}\beta(x,r(t))\,\mathrm{d}x\,\mathrm{d}t
 \le (\log2)\sum_{j\ge0}\sum_{I\in\mathcal I_{v_j}}
          |I|\beta_{v_j,I}^{[2]} \le C
\]
by \eqref{jet:betasum}. This bounds the right-hand side of the
test inequality uniformly in \(\tau\).

\emph{Removal of the lower cutoff.}
If \(x\in V_{\mathrm{ang}}\) and \(2M_1\stopgraph (x)<r<r_0/2\), then
\[
 \frac{M_1H_r(x)}r \le \frac12+\frac1{10}<1 .
\]
On this set, \(\eta_{\mathrm{ang}}=\eta_0=S_h=1\) and
\(S_\tau(r)\to1\) as \(\tau\downarrow0\).
Fatou's lemma and \(\mathrm{d}t=-\mathrm{d}r/r\) give \eqref{jet:angular-l1}.
\end{proof}

\section{The fixed-plane stress identity and flux}
\label{sec:audit-signed}

The angular estimate supplies one term in the scale sums.
To relate it to the tangential and radial energies, we keep
the plane and the tangential cutoff fixed while varying the
normal radius, as in Section~\ref{subsec:intro-stationarity}.
A normal domain variation gives the energy identity. A second
variation expresses the mixed flux in terms of cutoff
derivatives. We estimate the flux after signed integration
in scale so that its contribution can be absorbed into the
energy sums.

Let \(u:\Omega\to N\) be stationary harmonic and write
\(X=(y,z)\in\R^d\times\R^2\), with \(d=m-2\ge1\).
We use \(\mathrm{d}\mu=|\nabla u|^2\,\mathrm{d}X\).
The support tubes in \eqref{eq:stress-tube} and
\eqref{eq:flux-input-densities} are compactly contained
in \(\Omega\).

\subsection{Stationarity identity on a fixed plane}
Choose a nonincreasing \(\chi\in C^\infty([0,\infty))\) such that
\[
 0\le\chi\le1,\quad \chi|_{[0,1/16]}=1,\quad \chi|_{[8,\infty)}=0.
\]
Define the weight \(W\) by
\[
 W(v)\coloneqq-v\chi'(v),\quad W(v)\ge c>0\quad (1/4\le v\le4).
\]

\begin{definition}\label{def:stress-window}
A \emph{frozen window} consists of the following data.
\begin{itemize}
\item \emph{Scales.} Fix an integer power of two \(B>1024\) and \(\mathsf L \ge1\),
independently of the smallest scale. Let \(r_0\) be the upper
radius in Definition~\ref{def:moment-window}. For \(j\ge0\), set
\begin{equation}\label{eq:stress-grid}
 r_j\coloneqq B^{-j}r_0,\quad r\coloneqq r_j,\quad
 s\coloneqq r/B,\quad w\coloneqq \mathsf L r .
\end{equation}

\item \emph{Active centers.} Let \(\graphheight \) and \(\stopgraph \) be the graph height
and stopping radius on \(B_4^d\) in \eqref{jet:annular-data},
and \(\mathcal D\) the graph depth in Definition~\ref{def:normal-depth}.
For \(\tau>0\) and \(M>0\), set
\begin{equation}\label{eq:stress-active-centers}
 \stopgraphtau\coloneqq \stopgraph +\tau,\quad X_j\coloneqq\{x\in B_4^d:M\stopgraphtau(x)\le r_j\}.
\end{equation}

\item \emph{Frozen plane.} For each horizontal cube \(J\) of side \(w\)
meeting \(X_j\), choose an affine \(d\)-plane \(\Pi_J\) with linear
direction \(\mathcal L_J\). Use adapted orthonormal coordinates in which
\begin{equation}
 (p,n)\in\R^d\times\R^2,\quad
 \Pi_J=\{n=0\},\quad \mathcal L_J=\R^d\times\{0\},\quad
 \rho_J(X)\coloneqq\operatorname{dist}(X,\Pi_J)=|n|.
 \tag{\ref*{eq:stress-grid}a}\label{eq:stress-plane}
\end{equation}
The subscript \(J\) identifies the frozen plane. The heat profile
\(\rho\) is fixed in Definition~\ref{def:heat-pinching}.
The center indexed by \(x\in J\) is \((p_x,0)\), with
\begin{equation}
 x\mapsto p_x\ \text{affine},\quad \tfrac12\le|\det D_xp_x|\le2 .
 \tag{\ref*{eq:stress-grid}b}\label{eq:stress-center}
\end{equation}
The plane is fixed for all \(x\in J\) and \(s\le q\le r\).
Definition~\ref{def:frozen-window} gives the choice of plane for the curved chart.
\end{itemize}
\end{definition}

\begin{definition}\label{def:frozen-energies}
Let \(r,s,w\) be as in \eqref{eq:stress-grid}, and let
\((p,n)\) and \(p_x\) be the frozen coordinates and tangential
center in \eqref{eq:stress-plane} and \eqref{eq:stress-center}.
For \(\zeta\in C_c^\infty(\R^d)\), set
\begin{equation}
 \zeta_w(p)\coloneqq w^{-d}\zeta(p/w),\quad
 Z(p)\coloneqq\zeta_w(p-p_x).
 \tag{\ref*{eq:stress-active-centers}a}\label{eq:stress-cutoff}
\end{equation}
In the adapted coordinates of \eqref{eq:stress-plane}, require
the \emph{support tube}
\begin{equation}
 \mathcal T_{J,x}\coloneqq
 \{X:p(X)\in\operatorname{supp}Z,\ |n(X)|\le8r\}\subset\!\subset\Omega .
 \tag{\ref*{eq:stress-active-centers}b}\label{eq:stress-tube}
\end{equation}
For \(n\ne0\), let \(e_n=n/\rho_J\) and let \(e_\alpha\) be its positive
quarter-turn in the oriented normal plane. As above,
\(\pi_{\mathcal L_J}\nabla u=\nabla u|_{\mathcal L_J}\).
The \emph{tangential bulk energy} and the three \emph{transition energies} at \(q\in[s,r]\) are
\begin{equation}
\begin{aligned}
 \vartheta_{\mathcal L}^{\zeta}(q)&\coloneqq\int_{\mathcal T_{J,x}} Z\chi(\rho_J/q)|\pi_{\mathcal L_J}\nabla u|^2\,\mathrm{d}X,\\
 (\widehat\vartheta_n^{\zeta},\widehat\vartheta_\alpha^{\zeta},\widehat\vartheta_{\mathcal L}^{\zeta})(q)
 &\coloneqq\int_{\mathcal T_{J,x}}
       ZW(\rho_J/q)(|\nabla u[e_n]|^2,|\nabla u[e_\alpha]|^2,|\pi_{\mathcal L_J}\nabla u|^2)\,\mathrm{d}X .
\end{aligned}
 \tag{\ref*{eq:stress-active-centers}c}\label{eq:stress-energies}
\end{equation}
The cell and center enter through \(\Pi_J\) in \eqref{eq:stress-plane}
and \(Z\) in \eqref{eq:stress-cutoff}.
\end{definition}

The directions and the notation \(\vartheta_{\mathcal L}\),
\(\widehat\vartheta_n\), \(\widehat\vartheta_\alpha\) and
\(\widehat\vartheta_{\mathcal L}\) follow \cite[Definitions~2.10 and~2.33 and
Section~8]{NV}. Superscripts specifying a cutoff indicate the
fixed-plane window used here, with the product weights in
\eqref{eq:stress-energies}.
For \(n\ne0\), this gives
\[
 |\nabla u|^2=|\pi_{\mathcal L_J}\nabla u|^2+|\nabla u[e_n]|^2+|\nabla u[e_\alpha]|^2 .
\]
Figure~\ref{fig:frozen-window} shows the fixed-plane geometry.
The support at radius \(q\) lies in \(|n|\le8q\), so
\(\mathcal T_{J,x}\) contains the supports for all \(q\in[s,r]\).

We sum repeated indices, with \(a,b\) tangential and \(\nu\) normal.
The normal test gives the radial evolution. The tangential test
expresses the flux using derivatives of the cutoff.

\begin{proposition}\label{prop:fixed-plane-stress}
Fix an affine plane \(\Pi_J\) with direction \(\mathcal L_J\) and
coordinates as in \eqref{eq:stress-plane}. Let \(Z\) be the
tangential cutoff in \eqref{eq:stress-cutoff}, and assume its
tube \(\mathcal T_{J,x}\) in \eqref{eq:stress-tube} lies
compactly in \(\Omega\), where \(u\) is stationary harmonic. Define
\[
 S_{ij}\coloneqq\langle u_i,u_j\rangle-\tfrac12 |\nabla u|^2\delta_{ij}.
\]
Let \(\vartheta_{\mathcal L}^{\zeta},\widehat\vartheta_n^{\zeta},\widehat\vartheta_\alpha^{\zeta},\widehat\vartheta_{\mathcal L}^{\zeta}\) be given by
\eqref{eq:stress-energies}. With \(t=-\log q\), we have
\begin{equation}\label{eq:audit-stress}
 \partial_t \vartheta_{\mathcal L}^{\zeta}+2\vartheta_{\mathcal L}^{\zeta}+\widehat\vartheta_n^{\zeta}-\widehat\vartheta_\alpha^{\zeta}=G_\zeta,\quad
 \widehat\vartheta_{\mathcal L}^{\zeta}=-\partial_t \vartheta_{\mathcal L}^{\zeta}.
\end{equation}
The direct flux is
\begin{equation}
 G_\zeta\coloneqq2\int_{\mathcal T_{J,x}}
             \partial_a Z\,\chi(\rho_J/q)n_\nu S_{\nu a}\,\mathrm{d}X .
 \tag{\ref*{eq:audit-stress}a}\label{eq:stress-flux-direct}
\end{equation}
It also satisfies \(G_\zeta=G_\zeta^{(1)}+G_\zeta^{(2)}\), where
\begin{align}
 G_\zeta^{(1)}
 &\coloneqq-\int_{\mathcal T_{J,x}}
          \partial_a\partial_b Z\,\rho_J^2\chi(\rho_J/q)S_{ab}\,\mathrm{d}X ,
 \tag{\ref*{eq:audit-stress}b}\label{eq:stress-flux-tangential}\\
 G_\zeta^{(2)}
 &\coloneqq-\int_{\mathcal T_{J,x}}
          \partial_a Z\,\rho_J^2\partial_\nu[\chi(\rho_J/q)]
          S_{\nu a}\,\mathrm{d}X .
 \tag{\ref*{eq:audit-stress}c}\label{eq:stress-flux-normal-cutoff}
\end{align}
\end{proposition}

\begin{proof}
The normal variation gives the evolution identity. The tangential
variation gives the two cutoff terms in the flux.

\textit{Step 1. Normal variation.}
The field \(Y=Z\chi(\rho_J/q)n\) is smooth because \(\chi\)
is constant near zero, and it is compactly supported in
\(\Omega\) by \eqref{eq:stress-tube}. Applying the product-rule
calculation of Section~\ref{subsec:intro-stationarity} with
the profile \(\zeta\) gives
\[
 -2\vartheta_{\mathcal L}^{\zeta}-\widehat\vartheta_n^{\zeta}
 +\widehat\vartheta_\alpha^{\zeta}
 +\widehat\vartheta_{\mathcal L}^{\zeta}+G_\zeta=0 .
\]
The derivative \(\partial_t[Z\chi(\rho_J/q)]=-ZW(\rho_J/q)\)
is bounded uniformly on the fixed tube. Differentiation under
the integral, justified by \(|\nabla u|^2\in
L^1(\mathcal T_{J,x})\), gives
\(\partial_t\vartheta_{\mathcal L}^{\zeta}
=-\widehat\vartheta_{\mathcal L}^{\zeta}\), including the
one-sided derivatives at the endpoints. This proves
\eqref{eq:audit-stress}.

\textit{Step 2. Tangential variation.}
Test \eqref{eq:harmonic-and-stationary} with
\(Y=\rho_J^2\chi(\rho_J/q)\nabla_{\mathcal L_J}Z\). Its support lies in
\(\mathcal T_{J,x}\). The derivative of \(\rho_J^2\) gives the
direct flux \eqref{eq:stress-flux-direct}.

The derivatives of \(\nabla_{\mathcal L_J}Z\) and \(\chi\) give the
negatives of \eqref{eq:stress-flux-tangential} and
\eqref{eq:stress-flux-normal-cutoff}. Thus stationarity gives
\(G_\zeta-G_\zeta^{(1)}-G_\zeta^{(2)}=0\).
\end{proof}

\subsection{A signed approximation of the tangential cutoff}
The sign of the trace term is useful only if the positive part of
the Laplacian of the tangential cutoff can be controlled. We correct
the cutoff on a grid of spacing comparable to \(\gamma\). The
correction has small \(L^1\) norm, and its Laplacian has an upper
bound by positive masses that can be estimated separately.

\begin{lemma}\label{lem:tangential-cutoff}
Let \(\phi\in C_c^\infty(\R^d)\) be nonnegative with
\(\phi\ge1\) on \([-1,1]^d\). Take smooth nonnegative probability
densities \(\kappa,\omega\) supported in \(B_1\subset\R^d\), with
\(\kappa\) radial and \(\inf_{B_{1/2}}\kappa>0\).
Fix \(0<\gamma<1\) and \(0<\sigma<\gamma^2\).

Let \(z_i,a_i\) be the grid points and positive coefficients in
\eqref{eq:tangential-cutoff-atoms}. Let \(\lambda\) be the corrected
cutoff at scale \(\gamma\) in \eqref{eq:tangential-cutoff-regularization},
\(\lambda_\sigma=\lambda*\omega_\sigma\) its smoothing at scale
\(\sigma\), and \(f=\phi-\lambda_\sigma\).

The functions \(\lambda_\sigma,f\) belong to \(C_c^\infty(\R^d)\).
Their supports and the points \(z_i\) lie in a fixed ball.
The coefficients satisfy \eqref{eq:tangential-cutoff-coefficient-sums}.
There is \(C\), depending only on \(d,\phi,\kappa\), such that
\begin{equation}\label{eq:audit-kernel}
 \begin{gathered}
 \|f\|_{L^1(\R^d)}\le C\gamma^2,\quad
 \|\nabla\lambda_\sigma\|_{L^1(\R^d)}
   +\|\Delta\lambda_\sigma\|_{L^1(\R^d)}\le C,\\
 \Delta\lambda_\sigma\le\sum_i a_i\omega_\sigma(\cdot-z_i).
 \end{gathered}
\end{equation}
The weak convolution bound, uniform in \(\gamma,\sigma\), is
\begin{equation}\tag{\ref*{eq:audit-kernel}a}\label{eq:tangential-cutoff-weak-convolution}
 \|(\partial_a\partial_b\lambda_\sigma)*\cdot\|
   _{L^1(\R^d)\to L^{1,\infty}(\R^d)}\le C .
\end{equation}
The support ball also depends only on \(d,\phi,\kappa\).
In particular the bounds are uniform in \(\gamma,\sigma\).
\end{lemma}

\begin{proof}
Let \(\Delta\Gamma=\delta_0\) in \(\R^d\) and set
\(P_\gamma=\Gamma*(\delta_0-\kappa_\gamma)\), where
\(\kappa_\gamma(p)=\gamma^{-d}\kappa(p/\gamma)\).
Radial averaging gives \(P_\gamma=0\) outside \(\overline B_\gamma\).
Scaling and local integrability of \(\Gamma,\nabla\Gamma\) give
\[
 \|P_\gamma\|_1\le C\gamma^2,\qquad \|\nabla P_\gamma\|_1\le C\gamma .
\]
In dimension two the additive logarithmic constant cancels because
\(\kappa_\gamma\) has mass one. These estimates also hold in dimension
one, where \(\Gamma(p)=|p|/2\).

\emph{Construction.} Write \(c_\kappa=\inf_{B_{1/2}}\kappa\) and set
\begin{equation}\tag{\ref*{eq:audit-kernel}b}\label{eq:tangential-cutoff-atoms}
 z_i\in\frac{\gamma}{10\sqrt d}\mathbb Z^d,\quad
 a_i\coloneqq c_\kappa^{-1}\gamma^d\sup_{B_\gamma(z_i)}(\Delta\phi)_+
\end{equation}
Retain the points with \(a_i>0\). If \((\Delta\phi(p))_+>0\),
the lattice has a point \(z_i\) with \(|p-z_i|<\gamma/2\).
Then \(a_i>0\) and \(\kappa_\gamma(p-z_i)\ge\gamma^{-d}c_\kappa\).
It follows that
\begin{equation}\tag{\ref*{eq:audit-kernel}c}\label{eq:tangential-cutoff-atom-majorant}
 \sum_i a_i\kappa_\gamma(\cdot-z_i)\ge(\Delta\phi)_+.
\end{equation}
Adding the translated potentials and smoothing gives
\begin{equation}\tag{\ref*{eq:audit-kernel}d}\label{eq:tangential-cutoff-regularization}
 \begin{gathered}
 \lambda\coloneqq\phi+\sum_i a_iP_\gamma(\cdot-z_i),\quad
 \omega_\sigma(p)\coloneqq\sigma^{-d}\omega(p/\sigma),\\
 \lambda_\sigma\coloneqq\lambda*\omega_\sigma,\quad
 f\coloneqq\phi-\lambda_\sigma .
 \end{gathered}
\end{equation}
The support bounds give a common ball. By \eqref{eq:tangential-cutoff-atoms},
\[
 \#\{i:a_i>0\}\le C\gamma^{-d},\quad a_i\le C\gamma^d.
\]
Consequently
\begin{equation}\tag{\ref*{eq:audit-kernel}e}\label{eq:tangential-cutoff-coefficient-sums}
 \sum_i a_i\le C,\quad
 J_\gamma\coloneqq\sum_i\sqrt{a_i}\le C\gamma^{-d/2}.
\end{equation}
\emph{Estimates.} The bounds on \(P_\gamma\) and its gradient give
\begin{align*}
 \|f\|_{L^1(\R^d)}
 &\le \|\phi-\phi*\omega_\sigma\|_{L^1(\R^d)}
       +C\gamma^2\sum_i a_i\le C\gamma^2,\\
 \|\nabla\lambda_\sigma\|_{L^1(\R^d)}
 &\le \|\nabla\phi\|_{L^1(\R^d)}+C\gamma\sum_i a_i\le C .
\end{align*}
For the first line we used
\[
 \|\phi-\phi*\omega_\sigma\|_{L^1(\R^d)}\le C\sigma
 \quad\text{and}\quad \sigma<\gamma^2 .
\]
Since \(\Delta P_\gamma=\delta_0-\kappa_\gamma\) and both measures
have mass one, we have
\[
 \|\Delta\lambda_\sigma\|_{L^1(\R^d)}
 \le\|\Delta\lambda\|_{\mathrm{TV}(\R^d)}
 \le\|\Delta\phi\|_{L^1(\R^d)}+2\sum_i a_i\le C .
\]
The majorant \eqref{eq:tangential-cutoff-atom-majorant} gives
\[
 \Delta\lambda
 =\Delta\phi+\sum_i a_i\bigl(\delta_{z_i}-\kappa_\gamma(\cdot-z_i)\bigr)
 \le\sum_i a_i\delta_{z_i}.
\]
Convolving with the nonnegative kernel in
\eqref{eq:tangential-cutoff-regularization} gives the Laplacian bound
in \eqref{eq:audit-kernel}. For \(g\in L^1\), convolution by
\(\partial_i\partial_j\lambda_\sigma\) is the multiplier
\(\xi_i\xi_j/|\xi|^2\) applied to \((\Delta\lambda_\sigma)*g\).
The weak \((1,1)\) estimate for this multiplier
\cite{CZ,Stein} and Young's inequality give
\eqref{eq:tangential-cutoff-weak-convolution}. In dimension one
Young's inequality alone suffices.
\end{proof}

\subsection{The time-integrated flux}\label{subsec:time-integrated-flux}
We keep the tangential width \(w=\mathsf L r\) fixed while \(q\) varies on
\([s,r]\), where \(r,s,w\) are given in \eqref{eq:stress-grid}.

\begin{definition}\label{def:flux-inputs}
Let \(X_j,\tau\) be the active set and shift in
\eqref{eq:stress-active-centers}, \(\Pi_J\) the plane in
\eqref{eq:stress-plane}, and \(p_x\) the center in
\eqref{eq:stress-center}. After fixing \(B\), choose \(0<\gamma<1\)
before \(\mathsf L \) and impose
\begin{equation}\tag{\ref*{eq:audit-kernel}f}\label{eq:flux-mollification-scale}
 0<\sigma<\min\{\gamma^2,\tau/(100\mathsf L r_0)\}
 \quad\Longrightarrow\quad \sigma w\le\tau/100 .
\end{equation}
Both endpoint scales use the same plane and tangential window.
\begin{equation}\tag{\ref*{eq:audit-time}a}\label{eq:flux-time-weights}
 \begin{gathered}
 q_e\in\{s,512s\}\subset[s,r],\quad
 t_0=-\log r,\quad t_e=-\log q_e,\quad q=e^{-t},\\
 a(t)=1\quad\text{or}\quad a(t)=e^{-2(t_e-t)} .
 \end{gathered}
\end{equation}
For the flux \(G_\zeta\) of \eqref{eq:stress-flux-direct}, define its \emph{signed scale integral} by
\begin{equation}\tag{\ref*{eq:audit-time}b}\label{eq:flux-time-integral}
 \mathcal G_{\zeta,a}
 \coloneqq\int_{t_0}^{t_e}a(t)G_\zeta(t)\,\mathrm{d}t .
\end{equation}

Let \(C_{\mathrm{supp}}\) exceed the radius of the fixed support
ball for the kernels in \eqref{eq:audit-kernel}, including
\(\omega_\sigma(\cdot-z_i)\). In the tangential coordinates of
\eqref{eq:stress-plane}, define
\begin{equation}\tag{\ref*{eq:audit-kolmogorov}a}\label{eq:flux-input-neighborhood}
 p(J)\coloneqq\{p_x:x\in J\},\quad
 J^+\coloneqq B_{C_{\mathrm{supp}}w}(p(J)).
\end{equation}
Let \(\rho_J=|n|\) be the distance to \(\Pi_J\) in
\eqref{eq:stress-plane}. The enlarged tube has normal disk \(|n|\le8r\).
For \(p\in J^+\), let \(p_J\)
measure tangential energy on the disk and \(b_J\) full energy
on the closed normal shell.
\begin{equation}\tag{\ref*{eq:audit-time}c}\label{eq:flux-input-densities}
 \begin{gathered}
 \mathcal T_J^+\coloneqq\{X:p(X)\in J^+,\ |n(X)|\le8r\}\subset\!\subset\Omega,\\
 p_J(p)\coloneqq\int_{|n|\le8r}|\pi_{\mathcal L_J}\nabla u|^2\,\mathrm{d}n,\quad
 b_J(p)\coloneqq\int_{s/16\le|n|\le8r}|\nabla u|^2\,\mathrm{d}n .
 \end{gathered}
\end{equation}
Use the convolution convention
\[
 (k*g)(p_x)=\int_{\R^d} k(p_x-p)g(p)\,\mathrm{d}p .
\]
The slices in \eqref{eq:flux-input-densities} are defined for
almost every \(p\) by Fubini and belong to \(L^1(J^+)\).
Extend them by zero in the convolution formula.
\end{definition}

For the difference \(f=\phi-\lambda_\sigma\), multiply
\eqref{eq:audit-stress} by either weight \(a\) of
\eqref{eq:flux-time-weights} and integrate by parts. This gives
\begin{equation}\label{eq:audit-time}
 \begin{aligned}
 \mathcal G_{f,a}&=[a\vartheta_{\mathcal L}^{f}]_{t_0}^{t_e}
 +\int_{t_0}^{t_e}\big[(2a-a')\vartheta_{\mathcal L}^{f}+a(\widehat\vartheta_n^{f}-\widehat\vartheta_\alpha^{f})\big]\,\mathrm{d}t,\\
 |\mathcal G_{f,a}|&\le C_B\int_{J^+}|f_w(p-p_x)|
                  \bigl(p_J(p)+b_J(p)\bigr)\,\mathrm{d}p .
 \end{aligned}
\end{equation}
For the estimate, the bulk cutoff is supported on \(\rho_J\le8r\)
and its derivative on \(s/16\le\rho_J\le8r\). Thus the bulk term
is bounded by the integral of \(|f_w|p_J\), and both transition
terms by the integral of \(C_\chi|f_w|b_J\), on \(J^+\).
Both weights satisfy \(0\le a\le1\), \(|a'|\le2\), and
\(t_e-t_0\le\log B\). Hence \(C_B\) depends only on \(B,\chi\).

For the corrected cutoff \(Z(p)=(\lambda_\sigma)_w(p-p_x)\),
the tangential domain variation gives three terms. In
\eqref{eq:stress-flux-tangential} split
\(-S_{ij}=-\langle u_i,u_j\rangle+\tfrac12|\nabla u|^2\delta_{ij}\)
and retain the normal-cutoff term of
\eqref{eq:stress-flux-normal-cutoff}. The resulting integrals are
\begin{align}
 \mathcal G_{\nabla\chi}
 &\coloneqq-\int_{t_0}^{t_e}a(t)\int_{\mathcal T_{J,x}}
      \rho_J^2(\partial_i Z)\partial_\nu[\chi(\rho_J/q)]S_{\nu i}\,
      \mathrm{d}X\,\mathrm{d}t
 \tag{\ref*{eq:audit-time}d}\label{eq:flux-signed-normal}\\
 \mathcal G_{\mathrm{tan}}
 &\coloneqq-\int_{t_0}^{t_e}a(t)\int_{\mathcal T_{J,x}}
      \rho_J^2\chi(\rho_J/q)(\partial_i\partial_j Z)\langle u_i,u_j\rangle\,
      \mathrm{d}X\,\mathrm{d}t
 \tag{\ref*{eq:audit-time}e}\label{eq:flux-signed-tensor}\\
 \mathcal G_{\mathrm{tr}}
 &\coloneqq\frac12\int_{t_0}^{t_e}a(t)\int_{\mathcal T_{J,x}}
      \rho_J^2\chi(\rho_J/q)(\Delta_p Z)|\nabla u|^2\,\mathrm{d}X\,\mathrm{d}t .
 \tag{\ref*{eq:audit-time}f}\label{eq:flux-signed-trace}
\end{align}
For \(p\in J^+\), let \(g_{ij}(p)\) be the tensor integral over the
normal disk of \(\mathcal T_J^+\) in \eqref{eq:flux-input-densities}.
There is \(C_B\), depending only on \(B,\chi\), such that
\begin{equation}\tag{\ref*{eq:audit-time}g}\label{eq:flux-tensor-input}
 \begin{aligned}
 g_{ij}(p)&\coloneqq\int_{t_0}^{t_e}a(t)
      \int_{|n|\le8r}\left(\frac{\rho_J}{r}\right)^2
      \chi(\rho_J/q)\langle u_i,u_j\rangle\,\mathrm{d}n\,\mathrm{d}t,\\
 |g_{ij}(p)|&\le C_B p_J(p).
 \end{aligned}
\end{equation}
In terms of \(b_J\) in \eqref{eq:flux-input-densities} and \(g_{ij}\)
in \eqref{eq:flux-tensor-input}, we have
\begin{equation}\tag{\ref*{eq:audit-time}h}\label{eq:flux-signed-kernel-bounds}
 \begin{aligned}
 |\mathcal G_{\nabla\chi}|
 &\le C_B \mathsf L ^{-1}\int_{J^+}(|\nabla\lambda_\sigma|)_w(p-p_x)b_J(p)\,\mathrm{d}p,\\
 \mathcal G_{\mathrm{tan}}
 &=-\mathsf L ^{-2}\sum_{i,j}\int_{J^+}
       (\partial_i\partial_j\lambda_\sigma)_w(p-p_x)g_{ij}(p)\,\mathrm{d}p .
 \end{aligned}
\end{equation}
The integrated flux in \eqref{eq:flux-time-integral} satisfies
\[
 \mathcal G_{\lambda_\sigma,a}
 =\mathcal G_{\nabla\chi}+\mathcal G_{\mathrm{tan}}+\mathcal G_{\mathrm{tr}} .
\]
On the support of \(\nabla_n\chi\), we have
\(s/16\le\rho_J\le8r\) and \(\rho_J^2|\nabla_n\chi|\le C_\chi r\).
With \(|S_{\nu i}|\le C|\nabla u|^2\), the first derivative of
\(Z\) therefore costs \(r/w=\mathsf L^{-1}\). In the tensor term
two derivatives give \(r^2/w^2=\mathsf L^{-2}\).
Finally \(\rho_J/r\le8\) on the bulk support and
\(|\langle u_i,u_j\rangle|\le|\pi_{\mathcal L_J}\nabla u|^2\).
Integrating for at most \(\log B\) gives \(|g_{ij}|\le64(\log B)p_J\).

For the trace term, the factor multiplying \(\Delta_pZ\) in
\eqref{eq:flux-signed-trace} is nonnegative. This permits the
one-sided bound in \eqref{eq:audit-kernel} before taking any
square roots. For each atom \((z_i,a_i)\), set
\begin{equation}\label{eq:audit-atom}
 D_{J,i}(x)\coloneqq\int_{\mathcal T_J^+}
 \omega_{\sigma w}(p-p_x-wz_i)
 \left(\frac{\rho_J(X)}{r}\right)^2\,\mathrm{d}\mu(X).
\end{equation}
The kernel is supported in \(J^+\) by
\eqref{eq:flux-input-neighborhood}. Inserting the upper bound for
\(\Delta\lambda_\sigma\) in \eqref{eq:flux-signed-trace}, using
\(0\le a\chi\le1\), and integrating for at most \(\log B\) gives
\begin{equation}\tag{\ref*{eq:audit-atom}c}\label{eq:flux-trace-bound}
 (\mathcal G_{\mathrm{tr}})_+\le C_B\mathsf L^{-2}\sum_i a_iD_{J,i}(x).
\end{equation}

\subsection{Passage to square-root sums}

\begin{definition}\label{def:flux-sums}
Let \(r=r_j,s=r/B,w=\mathsf L r\) be as in \eqref{eq:stress-grid}
and \(X_j\) as in \eqref{eq:stress-active-centers}. Let
\(0\le\eta\le1\) be the horizontal cutoff in item~(\ref{def:chart-side-cutoff})
of Definition~\ref{def:curved-chart-parameters}, compactly supported
in \(U_0\). Write \(X=(y,z)\) and \(\mathcal D(X)=|z-\graphheight (y)|\), the depth in
Definition~\ref{def:normal-depth}. For \(x\in X_j\), define the \emph{true shell} and its \emph{normalized shell energy} by
\begin{equation}\tag{\ref*{eq:audit-atom}a}\label{eq:flux-true-shell}
 \begin{aligned}
 \mathcal S_j(x)&\coloneqq
 \{X=(y,z)\in\Omega:y\in B_4^d\cap(x+(-w/8,w/8)^d),\
       s<\mathcal D(X)\le r\},\\
 \vartheta_{\mathrm{sh},j}(x)&\coloneqq w^{-d}\int_{\mathcal S_j(x)}\mathrm{d}\mu(X).
 \end{aligned}
\end{equation}
Figure~\ref{fig:true-shell-geometry} shows this shell.

For \(\vartheta_{\mathcal L}^{\phi}(r_j)\) in \eqref{eq:stress-energies} and
\(\mathcal G_{\phi,a}\) in \eqref{eq:flux-time-integral}, define
\begin{equation}\tag{\ref*{eq:audit-atom}b}\label{eq:flux-square-root-sums}
 \begin{gathered}
 U_L\coloneqq\sum_j\int_{X_j}\eta(x)\sqrt{\vartheta_{\mathcal L}^{\phi}(r_j)}\,\mathrm{d}x,\quad
 U_{\mathrm{sh}}\coloneqq\sum_j\int_{X_j}\eta(x)\sqrt{\vartheta_{\mathrm{sh},j}(x)}\,\mathrm{d}x,\\
 U_{G,a}\coloneqq\sum_j\int_{X_j}\eta(x)\sqrt{(\mathcal G_{\phi,a})_+}\,\mathrm{d}x .
 \end{gathered}
\end{equation}
\end{definition}

On a side-\(w\) cell \(J\) meeting \(X_j\), suppose \(k\) is
supported in \(B_{C_{\mathrm{supp}}}\) and convolution by \(k\) has
weak \((1,1)\) norm at most \(v\). Its mass-preserving dilation
\(k_w\) has the same bound. For \(g\in L^1_{\mathrm{loc}}\) one has
\begin{equation}\label{eq:audit-kolmogorov}
 \int_{J\cap X_j}|(k_w*g)(p_x)|^{1/2}\,\mathrm{d}x
 \le C|J|^{1/2}\left(v\int_{J^+}|g(p)|\,\mathrm{d}p\right)^{1/2}.
\end{equation}
Indeed, on the image of \(J\) under \(x\mapsto p_x\) only
\(\indicator_{J^+}g\) contributes. At height \(h>0\) the distribution
function of \(|k_w*(\indicator_{J^+}g)|^{1/2}\) there is bounded by
\(\min\{|p(J)|,v\|\indicator_{J^+}g\|_1/h^2\}\), where
\(|p(J)|\) denotes its volume. Integrating in \(h\) and applying
the Jacobian bounds \eqref{eq:stress-center} proves
\eqref{eq:audit-kolmogorov} with a dimensional constant. The same proof
applies to a measure kernel with \(v=\|k\|_{\mathrm{TV}}\), by Young's inequality.

Let \(e_J\) be either density \(p_J,b_J\) in
\eqref{eq:flux-input-densities}. Let \(X_j\) and \(J^+\) be
as in \eqref{eq:stress-active-centers} and
\eqref{eq:flux-input-neighborhood}. With the horizontal cutoff
\(\eta\) of Definition~\ref{def:flux-sums}, set
\begin{equation}\tag{\ref*{eq:audit-kolmogorov}b}\label{eq:flux-convolution-sums}
 Q(e)\coloneqq\sum_{j,J}\bigl(\sup_{J\cap X_j}\eta\bigr)|J|^{1/2}
                         \left(\int_{J^+}e_J(p)\,\mathrm{d}p\right)^{1/2},
\end{equation}
where \(J\) ranges over the cubes meeting \(X_j\).

Section~\ref{geo:section} bounds the convolution sums \(Q(p),Q(b)\)
of \eqref{eq:flux-convolution-sums} and the shifted traces
\(D_{J,i}\) of \eqref{eq:audit-atom} in terms of \(U_L,U_{\mathrm{sh}}\)
from \eqref{eq:flux-square-root-sums}.
\begin{equation}\label{eq:audit-transfer-inputs}
 Q(p)\le C_BU_L+C_{B,\mathsf L },\quad Q(b)\le C_BU_{\mathrm{sh}}+C_{B,\mathsf L },
\end{equation}
\begin{equation}\label{eq:audit-transfer-atoms}
 \sum_{j,J}\int_{J\cap X_j}\eta(x)\sqrt{D_{J,i}(x)}\,\mathrm{d}x
 \le C_BU_{\mathrm{sh}}+C_{B,\mathsf L }\quad\text{for every }i .
\end{equation}
The leading constant \(C_B\) in these bounds is independent of
\(\mathsf L ,\gamma,\sigma,\tau\), and \eqref{eq:audit-transfer-atoms} is
uniform in the atom location in the fixed support ball.
The additive constants may also depend on the chart, target,
energy bound, and \(\eta\). They are uniform in \(\sigma,\tau\).

\begin{proposition}\label{prop:stress-flux}
Assume the convolution and trace bounds
\eqref{eq:audit-transfer-inputs} and \eqref{eq:audit-transfer-atoms}.
For either weight \(a\) in \eqref{eq:flux-time-weights}, the sum
defined in \eqref{eq:flux-square-root-sums} satisfies
\begin{equation}\label{eq:audit-signed-final}
 U_{G,a}\le C_B\bigl[\gamma+\mathsf L ^{-1/2}+(1+J_\gamma)\mathsf L ^{-1}\bigr]
                  (U_L+U_{\mathrm{sh}})+C_{B,\gamma,\mathsf L }.
\end{equation}
The coefficient \(C_B\) depends on \(d,B\), the fixed cutoff profiles,
and the leading coefficients in \eqref{eq:audit-transfer-inputs}
and \eqref{eq:audit-transfer-atoms}. It is independent of
\(\mathsf L ,\gamma,\sigma,\tau\). The additive constant also uses
\(\mathsf L ,\gamma\) and the additive bounds in those estimates. It is
uniform in \(\sigma,\tau\).
\end{proposition}

\begin{proof}
We estimate the cutoff difference and the two derivative terms,
then sum the trace term using the atomic majorant.

The cutoff satisfies \(\phi=f+\lambda_\sigma\) by
\eqref{eq:tangential-cutoff-regularization}.
Linearity and \eqref{eq:flux-signed-normal}--\eqref{eq:flux-signed-trace} give
\[
 \mathcal G_{\phi,a}
 =\mathcal G_{f,a}+\mathcal G_{\nabla\chi}
  +\mathcal G_{\mathrm{tan}}+\mathcal G_{\mathrm{tr}} .
\]
It follows that
\[
 \sqrt{(\mathcal G_{\phi,a})_+}\le
 \sqrt{|\mathcal G_{f,a}|}+\sqrt{|\mathcal G_{\nabla\chi}|}
 +\sqrt{|\mathcal G_{\mathrm{tan}}|}+\sqrt{(\mathcal G_{\mathrm{tr}})_+}.
\]

\textit{Step 1. Cutoff difference and derivative terms.}
Apply \eqref{eq:audit-kolmogorov} on each cell and sum using
\eqref{eq:flux-convolution-sums}. This gives
\begin{align*}
 \sum_{j,J}\int_{J\cap X_j}\eta(x)|\mathcal G_{f,a}(x)|^{1/2}\,\mathrm{d}x
 &\le C_B\gamma[Q(p)+Q(b)],\\
 \sum_{j,J}\int_{J\cap X_j}\eta(x)|\mathcal G_{\nabla\chi}(x)|^{1/2}\,\mathrm{d}x
 &\le C_B\mathsf L^{-1/2}Q(b),\\
 \sum_{j,J}\int_{J\cap X_j}\eta(x)|\mathcal G_{\mathrm{tan}}(x)|^{1/2}\,\mathrm{d}x
 &\le C_B\mathsf L^{-1}Q(p).
\end{align*}
For the convolution at \(p_x\), the first two kernels are
\(|f(-p)|\) and \(|\nabla\lambda_\sigma(-p)|\) before dilation.
Their \(L^1(\R^d)\) bounds are in \eqref{eq:audit-kernel};
the flux bounds are \eqref{eq:audit-time} and
\eqref{eq:flux-signed-kernel-bounds}.

For \(\mathcal G_{\mathrm{tan}}\), the reflected kernel
\(p\mapsto(\partial_i\partial_j\lambda_\sigma)(-p)\)
has the weak bound \eqref{eq:tangential-cutoff-weak-convolution}.
The factor \(\mathsf L ^{-2}\) comes from \eqref{eq:flux-signed-kernel-bounds}
and \(|g_{ij}|\le C_Bp_J\) from \eqref{eq:flux-tensor-input}.

\textit{Step 2. Trace term and summation.}
For \(\mathcal G_{\mathrm{tr}}\), take square roots in
\eqref{eq:flux-trace-bound} and use
\[
 \left(\sum_i a_iD_{J,i}\right)^{1/2}
 \le \sum_i \sqrt{a_i}\sqrt{D_{J,i}}
\]
with \(D_{J,i}\) from \eqref{eq:audit-atom}. By
\eqref{eq:audit-transfer-atoms},
\[
 \sum_{j,J}\int_{J\cap X_j}\eta(x)
     \sqrt{(\mathcal G_{\mathrm{tr}}(x))_+}\,\mathrm{d}x
 \le \mathsf L ^{-1}J_\gamma(C_BU_{\mathrm{sh}}+C_{B,\mathsf L }).
\]
Add these four bounds. Substituting \eqref{eq:audit-transfer-inputs}
for \(Q(p),Q(b)\) gives the coefficient of \(U_L+U_{\mathrm{sh}}\) in
\eqref{eq:audit-signed-final}. The bound on \(J_\gamma\) in
\eqref{eq:tangential-cutoff-coefficient-sums} puts the remaining
terms in \(C_{B,\gamma,\mathsf L }\).
\end{proof}

\section{Flux estimates and transfer between scales}\label{geo:section}

The identity of Section~\ref{sec:audit-signed} is written
relative to the plane fixed in a window. The actual shells
are measured from the reference graph, and the plane can
change between successive windows. We compare these
geometries to verify the flux bounds, transfer the
tangential decay from \(r\) to \(s=r/B\), and recover the
energy of the true shell.

Let \(u\) be stationary harmonic on \(\Omega\) with annular
data \(\graphheight,\stopgraph,\Lambda_*\) from
Definition~\ref{def:annular-data}.

Write \(d=m-2\) and \(X=(y,z)\in\R^d\times\R^2\).
The depth \(\mathcal D\) in Definition~\ref{def:normal-depth},
the energy measure, and the shifted radius in
\eqref{eq:stress-active-centers} are
\[
 \mathcal D(X)=|z-\graphheight (y)|,\quad \mu=|\nabla u|^2\,\mathrm{d}X,\quad
 \stopgraphtau(y)=\stopgraph (y)+\tau,\quad \tau>0.
\]
All physical balls lie in the interior enlargement of the chart,
where the energy growth bound of Definition~\ref{def:annular-data} gives
\[
 \mu(B_a)\le\Lambda_*a^d.
\]
The graph and stopping radius are Lipschitz.

\begin{remark}
At a comparison radius \(r'\), write \(c(y,r')\in\R^2\) for the
height of the center \((y,c(y,r'))\) from Lemma~\ref{lem:center}.
Let \(\mathcal L_{\mathcal T_{r'}}(y)\) be the linear tangent direction to the center
graph at \(y\), with \(r'\) fixed.

On the \((M_c,r_0)\)-admissible windows of
Definition~\ref{def:moment-window}, the center displacement and slope
bounds of Lemmas~\ref{lem:center} and \ref{lem:center-drift},
and the weight \(\beta\) in \eqref{jet:beta}, give
\begin{align}
 \frac{|c(y,r')-\graphheight (y)|}{r'}+|D_yc(y,r')|&\le\epsilon_c,\nonumber\\
 r'|D_y^2c(y,r')|+|\partial_{r'}c(y,r')|
       +r'|\partial_{r'}D_yc(y,r')|&\le\beta(y,r').
 \label{geo:center}
\end{align}
For the radius derivatives, use \(\partial_t=-r'\partial_{r'}\)
at fixed \(y\) in \eqref{jet:beta}. Decreasing \(\delta\) in
\eqref{jet:annular-data} makes \(\epsilon_c\), \(\operatorname{Lip}\graphheight \),
and \(\operatorname{Lip}\stopgraph \) small. The pointwise bound in
\eqref{jet:betasum} makes \(\sup\beta\) small also.

A plane comparison can change both the horizontal label and the
radius. To control the derivatives in \eqref{geo:center} throughout
such a comparison, we take one supremum of \(\beta\) for each cube
and radius.

Let \(v=2^{-k}r_0\), \(k\ge0\), and let \(I\in\mathcal I_v\) be
a cube of side \(v\) from Lemma~\ref{lem:envelope}.
Here \(U_0\) is chosen for the enlarged chart. This dyadic grid includes the
scales \(r_j\) in \eqref{eq:stress-grid} since \(B\) is a power of two.
For \(A\ge2\) the enlarged cube supremum of
Definition~\ref{def:center-beta} already controls every comparison
with closed distance and radius bounds. Indeed,
\begin{equation}
 \beta(y,q)\le\beta_{v,I}^{[2A]}
 \quad\text{if }y\in U_1,\ (y,q)\text{ is admissible},\quad
 \operatorname{dist}(y,I)\le Av,\quad v/A\le q\le Av .
 \tag{\ref*{geo:budget}d}\label{geo:beta-neighborhood}
\end{equation}
The factor two puts the endpoints inside the open ranges of that
definition. With the corresponding chart margins,
\eqref{jet:betasum} gives
\begin{equation}\label{geo:budget}
 \sum_{v,I}|I|\beta_{v,I}^{[2A]}\le C_A .
\end{equation}
\end{remark}

\begin{definition}\label{def:curved-chart-parameters}
An \emph{annular chart} satisfies the following scale, slope, and
support conditions. They keep the cutoff supports and paths between
centers in the chart, so \eqref{geo:budget} applies along each path.
\begin{enumerate}
\item\label{def:chart-scale-stopping}
\emph{Scales and stopping.} Let \(r,s,w\) and \(X_j\) be given
by \eqref{eq:stress-grid} and \eqref{eq:stress-active-centers}.
Choose \(C_\phi\) to bound \(|p-p_x|/w\) on \(J^+\) in
\eqref{eq:flux-input-neighborhood} and the horizontal displacement
\(|y-x|/w\) on \(\mathcal T_J^+\) in \eqref{eq:flux-input-densities}.
Choose \(B\) large
in terms of \(d\) and the fixed cutoff bounds, with \(C_\phi/B<1/8\), so the tubes
fit in the parent plateau. The child cutoff condition is
\eqref{geo:child-plateau-margin}. Choose \(M\ge4BM_c\), where
\(M_c\) is the stopping multiple in Definition~\ref{def:moment-window}. The shift \(\tau>0\) in \eqref{eq:stress-active-centers} makes the scale
sums finite since \(X_j\ne\varnothing\) implies \(r_j\ge M\tau\).

\item\label{def:chart-slope-margins}
\emph{Slope bounds.} Fix \(C_h\ge\max\{1,\sqrt d\}\) so that
the horizontal displacements in the enlarged tubes, comparison
paths and enlarged balls at radius \(r\) are bounded by \(C_h\mathsf L r\).
With \(B,\mathsf L ,M\) fixed, take the slopes so that
\begin{equation}
 C_g B\mathsf L(\epsilon_c+\operatorname{Lip}\graphheight )\le1/512,\quad
 C_h BM\mathsf L\operatorname{Lip}\stopgraph \le7/2560 .
 \tag{\ref*{geo:budget}a}\label{geo:chart-slopes}
\end{equation}
Here \(C_g\) is fixed by the horizontal support enlargement, and
\(\epsilon_c\) is the center and slope bound in
\eqref{geo:center}. The first bound controls the height error between
the graph and the frozen plane across an enlarged cell. The second controls the
change in stopping radius along a horizontal comparison.

\item\label{def:chart-side-cutoff}
\emph{Horizontal sets and cutoff.} Let \(U_0,U_1\) be the open
sets in Section~\ref{subsec:window-envelope}, with
\(\overline{U_0}\subset U_1\) and \(\overline{U_1}\subset B_4^d\).
Fix an open set \(V\)
with \(\overline V\subset U_0\). Take a Lipschitz cutoff
\(0\le\eta\le1\), compactly supported in \(U_0\) and equal to one
near \(\overline V\).

\item\label{def:chart-comparison-windows}
\emph{Comparison windows.} With \(B,\mathsf L \) fixed, choose the
factor \(A_0\) to cover the enlarged supports and the paths of the
plane comparisons. Take \(A\ge2A_0\) large enough for each use
of \eqref{geo:budget}.

\item\label{def:chart-center-margins}
\emph{Center estimate margins.} Use Proposition~\ref{prop:center-sum}
with comparison factor \(2A\) for \eqref{geo:budget} and \(2\) for
\eqref{jet:angular-l1}. In addition to \eqref{jet:window-margins},
set \(D'=1+\max\{2,D(D+\sqrt d)\}\) for each \(D\in\{2A,2\}\).
Here \(K\) is the window enlargement in Definition~\ref{def:moment-window},
\(Q_\rho\) is the heat support factor in Definition~\ref{def:heat-pinching},
and \(R_{D',K}\) is the graph-ball factor of Lemma~\ref{lem:envelope}.
Write \(b=\operatorname{dist}(\overline{U_0},\R^d\setminus U_1)\)
and let \(b_\Omega\) be the distance from the center submanifold over
\(\overline U_1\) to \(\R^m\setminus\Omega\).
Require
\[
 (R_{D',K}+\sqrt d/2)r_0<b,\quad
 4Q_\rho K D'r_0<b_\Omega,\quad
 4K D'r_0\le20 .
\]
These bounds keep the envelope labels in \(U_1\), the heat kernels
in \(\Omega\), and the heat scales in the range of
\eqref{jet:annular-data}.

\item\label{def:chart-horizontal-margin}
\emph{Horizontal margin.} Require the horizontal enlargements
of \(\operatorname{supp}\eta\) to lie in \(U_0\), and impose
\[
 C\mathsf L r_0<\operatorname{dist}(\operatorname{supp}\eta,\R^d\setminus U_0).
\]
Here \(C\) covers the cell widths and the enlargements of supports
and comparison paths. All cell sums use only these enlargements,
even when the cutoff is omitted.
\end{enumerate}
\end{definition}

Choose the horizontal region \(V_{\mathrm{ang}}\) of the
angular integral estimate \eqref{jet:angular-l1} so that
\begin{equation}
 C\mathsf L r_0<\operatorname{dist}(\operatorname{supp}\eta,\R^d\setminus V_{\mathrm{ang}}).
 \tag{\ref*{geo:budget}b}\label{geo:angular-margin}
\end{equation}
Here \(C\) also covers the horizontal displacements to the inverse
labels in Lemma~\ref{lem:circle-coordinates}.

For a participating cell \(J\) meeting \(X_j\), take \(x\in J\cap X_j\).
The chart margin puts its center \(y_J\) in \(U_0\subset U_1\).
The activity condition \eqref{eq:stress-active-centers} and
the slope bound \eqref{geo:chart-slopes} give
\[
 M_c\stopgraph (y_J)\le\frac{M_c}{M}r+C M_c\mathsf L r\operatorname{Lip}(\stopgraph )<r.
\]
Thus \((y_J,r)\) is admissible. For an adjacent-scale comparison
with \(x'\in X_{j+1}\), a point \(y\) on a horizontal comparison
segment lies in \(U_1\) and satisfies \(|y-x'|\le C\mathsf L r\). Using
\(s=r/B\) from \eqref{eq:stress-grid}, we have
\begin{equation}
 M_c\stopgraph (y)\le\frac{M_c}{M}s+C B M_c\mathsf L\operatorname{Lip}(\stopgraph )\,s<s.
 \tag{\ref*{geo:budget}c}\label{geo:active-path}
\end{equation}
Consequently the windows along these segments with scales in
\([s,r]\) are admissible.

\subsection{Freezing the tube}
We use the tangent plane at the cell center for every window in
that cell.

\begin{definition}\label{def:frozen-window}
Let \(J\) be a cell of side \(w=\mathsf L r\) at \(r=r_j\) in
\eqref{eq:stress-grid}, meeting \(X_j\) in
\eqref{eq:stress-active-centers}. Let \(y_J\) be its center. The moment equation
\eqref{jet:root} defines the height \(c\). Set
\begin{equation}
 A_J\coloneqq D_yc(y_J,r),\quad
 \ell_J(y)\coloneqq c(y_J,r)+A_J(y-y_J),\quad
 C_J(x)\coloneqq(x,\ell_J(x)).
 \tag{\ref*{geo:taylor}a}\label{geo:frozen-affine-data}
\end{equation}
The \emph{frozen tangent plane} \(\Pi_J\) in
\eqref{eq:stress-plane} is the graph of \(\ell_J\), with direction
\(\mathcal L_J\). It is the tangent plane to the approximating submanifold
\(\mathcal T_r\) over \(y_J\). Use orthonormal coordinates
\((p,n)\) centered at \(C_J(y_J)\), with frames close to the
horizontal and vertical frames. For \(x\in J\) and a point \(X\), put
\begin{equation}
 p_x=p(C_J(x)),\quad \rho_J(X)\coloneqq|n(X)|.
 \tag{\ref*{geo:taylor}b}\label{geo:frozen-adapted-data}
\end{equation}
For \(\zeta=\phi\), the cutoff \(Z\) is given by
\eqref{eq:stress-cutoff}, and \(\vartheta_{\mathcal L}^{\phi,J}\) is the \(\vartheta_{\mathcal L}^{\zeta}\) of
\eqref{eq:stress-energies} on this plane, so
\begin{equation}
 Z(p)=w^{-d}\phi((p-p_x)/w),\quad \vartheta_{\mathcal L,j}(x)\coloneqq \vartheta_{\mathcal L}^{\phi,J}(x,r).
 \tag{\ref*{geo:taylor}c}\label{geo:frozen-tangential-energy}
\end{equation}
\end{definition}

For the comparisons of the planes in \eqref{geo:frozen-affine-data},
define \(\beta_r^*(x)\) as the supremum of \(\beta(y,r')\) from
\eqref{jet:beta} over all \((y,r')\) in the window
\begin{equation}\tag{\ref*{geo:taylor}e}\label{geo:frozen-comparison-window}
 |y-x|\le A_0r,\quad r/A_0\le r'\le A_0r,\quad
 y\in U_1,\quad M_c\stopgraph (y)<r'\le r_0 ,
\end{equation}
where \(A_0\) depends only on \(B,\mathsf L ,d,\phi\). On a cube \(I\) of
side \(r\), the supremum is bounded by \(\beta_{r,I}^{[2A]}\) from
\eqref{geo:beta-neighborhood} for \(A\) sufficiently large.
Its sum is controlled by \eqref{geo:budget}.

We compare the frozen tube with the true shell in
\eqref{eq:flux-true-shell}. The horizontal comparison locates its
cutoff support. The depth comparison lets us transfer energy
between the two regions.

\begin{lemma}\label{lem:frozen-geometry}
At scale \(r=r_j\), let the cell \(J\) of side \(w\) meet \(X_j\), and
fix \(x\in J\). Use the affine graph and coordinates of
\eqref{geo:frozen-affine-data}--\eqref{geo:frozen-adapted-data}
and the supremum \(\beta_r^*(x)\) of \eqref{geo:frozen-comparison-window}.
Write \(\mathcal L_{\mathcal T_r}(y)\) for the tangent direction to
the graph at \((y,c(y,r))\). Then the following estimates hold.

\begin{enumerate}
\item \emph{Tangential coordinates.}
For small slope the affine map \(x\mapsto p_x\) satisfies the
Jacobian bounds in \eqref{eq:stress-center}. Let \(C_\phi\) be the
support bound in item~(\ref{def:chart-scale-stopping}) of
Definition~\ref{def:curved-chart-parameters}, for the cutoffs in
\eqref{eq:stress-tube} and \eqref{eq:audit-atom}. The horizontal bound is
\begin{equation}
 |p-p_x|\le C_\phi w,\quad \rho_J\le8r
 \quad\Longrightarrow\quad |y-y_J|\le C_{d,\phi}w .
 \tag{\ref*{geo:taylor}d}\label{geo:frozen-tube-horizontal}
\end{equation}

\item \emph{Affine approximation.}
There is \(C_{\mathsf L}\), depending only on \(d,\mathsf L \) and the fixed support
enlargements, such that on the horizontal range in
\eqref{geo:frozen-tube-horizontal} and its fixed enlargements,
\begin{equation}
 |\ell_J(y)-c(y,r)|\le C_{\mathsf L}r\beta_r^*(x),\quad
 |\mathcal L_J-\mathcal L_{\mathcal T_r}(y)|\le C_{\mathsf L}\beta_r^*(x).
 \label{geo:taylor}
\end{equation}
The plane norm is the norm of the difference of orthogonal projections.

\item \emph{Normal distances.}
For \(e=z-\ell_J(y)\),
\begin{equation}
 \rho_J^2=e^T(I+A_J A_J^T)^{-1}e .
 \label{geo:distance}
\end{equation}
Under the slope bounds \eqref{geo:chart-slopes}, with the annular
parameter sufficiently small, points on the same horizontal range
and its fixed enlargements satisfy
\begin{equation}
 \min\{\mathcal D,\rho_J\}\le10r
 \quad\Longrightarrow\quad |\rho_J-\mathcal D|\le s/128 .
 \tag{\ref*{geo:distance}a}\label{geo:frozen-depth-comparison}
\end{equation}

\item \emph{The cutoff plateau.}
\begin{equation}
 y\in x+(-w/8,w/8)^d,\quad \mathcal D\le r
 \quad\Longrightarrow\quad p\in p_x+(-w,w)^d .
 \tag{\ref*{geo:distance}b}\label{geo:frozen-tangential-plateau}
\end{equation}
\end{enumerate}
\end{lemma}

\begin{proof}
We compare the graph and its affine approximation in the tangential
coordinates. The height and slope bounds then give the normal distance
and the cutoff plateau.

\emph{Tangential coordinates and affine approximation.}
The graph parametrization \(C_J\) in \eqref{geo:frozen-affine-data}
has volume density \(\det(I+A_J^TA_J)^{1/2}\).
Since \(p\) is an orthonormal coordinate on the plane, this is
\(|\det D_xp_x|\). Small slope gives \eqref{eq:stress-center}.
For the horizontal bound, use
\[
 |y-y_J|\le |X-C_J(x)|+|x-y_J|
 \le |p-p_x|+|n|+\tfrac12\sqrt d\,w .
\]
This proves \eqref{geo:frozen-tube-horizontal} since \(r\le w\).

Choose \(x_0\in J\cap X_j\). For a point \(\xi\) on the segment
from \(y_J\) to \(y\) in the horizontal range in question,
\[
 M_c\stopgraph (\xi)\le (M_c/M)r+CM_c \mathsf L r\operatorname{Lip}(\stopgraph )<r
\]
by \eqref{eq:stress-active-centers} and \eqref{geo:chart-slopes}.
The chart margins put the segment in \(U_1\), so the segment
is admissible at \(r\). Its second derivatives are bounded by
\(\beta_r^*(x)/r\) using \eqref{geo:center} and
\eqref{geo:frozen-comparison-window}. Taylor's formula gives
\begin{align*}
 |\ell_J(y)-c(y,r)|&\le\tfrac12|y-y_J|^2
        \sup_\xi |D_y^2c(\xi,r)|\le C_{\mathsf L}r\beta_r^*(x),\\
 |A_J-D_yc(y,r)|&\le |y-y_J|\sup_\xi|D_y^2c(\xi,r)|
        \le C_{\mathsf L}\beta_r^*(x).
\end{align*}
For a linear graph with slope \(A\), the projection is
\begin{equation}\tag{\ref*{geo:distance}c}\label{geo:graph-projector}
 \pi_{L(A)}=\binom{I_d}{A}(I_d+A^\top A)^{-1}(I_d,A^\top).
\end{equation}
This formula is Lipschitz in \(A\) on the bounded slope range,
giving the plane bound in \eqref{geo:taylor}.

\emph{Normal distances.}
The squared distance from \(X=(y,z)\) to the point on \(\Pi_J\)
above \(y+v\) is \(|v|^2+|e-A_Jv|^2\). The minimizer is
\(v=(I_d+A_J^\top A_J)^{-1}A_J^\top e\).
Substituting it gives \eqref{geo:distance}. The displacement and slope bounds in
\eqref{geo:center} give
\[
 |\ell_J(y)-\graphheight (y)|\le\epsilon_c r+
       (\epsilon_c+\operatorname{Lip}\graphheight )|y-y_J| .
\]
Consequently
\[
 \bigl||e|-\mathcal D\bigr|\le|\ell_J(y)-\graphheight (y)|,\quad
 (1+|A_J|^2)^{-1/2}|e|\le\rho_J\le |e| .
\]
If \(\mathcal D\le10r\), the first inequality bounds \(|e|\) by
\(Cr\). If \(\rho_J\le10r\), the second gives the same bound.
Therefore
\[
 |\rho_J-\mathcal D|\le|\ell_J(y)-\graphheight (y)|+C\epsilon_c^2 r
 \le s/128
\]
by \eqref{geo:frozen-tube-horizontal} and \eqref{geo:chart-slopes}.
This proves \eqref{geo:frozen-depth-comparison}.

\emph{The cutoff plateau.}
The nearly horizontal tangent frame has horizontal block
bounded by \(2\) in the maximum norm and vertical block
bounded by \(C_d\epsilon_c\). For the points in
\eqref{geo:frozen-tangential-plateau},
\[
 |z-\ell_J(x)|\le\mathcal D+|\ell_J(y)-\graphheight (y)|+
                   |A_J|\,|y-x|\le Cr+C_d\epsilon_c w .
\]
Thus
\[
 |p-p_x|_\infty\le2|y-x|_\infty+C_d\epsilon_c|z-\ell_J(x)|<w
\]
for small \(\epsilon_c\) and \(r\le w\).
\end{proof}

\begin{remark}
The distance comparison is used at adjacent scales. At finer
scales a point of the curved graph can have $\mathcal D=0$ and $\rho_J>0$.
For example, the graph of $\kappa y_1^2/2$ departs from its horizontal
tangent plane by $|\kappa|y_1^2/2$. The center-displacement terms in \eqref{geo:drift} account for this
effect in the weighted trace bound \eqref{geo:atomicbound}.
\end{remark}

The energy \(\vartheta_{\mathrm{sh},j}(x)\) uses the true shell \(\mathcal S_j(x)\)
of \eqref{eq:flux-true-shell}. The fixed-plane energy \(\widehat\vartheta_{\mathcal L}^{\zeta,J}\)
uses the weight \(W(\rho_J/q)\) in \eqref{eq:stress-energies}.
In \(U_L,U_{\mathrm{sh}}\) from \eqref{eq:flux-square-root-sums}, the
tangential energy at \(r_j\) is \(\vartheta_{\mathcal L,j}(x)\) from
\eqref{geo:frozen-tangential-energy}.

For a fixed \(x\), the integration regions for \(\vartheta_{\mathcal L,j}(x)\) and
\(\vartheta_{\mathrm{sh},j}(x)\) lie in a physical ball of radius \(C_{d,\phi}w\)
by \eqref{eq:stress-tube} and \eqref{eq:flux-true-shell}.
The energy growth bound gives
\begin{equation}\tag{\ref*{geo:distance}d}\label{geo:frozen-energy-growth}
 \vartheta_{\mathcal L,j}(x),\vartheta_{\mathrm{sh},j}(x)\le C_{d,\phi}\Lambda_*.
\end{equation}
All center integrals use horizontal Lebesgue measure.

\subsection{Trace bounds for individual pieces}
We first estimate how a piece of the measure contributes to the
trace at a fixed radius \(r\). The shifted kernel is the same one as
in \eqref{eq:audit-atom}.

Fix \(r=r_j\), \(w=\mathsf L r\) from \eqref{eq:stress-grid}, an index
\(i\) with location \(z_i\) from \eqref{eq:tangential-cutoff-atoms},
and \(\sigma\) from \eqref{eq:flux-mollification-scale}. For
\(x\in J\), let \(p_x,\rho_J\) be the center and normal distance
defined in \eqref{geo:frozen-adapted-data}, and let
\(\mathcal T_J^+\) be the tube in \eqref{eq:flux-input-densities}. For a nonnegative Radon measure
\(\nu\) on the ambient chart, set
\begin{equation}\label{geo:trace}
 T_{J,i}\nu(x)\coloneqq\int_{\mathcal T_J^+}
     \omega_{\sigma w}(p-p_x-wz_i)\,\mathrm{d}\nu(X).
\end{equation}
The condition \(X\in\mathcal T_J^+\) specifies both
\(p\in J^+\) and the closed normal disk \(|n|\le8r\).
The translated kernel has tangential support in \(J^+\) by
\eqref{eq:flux-input-neighborhood}. Reflection of the mollifier
or the atom preserves the estimates below. With \(\mu\) the
energy measure, \eqref{eq:audit-atom} reads
\[
 D_{J,i}(x)=T_{J,i}\bigl((\rho_J/r)^2\mu\bigr)(x).
\]

A set \(E\) of diameter at most \(a_E\), with
\(\tau\le a_E\le C_0w\), contributes only to centers near its
translated projection. For every nonnegative Radon measure \(\nu\),
\begin{equation}\label{geo:atom}
 \sum_J\int_{J\cap X_j}\sqrt{T_{J,i}(\indicator_E\nu)(x)}\,\mathrm{d}x
       \le C_{C_0}a_E^{d/2}\sqrt{\nu(E)}.
\end{equation}
To see this, fix \(X_0\in E\) when \(E\ne\varnothing\).
In each contributing cell, \(p_x\) lies within
\(a_E+\sigma w\le(1+1/100)a_E\) of \(p(X_0)-wz_i\).
By \eqref{eq:stress-center} the contributing labels have measure
at most \(C_da_E^d\). The same change of variables, Tonelli's theorem,
and the unit mass of the kernel give
\[
 \int_{J\cap X_j}T_{J,i}(\indicator_E\nu)\,\mathrm{d}x\le2\nu(E).
\]
Cauchy--Schwarz gives the desired bound on one cell. For each
contributing pair \(x,X\), the tube and kernel supports give
\(|y(X)-x|\le8r+(|z_i|+\sigma)w\). Thus every contributing cell
meets a ball of radius \(Cw+a_E\) about \(y(X_0)\).
Disjointness bounds the number of cells by \(C_{d,C_0}\) for
atoms in the fixed support set. In particular \eqref{geo:atom}
is uniform in \(\mathsf L,\sigma,\tau\) and in the atom location.

\subsection{Trace bounds summed over the tube}
We first control the contribution of the true depth to the trace.
The estimates that follow treat the change of plane and the region
\(\mathcal D\le10M\stopgraphtau\).

Fix an index \(i\) in \eqref{geo:trace}. For each cell \(J\) at scale
\(r_j\), let \(E_{j,J}\subset\Omega\) be measurable and let \(b\)
be a nonnegative measurable weight on that set. The trace sum is
\begin{equation}
 \sum_{j,J}\int_{J\cap X_j}\eta(x)
    \sqrt{T_{J,i}(\indicator_{E_{j,J}}b^2\mu)(x)}\,\mathrm{d}x .
 \tag{\ref*{geo:trace}a}\label{geo:trace-square-root-sum}
\end{equation}
The cells have side \(w=\mathsf L r\) by \eqref{eq:stress-grid},
the sets \(X_j\) are those of \eqref{eq:stress-active-centers},
and \(\eta\) is the cutoff of Definition~\ref{def:curved-chart-parameters}
(\ref{def:chart-side-cutoff}).

\begin{lemma}\label{lem:depth-trace}
Let \(U_{\mathrm{sh}}\) be as defined in \eqref{eq:flux-square-root-sums}
and let \(r=r_j,\ v=r_\ell\) be the radii in \eqref{eq:stress-grid}.
Consider \eqref{geo:trace-square-root-sum} with \(b=\mathcal D/r\).
Assume each \(E_{j,J}\subset\Omega\) is measurable and lies in
the union of the outer region \(\{\mathcal D>r_0\}\) and the shells
\[
 v/B<\mathcal D\le v,\quad \stopgraphtau\le v/(10M).
\]
There is \(C_B\), depending only on \(d,B\) and the fixed support
bounds, and a constant \(C_{B,\mathsf L }\) that may also depend on
\(\mathsf L ,\Lambda_*\), the chart, and \(\eta\), such that
\begin{equation}\tag{\ref*{geo:charge}a}\label{geo:depth-trace-bound}
 \sum_{j,J}\int_{J\cap X_j}\eta(x)
    \sqrt{T_{J,i}\bigl(\indicator_{E_{j,J}}
        (\mathcal D/r_j)^2\mu\bigr)(x)}\,\mathrm{d}x
 \le C_B U_{\mathrm{sh}}+C_{B,\mathsf L }.
\end{equation}
Both constants are uniform in the atom location and in
\(\gamma,\sigma,\tau\).
\end{lemma}

\begin{proof}
We separate the outer region from the true-depth shells. On each
shell we estimate one horizontal piece and then sum over all pieces
and radii.

\emph{Step 1. The outer region.}
The nonnegative kernel allows us to bound the contributions
using the full outer region and the full shell pieces.
On the support of the trace kernel, \(\rho_J\le8r\) and
\(|p-p_x|\le Cw\). Equations \eqref{geo:frozen-tube-horizontal}
and \eqref{geo:frozen-depth-comparison} give \(\mathcal D\le9r\).
Thus \(\mathcal D>r_0\) can contribute only for \(r\ge r_0/9\),
which gives \(j\le\log_B9\) on the grid \eqref{eq:stress-grid}.
Write \(E_{\mathrm{out}}=\{X\in\Omega:y\in B_4^d,\
\mathcal D(X)>r_0\}\). For each cell, Tonelli and
\eqref{eq:stress-center} give
\[
 \int_{J\cap X_j}T_{J,i}\bigl(\indicator_{E_{\mathrm{out}}}
      (\mathcal D/r)^2\mu\bigr)(x)\,\mathrm{d}x
 \le C\mu(\mathcal T_J^+)\le C\Lambda_*w^d .
\]
The first inequality uses \(\mathcal D/r\le9\) on the kernel support.
The second uses the energy growth bound on the ball of radius
\(Cw\) containing the tube. Since \(0\le\eta\le1\),
Cauchy--Schwarz gives
\[
 \int_{J\cap X_j}\eta(x)
      \sqrt{T_{J,i}\bigl(\indicator_{E_{\mathrm{out}}}
                 (\mathcal D/r)^2\mu\bigr)(x)}\,\mathrm{d}x
 \le C\sqrt{\Lambda_*}\,w^d .
\]
The cells lie in a fixed enlargement of the chart. Summing their
volumes and then the radii gives the additive bound \(C_{B,\mathsf L }\).

\emph{Step 2. One shell piece.}
At \(v=r_\ell\), use disjoint cubes \(I\) of side \(c_d\mathsf L v\), with
\(0<c_d<1/8\) fixed dimensionally. Let
\begin{equation}\tag{\ref*{geo:charge}d}\label{geo:depth-shell-piece}
 E_{\ell,I}\coloneqq\{X=(y,z)\in\Omega:y\in I\cap B_4^d,\ 
 v/B<\mathcal D(X)\le v,\ \stopgraphtau(y)\le v/(10M)\}.
\end{equation}

Figure~\ref{fig:depth-trace-summation} shows the shell grid
and the grid of trace centers.

\begin{figure}[htbp]
\centering
\iflatexml
\includegraphics[width=\linewidth]{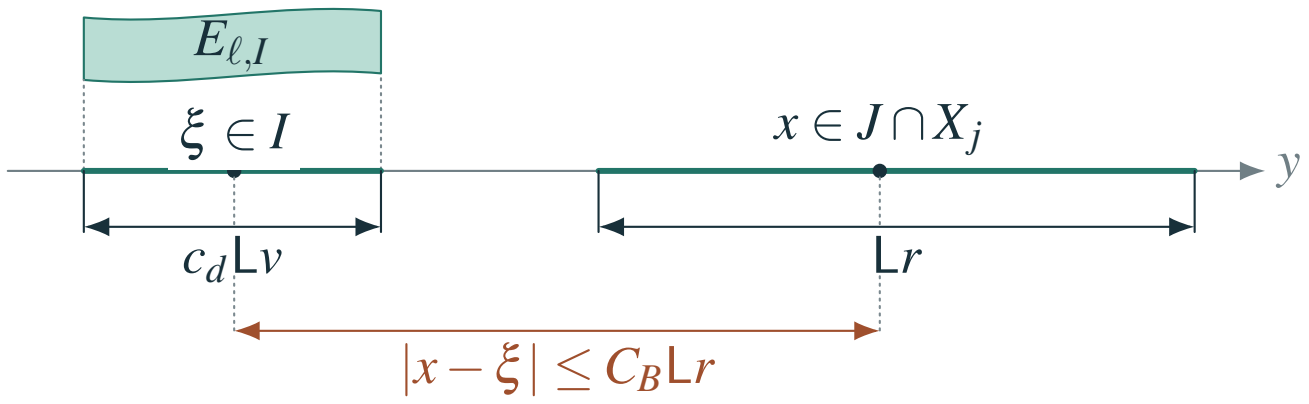}%
\else
\begin{tikzpicture}[annular figure,x=1.17cm,y=.86cm,font=\small,line cap=round,line join=round]
 \path[fill=winInner,draw=winTeal] (.52,2.36)
  .. controls (1.09,2.29) and (1.62,2.48) .. (2.20,2.41)
  -- (2.20,2.89)
  .. controls (1.62,2.96) and (1.09,2.77) .. (.52,2.84) -- cycle;
 \node at (1.36,2.62) {\(E_{\ell,I}\)};
 \draw[winInk!58,densely dotted] (.52,1.67) -- (.52,2.36)
  (2.20,1.67) -- (2.20,2.41);
 \draw[->,winInk!62] (.09,1.66) -- (7.20,1.66)
  node[right,inner sep=2pt] {\(y\)};
 \draw[winTeal,line width=1.12pt] (.52,1.66) -- (2.20,1.66);
 \draw[winTeal,line width=1.12pt] (3.43,1.66) -- (6.80,1.66);
 \fill (1.37,1.66) circle (1.35pt)
   node[above,fill=white,inner sep=1.8pt] {\(\xi\in I\)};
 \fill (5.02,1.66) circle (1.35pt)
   node[above,inner sep=2.8pt] {\(x\in J\cap X_j\)};

 \draw[thin] (.52,1.66) -- (.52,1.19) (2.20,1.66) -- (2.20,1.19)
  (3.43,1.66) -- (3.43,1.19) (6.80,1.66) -- (6.80,1.19);
 \draw[<->,thin] (.52,1.23) -- (2.20,1.23)
  node[midway,below,inner sep=1.5pt] {\(c_d\mathsf L v\)};
 \draw[<->,thin] (3.43,1.23) -- (6.80,1.23)
  node[midway,below,inner sep=1.5pt] {\(\mathsf L r\)};
 \draw[winInk!57,densely dotted] (1.37,1.61) -- (1.37,1.23)
  (1.37,.85) -- (1.37,.42) (5.02,1.61) -- (5.02,1.23)
  (5.02,.85) -- (5.02,.42);
 \draw[<->,winRust] (1.37,.43) -- (5.02,.43)
  node[midway,below,inner sep=2pt] {\(|x-\xi|\le C_B\mathsf L r\)};
\end{tikzpicture}
\fi
\caption{The two grids in Lemma~\ref{lem:depth-trace}.
The shell piece \(E_{\ell,I}\) lies over a cube \(I\) at scale
\(v=r_\ell\). The trace at \(x\in J\cap X_j\) uses a cell \(J\) at
scale \(r=r_j\). The displayed distance bound holds when the trace
kernel at \(x\) meets the piece.}
\label{fig:depth-trace-summation}
\end{figure}
If this set is nonempty, then \(v\ge10M\tau\), and for every
\(\xi\in I\) the slope bound \eqref{geo:chart-slopes} gives
\[
 M\stopgraphtau(\xi)\le v/10+M\operatorname{Lip}(\stopgraph )\sqrt d\,c_d\mathsf L v<v .
\]
The chart margins put the contributing \(I\) in \(U_0\).
Thus \(I\subset X_\ell\) by \eqref{eq:stress-active-centers}.
For each \(\xi\in I\), the entire piece lies in the shell
\eqref{eq:flux-true-shell} at \((\xi,v)\). In particular
\(\vartheta_{\mathrm{sh},\ell}(\xi)\ge (\mathsf L v)^{-d}\mu(E_{\ell,I})\). Taking square roots and
integrating over \(I\) gives
\begin{equation}\label{geo:charge}
 (\mathsf L v)^{d/2}\sqrt{\mu(E_{\ell,I})}\le C_d\int_I\sqrt{\vartheta_{\mathrm{sh},\ell}(\xi)}\,\mathrm{d}\xi .
\end{equation}

The piece has diameter \(\le C_d\mathsf L v\) by the Lipschitz bound on
\(\graphheight \). If it contributes at radius \(r\), the bounds
\(v/B<\mathcal D\le9r\) imply \(v\le9Br\).
Apply \eqref{geo:atom} with \(a_E=C_d\mathsf L v\le C_Bw\) and use
\(\mathcal D/r\le v/r\) on the piece. Together with
\eqref{geo:charge}, this gives
\[
 \sum_J\int_{J\cap X_j}
   \sqrt{T_{J,i}\bigl(\indicator_{E_{\ell,I}}(\mathcal D/r)^2\mu\bigr)(x)}
            \,\mathrm{d}x
 \le C_B\frac vr\int_I\sqrt{\vartheta_{\mathrm{sh},\ell}(\xi)}\,\mathrm{d}\xi .
\]

For every contributing center \(x\) at this scale and every
\(\xi\in I\), the support bound for the kernel gives
\(|x-\xi|\le C_B \mathsf L r\), as the two labels are within \(C\mathsf L r\)
and \(C_d\mathsf L v\), respectively, of the same point in \(E_{\ell,I}\).
Hence \(\eta(x)\le\inf_I\eta+C_B \mathsf L r\operatorname{Lip}(\eta)\).
The weighted contribution to \eqref{geo:trace-square-root-sum}
then satisfies
\[
 \sum_J\int_{J\cap X_j}\eta(x)
     \sqrt{T_{J,i}\bigl(\indicator_{E_{\ell,I}}(\mathcal D/r)^2\mu\bigr)(x)}
          \,\mathrm{d}x
 \le C_B\frac vr\int_I
       \bigl(\eta(\xi)+\mathsf L r\operatorname{Lip}(\eta)\bigr)\sqrt{\vartheta_{\mathrm{sh},\ell}(\xi)}
        \,\mathrm{d}\xi .
\]
Subadditivity of the square root permits summing these bounds
over the shell pieces.

\emph{Step 3. Summation over the scales.}
The factors \(v/r\) are geometric on the grid \eqref{eq:stress-grid}
and occur only when \(v\le9Br\). For fixed \(v\) and for fixed
\(r\), respectively,
\begin{equation}\tag{\ref*{geo:charge}b}\label{geo:depth-scale-weights}
 \sum_{r:\,v\le9Br}\frac vr\le\frac{9B}{1-B^{-1}},
 \quad
 \sum_{v:\,v\le9Br}\frac vr\le\frac{9B}{1-B^{-1}}.
\end{equation}
Sum the term with \(\eta(\xi)\) in \(r\) at fixed \(v,I\).
The cubes \(I\subset X_\ell\) are disjoint, so the first estimate
in \eqref{geo:depth-scale-weights} yields \(C_BU_{\mathrm{sh}}\).

For the error, sum first in \(v\) at fixed \(r\). The contributing
cubes lie in \(X_\ell\cap U_0\). Equation \eqref{eq:flux-true-shell}
and the energy growth bound give
\begin{equation}\tag{\ref*{geo:charge}c}\label{geo:depth-unweighted}
 \int_{X_\ell\cap U_0}\sqrt{\vartheta_{\mathrm{sh},\ell}(\xi)}\,\mathrm{d}\xi
 \le C_{d,\phi}\sqrt{\Lambda_*}
\end{equation}
uniformly in \(\ell\).
The second estimate in \eqref{geo:depth-scale-weights} therefore
bounds the errors by \(C_{B,\mathsf L }\sum_j r_j\), which is finite.
Together with the outer region this proves
\eqref{geo:depth-trace-bound}.
\end{proof}

\begin{remark*}
The same shell piece can contribute at several radii. The relative
depth \(v/r\) decreases by a factor \(B^{-1}\) at each larger
radius in the grid. This decay gives the \(U_{\mathrm{sh}}\) term in
\eqref{geo:depth-trace-bound}. The change in the side cutoff carries
the additional factor \(\mathsf L r\), which is summed over \(r\).
\end{remark*}

To estimate the actual normal distance, compare the graph first
with its center at the stopping scale and then with its tangent
plane at radius \(r\).
Fix \(x\in J\cap X_j\), with \(X_j\) from \eqref{eq:stress-active-centers}
and \(r=r_j\) from \eqref{eq:stress-grid}. For \(X=(y,z)\) where the
kernel in \eqref{geo:trace} is nonzero, let \(a(y)\) be the smallest
dyadic radius relative to \(r_0\) with \(a(y)\ge M_c\stopgraphtau(y)\).
Here \(M_c\) is from Definition~\ref{def:moment-window} and \(\stopgraphtau\)
is from \eqref{eq:stress-active-centers}.

For each dyadic \(v\), let \(\widetilde\beta_v(y)\) be the
supremum of \(\beta(y,r')\) in \eqref{jet:beta} over admissible
comparison radii \(r'\in[v/2,2v]\). Set it to zero when no such
radius is admissible.
Let \(\beta_r^*(x)\) be the supremum with the enlargement
in \eqref{geo:frozen-comparison-window}. Then
\begin{equation}
 \frac{\rho_J}{r}\le \frac{\mathcal D}{r}
  + C\frac{M_c \stopgraphtau(y)}r + C_{\mathsf L}\beta_r^*(x)
  + C\sum_{a(y)\le v\le r}\frac{v}{r}\,
         \widetilde\beta_v(y),                              \label{geo:drift}
\end{equation}
where the sum is dyadic. In \eqref{geo:drift}, \(C\) is numerical,
and \(C_{\mathsf L}\) has the dependencies stated in \eqref{geo:taylor}.
Indeed, activity, \eqref{geo:frozen-tube-horizontal}, and
\eqref{geo:chart-slopes} give
\[
 \stopgraphtau(y)\le2r/M,\quad M_c\stopgraphtau(y)\le a(y)\le2M_c\stopgraphtau(y)\le r .
\]
In particular, the windows at \(y\) from \(a(y)\) to \(r\) are
admissible because \(\stopgraphtau(y)>\stopgraph (y)\). By \eqref{geo:distance},
\[
 \rho_J\le |z-\ell_J(y)|
 \le \mathcal D(X)+|\graphheight (y)-c(y,a(y))|
       +|c(y,a(y))-c(y,r)|+|c(y,r)-\ell_J(y)|.
\]
The center bound \eqref{geo:center} gives
\(|\graphheight (y)-c(y,a(y))|\le C M_c \stopgraphtau(y)\).
The affine approximation \eqref{geo:taylor} gives
\(|c(y,r)-\ell_J(y)|\le C_{\mathsf L}r\beta_r^*(x)\).

For the displacement in scale, \eqref{geo:center} gives
\[
 |c(y,a(y))-c(y,r)|\le \int_{a(y)}^r\beta(y,r')\,\mathrm{d}r'
 \le \sum_{a(y)\le v<r}v\widetilde\beta_v(y),
\]
using the intervals \([v,2v]\) between \(a(y)\) and \(r\).
Divide the resulting distance bound by \(r\) to obtain \eqref{geo:drift}.

We can now replace the vertical depth by distance to the fixed plane.
The comparison costs the motion of the centers and the contribution
from points below the stopping scale.
\begin{lemma}\label{lem:weighted-trace}
Assume the chart conditions of Definition~\ref{def:curved-chart-parameters}.
For each atom \(i\), the trace in \eqref{geo:trace} satisfies
\begin{equation}
 \sum_{j,J}\int_{J\cap X_j}\eta(x)
  \sqrt{T_{J,i}\big((\rho_J/r)^2\mu\big)(x)}\,\mathrm{d}x
       \le C_B U_{\mathrm{sh}}+C_{B,\mathsf L }.                                \label{geo:atomicbound}
\end{equation}
Here \(C_B\) depends only on \(d,B\) and the fixed support bounds.
The additive constant may also depend on \(\mathsf L,\Lambda_*\),
the chart and stopping data, \eqref{geo:budget}, and \(\eta\).
Both bounds are uniform in the atom location and in \(\sigma,\tau\),
with support bounds uniform in \(\gamma\).
\end{lemma}

\begin{proof}
The center motion in \eqref{geo:drift} contributes a curvature term
and a sum of scale increments. We first estimate these two terms.
Since \(\sup\beta\le1\) and the dyadic radii below \(\mathcal D(X)\) sum to at most \(2\mathcal D(X)\), the part of the sum in
\eqref{geo:drift} with \(v<\mathcal D(X)\) satisfies
\begin{equation}\tag{\ref*{geo:drift}a}\label{geo:trace-small-increments}
 \sum_{\substack{a(y)\le v\le r\\v<\mathcal D(X)}}\frac{v}{r}
       \widetilde\beta_v(y)\le2\mathcal D(X)/r .
\end{equation}
For the remaining increments, set
\[
 b_{\ge,j}(X)\coloneqq\sum_{\substack{M_c \stopgraphtau(y)\le v\le r_j\\
 v\ge\mathcal D(X)}}\frac{v}{r_j}\widetilde\beta_v(y),
 \quad X=(y,z)\in\mathcal T_J^+ .
\]
The sum is dyadic, so \(v\ge M_c \stopgraphtau(y)\) agrees with
\(v\ge a(y)\) on the kernel support in \eqref{geo:trace}.

\emph{Curvature term.}
Fix a dyadic cube \(I\) of side \(r\) in \eqref{geo:budget}.
It meets \(\le C_d\) cells of side \(w\ge r\) by \eqref{eq:stress-grid}.
For \(x\in I\cap J\cap X_j\), the points in the support of
\eqref{geo:trace} lie in a common ball \(\mathcal B_I\) of radius
\(C_{\mathsf L}r\) about the center submanifold over \(I\). This follows from the
horizontal bound \eqref{geo:frozen-tube-horizontal}, the depth
comparison \eqref{geo:frozen-depth-comparison}, and the Lipschitz
bound on \(\graphheight \) in \eqref{jet:annular-data}.

Fubini with the Jacobian bound \eqref{eq:stress-center} gives
\[
 \int_{I\cap J\cap X_j}T_{J,i}\mu(x)\,\mathrm{d}x\le 2\mu(\mathcal B_I).
\]
Use \(0\le\eta\le1\) and \(\beta_r^*(x)\le \beta_{r,I}^{[2A]}\) by
\eqref{geo:frozen-comparison-window} and \eqref{geo:beta-neighborhood}.
Cauchy--Schwarz gives
\[
 \sum_J\int_{I\cap J\cap X_j}\eta(x)C_{\mathsf L}\beta_r^*(x)
       \sqrt{T_{J,i}\mu(x)}\,\mathrm{d}x
 \le C_{\mathsf L} \beta_{r,I}^{[2A]}|I|^{1/2}\mu(\mathcal B_I)^{1/2}
 \le C_{\mathsf L}\sqrt{\Lambda_*}\, \beta_{r,I}^{[2A]}|I|.
\]
Sum over \(I,r\) by \eqref{geo:budget}.

\emph{Displacements in scale.}
For \(v\ge\mathcal D\), use the cubes \(I\) of side \(v\) in
\eqref{geo:budget} and the pieces
\[
 E_{v,I}\coloneqq\{X=(y,z)\in\Omega:y\in I\cap B_4^d,\
                 \mathcal D(X)\le v,\ M_c\stopgraphtau(y)\le v\}.
\]
The condition \(M_c\stopgraphtau(y)\le v\) is equivalent to \(a(y)\le v\)
for the dyadic \(v\) under consideration. On \(E_{v,I}\), the
supremum defining \(\widetilde\beta_v(y)\) is \(\le \beta_{v,I}^{[2A]}\)
by \eqref{geo:beta-neighborhood}.

The Lipschitz bound on \(\graphheight \) and \(\mathcal D\le v\) give
\(\operatorname{diam}E_{v,I}\le C_dv\), so the energy growth bound
gives \(\mu(E_{v,I})\le C_d\Lambda_*v^d\).
A nonempty piece has \(v\ge\tau\). Since \(v\le r\le w\), the
diameter bound allows the use of \eqref{geo:atom} with \(a_E=C_dv\).
Thus, at radius \(r\),
\[
 \sum_J\int_{J\cap X_j}\eta(x)
   \sqrt{T_{J,i}\left(\indicator_{E_{v,I}}
           (v/r)^2\widetilde\beta_v^2\mu\right)(x)}\,\mathrm{d}x
 \le C\sqrt{\Lambda_*}\,\frac vr\, \beta_{v,I}^{[2A]}|I|.
\]
Apply the triangle inequality in the square-root trace to sum
over \(v,I\). For each \(v\) the scale grid \eqref{eq:stress-grid}
gives \(\sum_{r\ge v}v/r\le(1-1/B)^{-1}\). Then \eqref{geo:budget}
bounds the sum over \(v,I\).
\emph{The stopped core.} Put
\(E_{\mathrm{core}}=\{(y,z)\in\Omega:y\in B_4^d,\
\mathcal D\le10M\stopgraphtau(y)\}\). Its contribution satisfies
\begin{equation}\tag{\ref*{geo:drift}b}\label{geo:core-trace-bound}
 \sum_{j,J}\int_{J\cap X_j}\eta(x)
 \sqrt{T_{J,i}\left(\indicator_{E_{\mathrm{core}}}
       \bigl((\mathcal D+M_c\stopgraphtau)/r_j\bigr)^2\mu\right)(x)}\,\mathrm{d}x
 \le C_{B,\mathsf L }.
\end{equation}
This estimate is uniform in the atom location and in \(\sigma,\tau\). The
additive bound may depend on the fixed chart, atom support,
\(d,B,\mathsf L,M,\Lambda_*\).
Cover the horizontal projection of the contributing part of
\(\{\mathcal D\le10M\stopgraphtau\}\) by fivefold dilates of disjoint balls
\(B_{h_k}^d(y_k)\) with radii \(h_k=\stopgraphtau(y_k)\).
For points on this projection, the horizontal bound
\eqref{geo:frozen-tube-horizontal}, the activity condition
\eqref{eq:stress-active-centers}, and \eqref{geo:chart-slopes}
give \(M\stopgraphtau(y)\le2r\le2r_0\). The disjoint balls therefore
lie in a fixed bounded enlargement. Summing their disjoint volumes
gives \(\sum_k h_k^d\le C\). For \(y\in B_{5h_k}^d(y_k)\cap B_4^d\),
\eqref{geo:chart-slopes} gives
\[
 |\stopgraphtau(y)-h_k|\le5h_k\operatorname{Lip}(\stopgraph )\le h_k/2,
 \quad \tfrac12h_k\le \stopgraphtau(y)\le\tfrac32h_k.
\]
Let
\[
 E_k\coloneqq\{X=(y,z)\in\Omega:y\in B_{5h_k}^d(y_k)\cap B_4^d,\
                           \mathcal D(X)\le10M\stopgraphtau(y)\}.
\]
The Lipschitz bound on \(\graphheight \) and the height bound on \(E_k\) give
\(\operatorname{diam}E_k\le C_Mh_k\) and
\(\mu(E_k)\le C_M\Lambda_*h_k^d\).

At each contributing radius, \(Mh_k/2\le M\stopgraphtau(y)\le2r\),
so \(r\ge Mh_k/4\). On \(E_k\), the weight satisfies
\((\mathcal D+M_c\stopgraphtau)/r\le C_Mh_k/r\), since \(M_c\le M\).
Use \eqref{geo:atom} with \(a_E=C_Mh_k\). Its hypotheses hold because
\(\tau\le h_k\) and \(C_Mh_k\le C'_M r\le C'_M w\).
At radius \(r\), let \(b_r=(\mathcal D+M_c\stopgraphtau)/r\).
The estimate is
\begin{align*}
 \sum_J\int_{J\cap X_j}\eta(x)
    \sqrt{T_{J,i}(\indicator_{E_k}b_r^2\mu)(x)}\,\mathrm{d}x
 &\le C_M\frac{h_k}{r}h_k^{d/2}\sqrt{\mu(E_k)}\le C_M\sqrt{\Lambda_*}\,h_k^d\frac{h_k}{r}.
\end{align*}
For each \(k\), \(\sum_{r\ge Mh_k/4}h_k/r\le 4/[M(1-1/B)]\)
on the grid \eqref{eq:stress-grid}. Subadditivity of the square
root permits summing the covering pieces, and \(\sum_k h_k^d\le C\)
then gives the result.

\emph{Combining the weights.}
On the set \(\mathcal D>10M\stopgraphtau\), we have
\(M_c\stopgraphtau/r\le(M_c/(10M))\mathcal D/r\le\mathcal D/r\).
Use \eqref{geo:drift} and \eqref{geo:trace-small-increments}. This gives
\begin{align*}
 \frac{\rho_J}{r}
 &\le C\indicator_{\{\mathcal D>10M\stopgraphtau\}}\frac{\mathcal D}{r}
   +C\indicator_{\{\mathcal D\le10M\stopgraphtau\}}\frac{\mathcal D+M_c\stopgraphtau}{r}+C_{\mathsf L}\beta_r^*(x)
   +C\sum_{\substack{a(y)\le v\le r\\\mathcal D\le v}}
                      \frac vr\,\widetilde\beta_v(y).
\end{align*}
Apply the \(L^2\) triangle inequality with measure
\(\omega_{\sigma w}(p-p_x-wz_i)\,\mathrm{d}\mu(X)\) on \(\mathcal T_J^+\)
in \eqref{geo:trace}.

For the first weight, a point with \(\mathcal D\le r_0\) in the true
shell of upper radius \(v\) satisfies \(\stopgraphtau\le v/(10M)\).
Apply \eqref{geo:depth-trace-bound} to those shells and to
\(\mathcal D>r_0\), and \eqref{geo:core-trace-bound} to the second
weight. The curvature and increment bounds above control
\(C_{\mathsf L}\beta_r^*\) and \(b_{\ge,j}\), respectively. This proves
\eqref{geo:atomicbound}, and \(D_{J,i}=T_{J,i}((\rho_J/r)^2\mu)\)
gives \eqref{eq:audit-transfer-atoms}.
\end{proof}

\subsection{Densities in the signed convolution estimates}

The densities \(p_J,b_J\) are defined on the tangential projection
of the enlarged tube \(\mathcal T_J^+\) in \eqref{eq:flux-input-densities}.
The density \(p_J\) integrates the
tangential derivative over the disk \(|n|\le8r\). The density \(b_J\)
integrates the full energy over \(s/16\le|n|\le8r\).

By \eqref{eq:flux-signed-kernel-bounds}, \(b_J\) controls the
normal-cutoff term of the integrated flux. By \eqref{eq:flux-tensor-input},
\(p_J\) controls the tangential tensor term. Both densities also enter
\eqref{eq:audit-time} for the cutoff difference. The shifted trace
\(D_{J,i}\) in \eqref{eq:audit-atom} controls the trace term by
\eqref{eq:flux-trace-bound}, and its sum is bounded in
\eqref{geo:atomicbound}.

The tangential density is measured on a disk and can be compared
with the parent tangential cutoff. The normal transition density is
measured on a shell and can be compared with the true depth.

\begin{lemma}\label{lem:convolution-inputs}
Under Definition~\ref{def:curved-chart-parameters}, the sums of
\eqref{eq:flux-convolution-sums} satisfy
\begin{equation}\label{geo:signedinputs}
 Q(p)\le C_BU_L+C_{B,\mathsf L},\qquad
 Q(b)\le C_BU_{\mathrm{sh}}+C_{B,\mathsf L}.
\end{equation}
Here \(C_B\) depends only on \(d,B\) and the fixed cutoff and support
bounds. The additive constants also use the chart, \(\mathsf L,\Lambda_*,\eta\),
with \eqref{geo:budget} for the first and \(M\) for the second.
Both estimates are uniform in \(\sigma,\tau\).
\end{lemma}

\begin{proof}
\emph{The tangential density.}
We bound the top scale directly. On the other scales we compare the
tangential density with the parent energy and sum the plane and
cutoff errors.

\emph{Top scale and parent window.}
The neighborhood \(J^+\) in \eqref{eq:flux-input-neighborhood} and
the bounded slope of the affine parametrization give
\(|p-p_x|\le Cw\) for \(p\in J^+\), \(x\in J\).
The normal disk in \eqref{eq:flux-input-densities} has radius
\(8r\le8w\). Thus the tube \(\mathcal T_J^+\) lies in a ball of
radius \(Cw\), within the fixed chart enlargement, and
\[
 \int_{J^+}p_J(p)\,\mathrm{d}p\le\mu(\mathcal T_J^+)
 \le C\Lambda_*w^d .
\]
At \(j=0\) the sum is \(\le C_{B,\mathsf L }\) because
\(|J|=w^d\) and the participating cells lie in a fixed
horizontal enlargement.

For \(j\ge1\), take \(x'\in J\). For \(X=(y,z)\in\mathcal T_J^+\),
use \eqref{geo:frozen-tube-horizontal} and
\(|x'-y_J|\le\sqrt d\,w/2\) for the horizontal extent. By the
choice of \(C_\phi\) in item~(\ref{def:chart-scale-stopping})
of Definition~\ref{def:curved-chart-parameters} and the depth
comparison \eqref{geo:frozen-depth-comparison} at radius \(r\),
\[
 |y-x'|\le C_\phi \mathsf L r,\quad \mathcal D(X)\le8r+s/128 .
\]
At radius \(Br\), \eqref{geo:frozen-depth-comparison} bounds the
distance to the parent plane by \(9r<Br/16\), so the parent normal
cutoff equals one. The horizontal bound above and the choice
\(C_\phi/B<1/8\) give \(|y-x'|_\infty<(\mathsf L Br)/8\).
Also \(\mathcal D<Br\), so \eqref{geo:frozen-tangential-plateau}
puts \(\mathcal T_J^+\) in the parent tangential plateau.

Take any center of \(J\cap X_j\) in the activity test
\eqref{eq:stress-active-centers}. The slope bound
\eqref{geo:chart-slopes} gives
\[
 M\stopgraphtau(x')\le r+CM\mathsf L r\operatorname{Lip}(\stopgraph )<Br\quad(x'\in J),
\]
so \(J\subset X_{j-1}\).

\emph{Plane comparison and summation.}
Let \(L'\) be the parent direction at \(x'\). Join the parent grid
center to the child grid center at radius \(Br\), then decrease
the radius to \(r\) at the child grid center.
Equation \eqref{geo:active-path} at parent radius \(Br\) keeps this
path admissible. Integrate the slope bounds in \eqref{geo:center}
along the path and apply the projector formula
\eqref{geo:graph-projector}. This gives
\[
 \|\pi_{\mathcal L_J}-\pi_{L'}\|\le C_{B,\mathsf L } \beta_{Br,I(x')}^{[2A]},
\]
where \(I(x')\) is the dyadic cube of side \(Br\) containing \(x'\).
The comparison enlargement in
Definition~\ref{def:curved-chart-parameters}
(\ref{def:chart-comparison-windows}) contains the path. The condition
\(A\ge2A_0\) there gives the bound \(\beta_{Br,I(x')}^{[2A]}\) in
\eqref{geo:beta-neighborhood}.

Split the tangential derivative using \(L'\) and the projection
error, then integrate over \(\mathcal T_J^+\).
By the plateau inclusion, \(\vartheta_{\mathcal L,j-1}(x')\) from
\eqref{geo:frozen-tangential-energy} contains the parent tangential
energy on that tube with weight \(\ge(\mathsf L Br)^{-d}\).
The tube mass bound then gives
\[
 |J|^{-1}\int_{J^+}p_J(p)\,\mathrm{d}p
 \le C B^d \vartheta_{\mathcal L,j-1}(x')+C_{B,\mathsf L }\Lambda_*(\beta_{Br,I(x')}^{[2A]})^2
 \quad(x'\in J).
\]
Take square roots and integrate over \(J\). For \(x'\in J\),
\[
 \sup_{J\cap X_j}\eta\le \eta(x')+\operatorname{Lip}(\eta)\operatorname{diam}J.
\]
Thus the term with \(\vartheta_{\mathcal L,j-1}\), weighted by \(\eta(x')\) and summed
over \(j\ge1\), is \(\le C B^{d/2}U_L\). The additional weight is
\(\le C \mathsf L r\operatorname{Lip}(\eta)\). By the pointwise bound
\eqref{geo:frozen-energy-growth} for \(\vartheta_{\mathcal L,j-1}\) and the horizontal
margin in item~(\ref{def:chart-horizontal-margin}) of
Definition~\ref{def:curved-chart-parameters},
\[
 \int_{X_{j-1}\cap U_0}\sqrt{\vartheta_{\mathcal L,j-1}(x')}\,\mathrm{d}x'
 \le C\sqrt{\Lambda_*}.
\]
The errors from the cutoff therefore sum to \(C_{B,\mathsf L }\)
by \(\sum_j r_j<\infty\). Finally, \eqref{geo:budget} bounds
the projection errors by the inequality:
\[
C_{B,\mathsf L }\sqrt{\Lambda_*}\sum_{j\ge1,I}|I|\beta_{Br,I}^{[2A]}
\le C_{B,\mathsf L }.
\]

\emph{The normal transition density.}
We first isolate the part with \(\mathcal D>r_0\). For each
remaining true shell of radius \(v\), we use two cases:
\(\stopgraphtau\le v/(10M)\) and \(\stopgraphtau>v/(10M)\).

Write \(\mathcal B_J=\{X\in\mathcal T_J^+:s/16\le\rho_J(X)\le8r\}\),
so \(\int_{J^+}b_J(p)\,\mathrm{d}p=\mu(\mathcal B_J)\) by
\eqref{eq:flux-input-densities}. The depth comparison
\eqref{geo:frozen-depth-comparison} gives
\(7s/128\le\mathcal D<9r\) on \(\mathcal B_J\).
In particular, \(\mathcal D>r_0\) can contribute only at \(r=r_0\),
since \(B>9\). At that scale,
\(\mu(\mathcal B_J)\le\mu(\mathcal T_J^+)\le C\Lambda_* w^d\).
The cells lie in the fixed horizontal enlargement and have volume
\(w^d\), so their sum is \(\le C_{B,\mathsf L }\).

For \(\mathcal D\le r_0\), split \(\mathcal B_J\) into the true
shells \(v/B<\mathcal D\le v\), \(v=r_\ell\). A contributing pair
of scales satisfies
\[
 \frac{7}{128B}\le\frac vr\le 9B .
\]
The scale grid \eqref{eq:stress-grid} therefore gives \(\le C_B\)
such \(v\) at fixed \(r\), and \(\le C_B\) such \(r\) at fixed \(v\).

\emph{Case I. \(\stopgraphtau\le v/(10M)\).}
For each horizontal cube \(I\) of side \(c_d\mathsf L v\), use the shell
piece \(E_{\ell,I}\) of \eqref{geo:depth-shell-piece}. For a fixed pair
\(r,v\), subadditivity of the square root and \eqref{geo:charge} give
\[
 w^{d/2}\sqrt{\sum_{I:\,\mathcal B_J\cap E_{\ell,I}\ne\varnothing}\mu(E_{\ell,I})}
 \le C_B\sum_{I:\,\mathcal B_J\cap E_{\ell,I}\ne\varnothing}
                  \int_I\sqrt{\vartheta_{\mathrm{sh},\ell}(\xi)}\,\mathrm{d}\xi ,
\]
using \(w^{d/2}\le C_B(\mathsf L v)^{d/2}\). For fixed \(r,v,I\), the
horizontal bound \eqref{geo:frozen-tube-horizontal} places the
cells \(J\) meeting \(E_{\ell,I}\) within \(C_Bw\) of \(I\).
There are \(\le C_B\) such cells of side \(w\).
Every \(x\in J\cap X_j\) and \(\xi\in I\) in this comparison satisfy
\(|x-\xi|\le C_B \mathsf L r\). Hence
\[
 \sup_{J\cap X_j}\eta\le \eta(\xi)+C_B \mathsf L r\operatorname{Lip}(\eta)
 \quad(\xi\in I).
\]
After summing in \(r\) at fixed \(v\), the terms weighted by
\(\eta(\xi)\) give \(\le C_B U_{\mathrm{sh}}\). For the weight difference,
sum first in \(v\) at fixed \(r\). The error is bounded by
\[
 C_B \mathsf L \operatorname{Lip}(\eta)\sum_j r_j
 \sum_{\ell:\, 7/(128B)\le r_\ell/r_j\le9B}
     \int_{X_\ell\cap U_0}\sqrt{\vartheta_{\mathrm{sh},\ell}(\xi)}\,\mathrm{d}\xi
 \le C_{B,\mathsf L }
\]
by \eqref{geo:depth-unweighted} and \(\sum_j r_j<\infty\).

\emph{Case II. \(\stopgraphtau>v/(10M)\).}
At a contributing point, \(\stopgraphtau(y)>v/(10M)\ge7r/(1280BM)\).
The activity condition \eqref{eq:stress-active-centers} and
the horizontal bound \eqref{geo:frozen-tube-horizontal} give
\(M\stopgraphtau(y)\le2r\) by \eqref{geo:chart-slopes}. That slope
bound also gives, for every \(x'\in J\),
\[
 M|\stopgraphtau(x')-\stopgraphtau(y)|\le\frac{7r}{2560B},
 \quad \frac{7}{2560B}\le\frac{M\stopgraphtau(x')}{r}\le3 .
\]

Let \(E_J^{\mathrm{stop}}\) be the union of the portions of
\(\mathcal B_J\) satisfying \(\stopgraphtau>v/(10M)\) in their
respective shells \(v/B<\mathcal D\le v\). On each contributing cell,
\[
 \bigl(\sup_{J\cap X_j}\eta\bigr)|J|^{1/2}
      \sqrt{\mu(E_J^{\mathrm{stop}})}
 \le C\sqrt{\Lambda_*}\,|J|.
\]
For each base point only \(\le C_B\) radii can satisfy
\(\stopgraphtau(x')\sim_B r/M\), and at fixed \(r\) the cells are disjoint.
The cells lie in the fixed horizontal enlargement, so their total
contribution in this band is \(\le C_{B,\mathsf L }\).
Together the three bounds give \eqref{geo:signedinputs}.
\end{proof}

\subsection{Tangential decay across successive scales}
We first evolve the normal cutoff on the parent plane at fixed
tangential width. We then bound the child energy by averaging the
child windows inside the region where the parent cutoff is positive.

On the parent cell \(J\) the tangential energy is
\(\vartheta_{\mathcal L}^{\phi,J}(x,q)\) for \(s\le q\le r\),
with \(x\in X_j\) and the plane and cutoff fixed as in
\eqref{geo:frozen-tangential-energy}.
The endpoint \(q_*\) and the exponential weight in
\eqref{eq:flux-time-weights} are
\begin{equation}
 q_*\coloneqq512s,\quad t_*\coloneqq-\log q_*,\quad
 a_*(t)\coloneqq e^{-2(t_*-t)}.
 \tag{\ref*{geo:damping}a}\label{geo:radial-transfer-weight}
\end{equation}
The angular energy \(\widehat\vartheta_\alpha^{\phi,J}\) in \eqref{eq:stress-energies} gives
\begin{equation}
 \widehat\vartheta_{\alpha,j}(x)\coloneqq\int_s^r \widehat\vartheta_\alpha^{\phi,J}(x,q)\,\frac{\mathrm{d}q}{q},\quad
 U_\alpha\coloneqq\sum_j\int_{X_j}\eta(x)\sqrt{\widehat\vartheta_{\alpha,j}(x)}\,\mathrm{d}x .
 \tag{\ref*{geo:damping}b}\label{geo:radial-angular-sum}
\end{equation}
Let \(U_{G,a}\) be the sum in \eqref{eq:flux-square-root-sums}
for the integrated flux in \eqref{eq:flux-time-integral}. Set
\begin{equation}
 U_G\coloneqq U_{G,a_*}+U_{G,1}\quad
 \text{with endpoints }q_*\text{ and }s,\ \text{respectively}.
 \tag{\ref*{geo:damping}c}\label{geo:radial-flux-sum}
\end{equation}

By \eqref{eq:intro-fixed-plane-decay}, in the notation of this section,
\begin{equation}
 \sqrt{\vartheta_{\mathcal L}^{\phi,J}(x,q_*)}\le
   \frac{512}{B}\sqrt{\vartheta_{\mathcal L,j}(x)}
   +\sqrt{\widehat\vartheta_{\alpha,j}(x)}
   +\sqrt{\Big(\int_{-\log r}^{t_*} a_*G_{\phi,J}\,\mathrm{d}t\Big)_+}.
                                                               \label{geo:damping}
\end{equation}
Here the factor \(512/B\) is the square root of the coefficient
\((q_*/r)^2\) obtained by integrating \eqref{eq:audit-stress}
against \(a_*\). The radial term has favorable sign.

Let \(r=r_j\), \(s=r_{j+1}\), and \(w=\mathsf L r\) be as in
\eqref{eq:stress-grid}. Consider horizontal labels in the chart
enlargement of Definition~\ref{def:curved-chart-parameters}
(\ref{def:chart-horizontal-margin}). Fix \(c>0\) depending only on
\(d,\phi\) and take \(B\) large enough that
\begin{equation}
 c+\frac{C_{d,\phi}}{B}<\frac18 .
 \tag{\ref*{geo:transfer}a}\label{geo:child-plateau-margin}
\end{equation}
Here \(C_{d,\phi}\) bounds \(|y-v|/(\mathsf L s)\) on the support
of a child window at \(v\) by \eqref{geo:frozen-tube-horizontal}.
Let
\[
 Q_x\coloneqq\{v:|v-x|_\infty<c\mathsf L r\}.
\]

\begin{lemma}\label{lem:child-transfer}
If \(v\in Q_x\cap X_{j+1}\), then \(x\in X_j\). On the window at
\((v,s)\), the parent weights satisfy \(\phi((p-p_x)/w)\ge1\) and
\(\chi(\rho_J/q_*)=1\). For \(x\in X_j\) in the chart enlargement,
the child energy in \eqref{geo:frozen-tangential-energy} and the
parent energy at \(q_*\) satisfy
\begin{equation}
 \frac1{|Q_x|}\int_{Q_x\cap X_{j+1}}\vartheta_{\mathcal L,j+1}(v)\,\mathrm{d}v
 \le C_{d,\phi}\vartheta_{\mathcal L}^{\phi,J}(x,q_*)+
            C_{B,\mathsf L }\Lambda_*(\beta_r^*(x))^2.            \label{geo:transfer}
\end{equation}
Here \(C_{d,\phi}\) depends only on \(d,\phi\), and \(C_{B,\mathsf L}\)
may also depend on \(B,\mathsf L\) and the fixed support bounds.
Both constants are independent of \(\sigma,\tau\).
\end{lemma}

\begin{proof}
Let \(J'\) denote the cell at scale \(s\) containing \(v\).
The activity condition \eqref{eq:stress-active-centers} at \(v\)
and the slope bound \eqref{geo:chart-slopes} give
\[
 M\stopgraphtau(x)\le s+M\operatorname{Lip}(\stopgraph )c\sqrt d\mathsf L r<r.
\]
Thus \(x\in X_j\). On the child support, \eqref{eq:stress-tube}
at scale \(s\) and the comparisons
\eqref{geo:frozen-tube-horizontal} and
\eqref{geo:frozen-depth-comparison} give
\[
 \rho_{J'}\le8s,\quad |y-v|\le C_{d,\phi}\mathsf L s,\quad
 \mathcal D\le8s+s/(128B)<9s .
\]
By \eqref{geo:child-plateau-margin},
\[
 |y-x|_\infty\le c\mathsf L r+C_{d,\phi}\mathsf L s<w/8,\quad
 \mathcal D<r .
\]
The tangential plateau \eqref{geo:frozen-tangential-plateau}
therefore gives \(|p-p_x|_\infty<w\) in the parent coordinates.
These points lie in the horizontal range for
\eqref{geo:frozen-depth-comparison} on the parent plane.
Applying it at \(r\) gives \(\rho_J\le\mathcal D+s/128<10s\).
Since \(q_*/16=32s\), the parent normal cutoff equals one on
the child support.

For the plane comparison, join the grid centers at radius \(r\), then decrease the radius to
\(s\) at the child grid center. The path is admissible by
\eqref{geo:active-path}. Integrate the derivatives of \(D_yc\)
in \eqref{geo:center} along this path. The projector formula
\eqref{geo:graph-projector} then gives
\[
 |\mathcal L_{J'}-\mathcal L_J|\le C_{B,\mathsf L }\beta_r^*(x).
\]

\emph{Averaging in the child label.}
For a child label \(v\), let \(p_{\rm child}\) and \(p_v\) be the
tangential coordinates of the point and center in the child
frame \eqref{geo:frozen-adapted-data}. The weight of \(\vartheta_{\mathcal L,j+1}(v)\)
is
\[
 K_v(X)\coloneqq (\mathsf L s)^{-d}
   \phi\!\left(\frac{p_{\rm child}(X)-p_v}{\mathsf L s}\right)
   \chi\!\left(\frac{\rho_{J'}(X)}s\right).
\]
Since \(0\le\chi\le1\), we have
\(0\le K_v\le\|\phi\|_{L^\infty(\R^d)}(\mathsf L s)^{-d}\).
At fixed \(X=(y,z)\),
the possible labels satisfy \(|y-v|\le C_{d,\phi}\mathsf L s\) by
\eqref{geo:frozen-tube-horizontal}. Therefore
\[
 \int_{Q_x\cap X_{j+1}}K_v(X)\,\mathrm{d}v\le C_{d,\phi}.
\]
All child supports lie in a ball \(\mathcal B_x\) of radius
\(C_{d,\phi}\mathsf L r\) about \(C_J(x)\). On their union
\(\mathcal P_x\) the parent cutoff satisfies the lower bounds just proved.

By the plane comparison,
\[
 |\pi_{\mathcal L_{J'}}\nabla u|^2
 \le 2|\pi_{\mathcal L_J}\nabla u|^2+C_{B,\mathsf L }(\beta_r^*(x))^2|\nabla u|^2 .
\]
Fubini and \(|Q_x|=(2c\mathsf L r)^d\) give
\begin{align*}
 \frac1{|Q_x|}\int_{Q_x\cap X_{j+1}}\vartheta_{\mathcal L,j+1}(v)\,\mathrm{d}v
 &\le \frac{C_{d,\phi}}{(\mathsf L r)^d}
        \int_{\mathcal B_x\cap\mathcal P_x}|\pi_{\mathcal L_J}\nabla u|^2\,\mathrm{d}X+\frac{C_{B,\mathsf L }(\beta_r^*(x))^2}{(\mathsf L r)^d}\mu(\mathcal B_x).
\end{align*}
The first term is \(\le C_{d,\phi}\vartheta_{\mathcal L}^{\phi,J}(x,q_*)\)
by the plateau. The energy growth bound
\(\mu(\mathcal B_x)\le C_{d,\phi}\Lambda_*(\mathsf L r)^d\)
controls the second term and gives \eqref{geo:transfer}.
\end{proof}

\begin{proposition}\label{prop:radial-recurrence}
Under the chart conditions of
Definition~\ref{def:curved-chart-parameters} and the margin
\eqref{geo:child-plateau-margin}, the recurrence of
Proposition~\ref{prop:intro-tangential} is
\begin{equation}
 U_L\le C_{B,\mathsf L }+\frac{512 C_{d,\phi}}B U_L+
                   C_{d,\phi}(U_\alpha+U_G).                 \label{geo:UF}
\end{equation}
Here \(C_{d,\phi}\) depends only on \(d,\phi\).
The additive constant depends on \(B,\mathsf L,\Lambda_*\),
the fixed chart, the bound in \eqref{geo:budget}, and \(\eta\).
Both constants are independent of \(\sigma,\tau\).
\end{proposition}

\begin{proof}
We move the horizontal weight to the parent labels. We then apply
the child average and the parent-plane damping bound.

\emph{Transfer the horizontal weight.}
Fix \(j\) and \(v\in X_{j+1}\cap\operatorname{supp}\eta\).
Let \(Q_v\) be the box of Lemma~\ref{lem:child-transfer} with center \(v\).
The horizontal margin in
Definition~\ref{def:curved-chart-parameters}
(\ref{def:chart-horizontal-margin}) puts \(Q_v\) in the chart.
Lemma~\ref{lem:child-transfer} gives \(Q_v\subset X_j\), since
\(v\in Q_x\) for every \(x\in Q_v\). Thus
\[
 \eta(v)\le\frac1{\mathcal L^d(Q_v)}\int_{Q_v\cap X_j}\eta(x)\,\mathrm{d}x
        +C_d \mathsf L r\operatorname{Lip}(\eta).
\]
At \(v\notin\operatorname{supp}\eta\) the left side vanishes.
All boxes have the same volume at fixed \(r\). Fubini gives
\begin{align*}
 \int_{X_{j+1}}\eta(v)\sqrt{\vartheta_{\mathcal L,j+1}(v)}\,\mathrm{d}v
 &\le \int_{X_j}\frac{\eta(x)}{|Q_x|}
              \int_{Q_x\cap X_{j+1}}\sqrt{\vartheta_{\mathcal L,j+1}(v)}\,\mathrm{d}v\,\mathrm{d}x\\
 &\quad\quad+C_d \mathsf L r\operatorname{Lip}(\eta)
           \int_{X_{j+1}\cap U_0}\sqrt{\vartheta_{\mathcal L,j+1}(v)}\,\mathrm{d}v .
\end{align*}
The last integral is \(\le C_{d,\phi}\sqrt{\Lambda_*}\mathcal L^d(U_0)\)
by the bound on \(\vartheta_{\mathcal L,j}\) following
\eqref{geo:frozen-tangential-energy}. The resulting error sums
to \(\le C_{B,\mathsf L }\) by the geometric series in \(r_j\).

\emph{Apply the two energy bounds.}
Jensen's inequality and \eqref{geo:transfer} give
\[
 \frac1{|Q_x|}
  \int_{Q_x\cap X_{j+1}}\sqrt{\vartheta_{\mathcal L,j+1}(v)}\,\mathrm{d}v
 \le C_{d,\phi}\sqrt{\vartheta_{\mathcal L}^{\phi,J}(x,q_*)}
    +C_{B,\mathsf L }\sqrt{\Lambda_*}\,\beta_r^*(x).
\]
For the first term substitute \eqref{geo:damping}. For the second
term sum using \eqref{geo:budget} and
\(\beta_r^*(x)\le \beta_{r,I}^{[2A]}\) on each side-\(r\) cube \(I\) by
\eqref{geo:frozen-comparison-window}. Add the \(j=0\) energy
bound, which is \(\le C_{B,\mathsf L }\) by the support and energy growth
bounds for \(\vartheta_{\mathcal L,0}\). This gives \eqref{geo:UF}.
\end{proof}

\subsection{Recovery of the true shell}
The positive annular weight in the stress identity controls the
shell measured by depth from the center submanifold.

\begin{lemma}\label{lem:true-shell-recovery}
Under the chart conditions of Definition~\ref{def:curved-chart-parameters},
\begin{equation}\label{eq:shell-recovery}
 U_{\mathrm{sh}}\le C_{d,\phi,\chi}(U_L+U_\alpha+U_G).
\end{equation}
The constant depends only on \(d,\phi,\chi\).
\end{lemma}

\begin{proof}
We first bound the true shell by the weighted energies in its frozen
coordinates. The stress identity then bounds it by the tangential
and angular energies and the flux.

\emph{The normal weights on the true shell.}
For \(x\in X_j\) the shell \(\mathcal S_j(x)\) in
\eqref{eq:flux-true-shell} lies in the tangential plateau by
\eqref{geo:frozen-tangential-plateau}. The depth comparison
\eqref{geo:frozen-depth-comparison} gives \(s/2<\rho_J<2r\)
there. Since \(r>2s\), it follows that
\[
 \min\{r,4\rho_J\}\ge 2\max\{s,\rho_J/4\}.
\]
On the comparison interval, \(\rho_J/q\in[1/4,4]\), where the
shell weight \(W(v)=-v\chi'(v)\) has a fixed positive lower bound.
Thus
\[
 \int_{[s,r]\cap[\rho_J/4,4\rho_J]}\frac{\mathrm{d}q}{q}\ge\log2,
 \quad W(\rho_J/q)\ge c_\chi\quad\bigl(q\in[s,r]\cap[\rho_J/4,4\rho_J]\bigr).
\]

On \(\mathcal S_j(x)\), the tangential cutoff in
\eqref{geo:frozen-tangential-energy} is \(\ge w^{-d}\).
The sum of the radial, angular and tangential energy densities
in \eqref{eq:stress-energies} is \(Z W(\rho_J/q)|\nabla u|^2\).
Integrating over \(q\in[s,r]\) and restricting to
\(\mathcal S_j(x)\) gives
\[
 \vartheta_{\mathrm{sh},j}(x)\le C_{d,\phi,\chi}\int_s^r
          (\widehat\vartheta_n^{\phi,J}+\widehat\vartheta_\alpha^{\phi,J}+\widehat\vartheta_{\mathcal L}^{\phi,J})(x,q)\,\frac{\mathrm{d}q}{q}.
\]

\emph{Integrate the stress equation.}
In \eqref{eq:audit-stress}, substitute
\(\widehat\vartheta_{\mathcal L}^{\phi,J}=-\partial_t \vartheta_{\mathcal L}^{\phi,J}\) and
\(\widehat\vartheta_n^{\phi,J}=G_{\phi,J}-\partial_t \vartheta_{\mathcal L}^{\phi,J}-2\vartheta_{\mathcal L}^{\phi,J}+\widehat\vartheta_\alpha^{\phi,J}\).
With \(t_0=-\log r\) and \(t_s=-\log s\), the integral in the
preceding bound equals
\[
 2\vartheta_{\mathcal L,j}-2\vartheta_{\mathcal L}^{\phi,J}(x,s)-2\int_{t_0}^{t_s}\vartheta_{\mathcal L}^{\phi,J}(x,e^{-t})\,\mathrm{d}t
       +2\widehat\vartheta_{\alpha,j}+\mathcal G_{\phi,1}.
\]
The last term has weight \(a=1\) and endpoint \(s\) in
\eqref{eq:flux-time-weights} and \eqref{eq:flux-time-integral}.
Since \(\vartheta_{\mathcal L}^{\phi,J}\ge0\), we obtain
\[
 \sqrt{\vartheta_{\mathrm{sh},j}(x)}\le C_{d,\phi,\chi}
         \bigl(\sqrt{\vartheta_{\mathcal L,j}(x)}+\sqrt{\widehat\vartheta_{\alpha,j}(x)}+\sqrt{(\mathcal G_{\phi,1})_+}\bigr).
\]
Multiply by \(\eta(x)\), integrate over \(X_j\), and sum in \(j\).
The definitions of the sums give \eqref{eq:shell-recovery}.
\end{proof}

\section{The annular Hessian estimate}\label{sec:closure}

The angular bound was obtained on moving circles, whereas
the stationarity estimates use fixed planes. We first compare
these angular derivatives so that both estimates apply to the
same sums. The flux bound then permits absorption, giving the
square-root shell bound in
Proposition~\ref{prop:intro-shell-sums}. Applying the interior
Hessian estimate on regular balls converts the shell sum into
an integral over the middle depth band. The inner and outer
bands are controlled directly.

Throughout, \(u:\Omega\to N\) is stationary harmonic with
the annular data \eqref{jet:annular-data}. Assume the chart
of Definition~\ref{def:curved-chart-parameters} and the angular
margin \eqref{geo:angular-margin}. Use the cutoff \(\eta\) in
item~(\ref{def:chart-side-cutoff}) of that definition and the
planes and cutoffs in
\eqref{geo:frozen-affine-data}--\eqref{geo:frozen-tangential-energy}.
Let \(M_1\) be the stopping multiple for \eqref{jet:test-cutoff}.

\subsection{The frozen angular estimate}
The angular part of \eqref{eq:stress-energies} can be written in
terms of the derivative generated by rotation about \(\Pi_J\).

Let \(\mathcal L_J\) be the direction of \(\Pi_J\), with origin
\(C_J(y_J)\) as in \eqref{geo:frozen-affine-data}.
For a direction \(L\) in the graph chart, orient \(L^\perp\) by its
projection onto the vertical \(\R^2\). Let \(J_L\) be its positive
quarter-turn, extended by zero on \(L\). Define
\begin{equation}
 V_J(X)\coloneqq \nabla u(X)[J_{\mathcal L_J}(X-C_J(y_J))],\quad
 |V_J|=\rho_J|\nabla u[e_\alpha]|\quad(\rho_J>0).
 \tag{\ref*{eq:frozenmean}a}\label{eq:frozen-angular-field}
\end{equation}
Here \(\nabla u[e_\alpha]\) is the derivative in the normal circle direction
of \eqref{eq:stress-energies}.

On a participating cell \(J\) at radius \(r=r_j\), we first obtain a
mean-value estimate on balls where this rotation field is smooth.
Take the scale grid
of \eqref{eq:stress-grid} and the active set \eqref{eq:stress-active-centers}.
Assume \eqref{geo:chart-slopes} and choose the stopping multiple
\(M\) and the ball radius \(a\) so that
\begin{equation}\tag{\ref*{eq:frozenmean}c}\label{eq:angular-layer-parameters}
 c_B\coloneqq\frac{7}{256B},\quad
 \frac{4M_1}{M}<\frac{c_B}{2},\quad a=\frac{c_B}{16}r .
\end{equation}
Let \(\delta,r_0\) be sufficiently small with the chart parameters
fixed. The part of the tube \(\mathcal T_J^+\) in
\eqref{eq:flux-input-densities} with \(s/16<\rho_J<8r\) admits
a cover by balls \(B_a\) centered in that part. Their fourfold
enlargements are regular. There is \(C_{B,{N}}\), depending
only on \(m,B,{N}\), such that the field \(V_J\) in
\eqref{eq:frozen-angular-field} satisfies
\begin{equation}\label{eq:frozenmean}
 \sup_{B_a}|V_J|\le C_{B,{N}}\av_{B_{2a}}|V_J|.
\end{equation}
The thresholds for \(\delta,r_0\) also use \(\mathsf L ,M,M_1\), the fixed
annular parameters, and the chart margins.
On the specified part of the tube, \eqref{geo:frozen-depth-comparison}
gives
\[
 \frac{7r}{128B}<\mathcal D(X)<9r .
\]
The depth changes by \(\le 2|X-X'|\) when \(\operatorname{Lip}\graphheight \le1\).
The radius in \eqref{eq:angular-layer-parameters} thus gives, on
each fourfold enlargement,
\begin{equation}\tag{\ref*{eq:frozenmean}d}\label{eq:angular-layer-depth}
 c_Br\le\mathcal D\le10r,\quad \stopgraph (y)\le2r/M .
\end{equation}
For the last bound, the horizontal label stays within \(C\mathsf L r\) of
a point of \(J\cap X_j\). Apply the activity condition
\eqref{eq:stress-active-centers} and the Lipschitz margin
\eqref{geo:chart-slopes}. The horizontal margins keep the
enlargements in \(\{|y|\le2\}\). By
\eqref{eq:angular-layer-parameters}, \(\stopgraph (y)\le2r/M<c_Br\).
Taking \(10r_0\le2\) gives \(0<\mathcal D\le2\) on the
enlarged balls.
Apply the shell estimate \eqref{jet:shell} with relative depth
parameter \(\eta=1\). Take \(\delta\) small to obtain smoothness and \(a\|\nabla u\|_{L^\infty(B_{4a})}\le1\).

For \(|\vartheta|<a/(9r)\), rotation about \(\Pi_J\) through
angle \(\vartheta\) sends \(B_{2a}\) into \(B_{3a}\), since
\(\rho_J\le9r\) there. Differentiating the rotated harmonic maps
gives the Jacobi equation on \(B_{2a}\). Applying Kato's inequality
to \((|V_J|^2+\epsilon^2)^{1/2}\) and letting \(\epsilon\downarrow0\)
gives \(\Delta|V_J|\ge-C_N|\nabla u|^2|V_J|\) in distributions.
Since \(a\|\nabla u\|_\infty\le1\), the function
\(e^{\sqrt{C_N}h/a}|V_J|\) is subharmonic on
\(B_{2a}\times(-a,a)\). The mean-value inequality on balls of radius
\(a\) centered at \((X,0)\), \(X\in B_a\), gives \eqref{eq:frozenmean}.

Call the layers with \(10r\ge r_0/4\) \emph{outer layers}. There are
\(\le 1+\lceil\log_B40\rceil\) of them on the grid \eqref{eq:stress-grid}.
On the remaining layers the bound
\(\mathcal D\le10r<r_0/4\) in \eqref{eq:angular-layer-depth}
gives \(2\mathcal D<r_0/2\).

On these inner layers the regular balls can be expressed in
moving-circle coordinates, with a controlled volume element.

\begin{lemma}\label{lem:circle-coordinates}
Assume \eqref{eq:angular-layer-parameters} and
\eqref{geo:angular-margin}. Let \(\mathsf E\) be the normal frame
of Definition~\ref{def:circle-geometry} and \(c\) the center height
in \eqref{jet:root}. For a horizontal label \(p\in V_{\mathrm{ang}}\)
and \(\xi\in\R^2\) with \(q=|\xi|\) and \((p,q)\) admissible, set
\begin{equation}
 \Xi(p,\xi)\coloneqq(p,c(p,|\xi|))+\mathsf E(p,|\xi|)\xi .
 \tag{\ref*{eq:frozenmean}b}\label{eq:moving-circle-coordinates}
\end{equation}
For sufficiently small \(\delta,r_0\), each point \(X\) in the
fourfold enlargements \(B_{4a}\) above, with \(10r<r_0/4\),
has a unique preimage. At that preimage,
\begin{equation}\tag{\ref*{eq:frozenmean}e}\label{eq:moving-circle-radius-range}
 q\sim\mathcal D(X),\quad 2M_1\stopgraph (p)<q<r_0/2,\quad \stopgraph (p)\le2r/M .
\end{equation}
In polar coordinates \(\xi=q(\cos\theta,\sin\theta)\),
\(\mathrm{d}X\sim q\,\mathrm{d}p\,\mathrm{d}q\,\mathrm{d}\theta\)
with dimensional comparison constants.
\end{lemma}

\begin{proof}
We bound the derivative of the moving-circle map and then use these
bounds to construct its inverse and compare the volume elements.

\emph{Step 1. Bounds for the coordinate map.}
The normal-frame formula in Definition~\ref{def:circle-geometry}
and the derivative bounds \eqref{geo:center} give
\[
 |D\Xi-I|\le C\bigl(\epsilon_c+\sup\beta\bigr).
\]
Indeed the terms involving derivatives of \(\mathsf E\) are bounded
by \(Cq(|D_p^2 c|+|\partial_q D_pc|)\), and the remaining terms by
\(C(|D_pc|+|\partial_q c|)\).
At a possible preimage of \(X=(y,z)\), the component equations give
\[
 |p-y|\le C\epsilon_c q,\quad
 |\xi-(z-\graphheight (y))|\le C\epsilon_c q .
\]
For the second bound, use \(|c(p,q)-\graphheight (p)|\le\epsilon_c q\) and
the Lipschitz bound for \(\graphheight \). In particular \(q\sim\mathcal D(X)\).

\emph{Step 2. The inverse and its Jacobian.}
Fix \(0<c<1/2\) and take the parameter ball \(\mathcal P_X\) of
radius \(c\mathcal D(X)\) about \((y,z-\graphheight (y))\).
Its horizontal labels lie in \(V_{\mathrm{ang}}\) by
\eqref{geo:angular-margin}. They remain within \(C\mathsf L r\) of an
active center, so \eqref{geo:chart-slopes} gives \(\stopgraph (p)\le2r/M\)
on \(\mathcal P_X\). On this ball
\[
 \mathcal D(X)/2\le q\le2\mathcal D(X).
\]
The lower bound in \eqref{eq:angular-layer-depth} and
\eqref{eq:angular-layer-parameters} give
\(2M_1\stopgraph (p)\le4M_1r/M<c_Br/2\le q\).
The upper bound gives \(q\le20r<r_0/2\). Thus the entire parameter
ball lies in the admissible domain of \(\Xi\).

The map \((p,\xi)\mapsto(p,\xi)-\Xi(p,\xi)+X\) is a contraction
on the closed parameter ball for small \(\epsilon_c+\sup\beta\).
Set \(D=\mathcal D(X)\) and \(z_0=(y,z-\graphheight (y))\). The height and
frame bounds in \eqref{geo:center} and Definition~\ref{def:circle-geometry}
give
\[
 |\Xi(z_0)-X|
 \le |c(y,D)-\graphheight (y)|+\Bigl\|\mathsf E(y,D)-\binom{0}{I_2}\Bigr\|_{\mathrm{op}} D
 \le C\epsilon_c D .
\]
With Lipschitz constant \(\le1/2\) and displacement \(\le cD/2\),
the contraction preserves the closed ball. Its fixed point solves
\(\Xi(p,\xi)=X\). The component estimates in Step 1 put every
preimage in this ball, which proves uniqueness and
\eqref{eq:moving-circle-radius-range}. The derivative estimate gives \(|\det D\Xi|\sim1\).
Polar coordinates in \(\xi\) give the volume comparison.
\end{proof}

The estimate on the moving circles now controls the frozen
angular sum.

\begin{lemma}\label{lem:frozen-angular}
Assume the chart and angular margins of
Definition~\ref{def:curved-chart-parameters} and
\eqref{geo:angular-margin}, and let \(M,a\) satisfy
\eqref{eq:angular-layer-parameters}. Let \(U_\alpha\) be the sum in
\eqref{geo:radial-angular-sum}. For sufficiently small
\(\delta,r_0\), there is \(C\), depending only on \(B,\mathsf L ,\Lambda_*\),
the fixed cutoff profiles, and the bounds in \eqref{jet:angular-l1},
\eqref{eq:frozenmean}, and \eqref{geo:budget}, such that
\begin{equation}\label{eq:AU}
 U_\alpha\le C
\end{equation}
uniformly in \(\tau\).
\end{lemma}

\begin{proof}
The energy bound controls the outer layers directly. On the inner
layers we use regular balls to compare the angular derivatives and
sum the estimates.

\emph{Step 1. The outer layers and the ball cover.}
At each outer radius, the cutoff satisfies
\(|Z|\le\|\phi\|_{L^\infty(\R^d)}(\mathsf L r)^{-d}\).
The shell weight \(W(v)=-v\chi'(v)\) satisfies
\(0\le W\le\|W\|_{L^\infty([0,8])}\) on its support. By \eqref{geo:radial-angular-sum},
\[
 \widehat\vartheta_{\alpha,j}(x)\le C_{B,\phi,\chi}(\mathsf L r)^{-d}\mu(\mathcal T_J^+)
          \le C_{B,\phi,\chi}\Lambda_* .
\]
The last inequality uses the energy growth bound on the fixed
enlargement. There are \(\le1+\lceil\log_B40\rceil\) outer
radii, so their contribution to \(U_\alpha\) is \(\le C_{B,\phi,\chi}
\sqrt{\Lambda_*}\mathcal L^d(U_0)\).

For the other radii, take at each participating \(J\) a
bounded-overlap cover \(\mathcal B_{j,J}\) of the regular
layer \(s/16<\rho_J<8r\) in \(\mathcal T_J^+\) by the balls \(B_a\)
used in \eqref{eq:frozenmean}.
On the support of \(W(\rho_J/q)\),
\(|\nabla u[e_\alpha]|\le16B|V_J|/r\) by \eqref{eq:frozen-angular-field}.
It follows that
\[
 \widehat\vartheta_{\alpha,j}(x)\le\frac{C_{B,\phi,\chi}}{(\mathsf L r)^d r^2}
   \sum_{B_a\in\mathcal B_{j,J}}\int_{B_a}|V_J|^2\,\mathrm{d}X .
\]
Since \(a\sim_B r\) and \(m=d+2\), taking square roots and
integrating in \(x\) gives
\[
 \int_{J\cap X_j}\eta(x)\sqrt{\widehat\vartheta_{\alpha,j}(x)}\,\mathrm{d}x
 \le C_{B,\mathsf L }\sum_{B_a\in\mathcal B_{j,J}}r^d\sup_{B_a}|V_J|.
\]

\emph{Step 2. Compare the two angular derivatives.}
For \(X\) in \(B_{2a}\) let \((p,q,\theta)\) be its moving-circle
coordinates from \eqref{eq:moving-circle-coordinates}.
By \eqref{eq:angular-layer-depth} and \eqref{eq:moving-circle-radius-range},
\(q\sim_Br\) and \(\stopgraph (p)\le2r/M\). Both \((p,r)\) and the
intermediate radii between \(q\) and \(r\) are admissible.

Choose \(x_J\in J\cap X_j\cap\operatorname{supp}\eta\) for each
cell in the sum. Use the enlargement in
\eqref{geo:frozen-comparison-window} at \((x_J,r)\) covering these
balls and scale intervals. Let \(b(p,q)=(p,c(p,q))\) be the
moving center in Definition~\ref{def:circle-geometry}, and let
\(\mathcal L_{\mathcal T_q}(p)\) be the tangent direction of its center graph at fixed
\(q\), as in Lemma~\ref{lem:frozen-geometry}.
First apply \eqref{geo:taylor} at \((p,r)\), then integrate the scale derivatives of \(c\) and
\(D_pc\) in \eqref{geo:center}. Since \(q/r\) has bounds depending
only on \(B\),
\[
 \operatorname{dist}(b(p,q),\Pi_J)+r|\mathcal L_J-\mathcal L_{\mathcal T_q}(p)|
 \le C_{B,\mathsf L }r\beta_r^*(x_J).
\]
Write \(b=b(p,q)\) and \(L=\mathcal L_{\mathcal T_q}(p)\) in this comparison, so
\(\partial_\theta\Xi=J_L(X-b)\). The frozen vector minus the
moving one is
\[
 J_{\mathcal L_J}(b-C_J(y_J))+(J_{\mathcal L_J}-J_L)(X-b).
\]
The first term has norm \(\operatorname{dist}(b,\Pi_J)\).
For a graph of slope \(A\), \(J_L=\mathsf E(A)J_0\mathsf E(A)^\top\),
where \(J_0\) is the positive quarter-turn on \(\R^2\) and
\(\mathsf E(A)\) is the frame from Definition~\ref{def:circle-geometry}
at slope \(A\). Formula \eqref{geo:graph-projector} recovers \(A\) by multiplying its lower-left block by the
inverse of its upper-left block. On the bounded slope range this
gives \(\|J_{\mathcal L_J}-J_L\|_{\mathrm{op}}\le C|\mathcal L_J-L|\).
Since \(|X-b|=q\), the vector difference is bounded by
\(\operatorname{dist}(b,\Pi_J)+Cq|\mathcal L_J-L|\).
By \eqref{jet:shell}, \(r|\nabla u|\le C_B\) on the regular layer.
Thus
\[
 |V_J(X)|\le|\partial_\theta(u\circ\Xi)(p,q,\theta)|
               +C_{B,\mathsf L }\beta_r^*(x_J).
\]

\emph{Step 3. Sum the ball estimates.}
Combine \eqref{eq:frozenmean} with the preceding comparison and
change variables on \(B_{2a}\). The Jacobian has factor \(q\)
by Lemma~\ref{lem:circle-coordinates}. Since \(q\sim_Br\),
\(a\sim_Br\), and \(m=d+2\), we have \(r^da^{-m}q\le C_B/q\).
This gives
\[
 r^d\sup_{B_a}|V_J|
 \le C_{B,\mathsf L }\int_{\Xi^{-1}(B_{2a})}
       |\partial_\theta(u\circ\Xi)|\,\mathrm{d}p\,\frac{\mathrm{d}q}{q}
               \,\mathrm{d}\theta
       +C_{B,\mathsf L }r^d\beta_r^*(x_J),
\]
where the inverse region is written in the polar parameters
\((p,q,\theta)\).

At each \(r\), the enlarged balls have overlap multiplicity
\(\le C_{d,B,\mathsf L ,\phi}\), by the ball cover and the horizontal
enlargements of the side-\(\mathsf L r\) cells. For fixed \(q\), the grid
\eqref{eq:stress-grid} contains \(\le C_B\) radii with \(q\sim_B r\).
Cauchy--Schwarz in \(\theta\) gives
\(\int_0^{2\pi}|\partial_\theta(u\circ\Xi)|\,\mathrm{d}\theta\le2\pi w_\alpha\),
where \(w_\alpha\) is the angular norm in \eqref{jet:angular-l1}.
Together with \eqref{eq:moving-circle-radius-range}, this permits
summing the integral terms by \eqref{jet:angular-l1}.

For the error, assign each \(x_J\) to its dyadic cube \(I\) of
side \(r\). Each \(I\) meets \(\le C_d\) side-\(\mathsf L r\) cells, and
\(\beta_r^*(x_J)\le \beta_{r,I}^{[2A]}\) by \eqref{geo:beta-neighborhood}
and \eqref{geo:frozen-comparison-window}. Thus the error sum
is bounded by \eqref{geo:budget}. This gives \eqref{eq:AU}.
\end{proof}

\subsection{Summing the shell energies}
The angular sum is already bounded. The remaining two sums occur
together in the flux estimate, so the order in which we choose the
parameters matters. The scale ratio gives contraction first. The
cutoff correction and the width then make the flux contribution small.

\begin{proposition}\label{prop:shell-sums}
Assume \eqref{jet:annular-data}, Definition~\ref{def:curved-chart-parameters},
and the angular and stopping margins
\eqref{geo:angular-margin}, \eqref{eq:angular-layer-parameters}.
Choose the dyadic ratio \(B\) sufficiently large, the cutoff scale
\(\gamma>0\) sufficiently small for this \(B\), and the width
\(\mathsf L\) sufficiently large for \(B,\gamma\).
For sufficiently small \(\delta,r_0\) the sums in
\eqref{eq:flux-square-root-sums} satisfy
\begin{equation}\label{eq:X}
 U_{\mathrm{sh}}+U_L\le C
\end{equation}
uniformly for \(\tau>0\) and \(\sigma\) satisfying
\eqref{eq:flux-mollification-scale}.
The bound and the thresholds depend on the fixed annular parameters,
cutoff profiles, chart margins, and scale and stopping choices.
\end{proposition}

\begin{proof}
Choose a dyadic \(B>1024\) satisfying \eqref{geo:child-plateau-margin}
and
\begin{equation}\tag{\ref*{eq:X}a}\label{eq:shell-absorption-ratio}
 512 C_{d,\phi}/B\le1/4 .
\end{equation}
Absorb the \(U_L\) term in \eqref{geo:UF}, substitute in
\eqref{eq:shell-recovery}, and use \eqref{eq:AU}. This gives
\begin{equation}\tag{\ref*{eq:X}c}\label{eq:shell-before-absorption}
 U_L+U_{\mathrm{sh}}\le C_{B,\mathsf L}+C_{d,\phi,\chi}U_G .
\end{equation}
The coefficient of \(U_G\) is independent of the width.
Apply \eqref{eq:audit-signed-final} to both weights in
\eqref{geo:radial-flux-sum}, including this coefficient in \(C_B\).
Choose \(\gamma\) first and then \(\mathsf L\) so that
\begin{equation}\tag{\ref*{eq:X}b}\label{eq:shell-absorption-width}
 C_B\bigl(\gamma+\mathsf L^{-1/2}+(1+J_\gamma)\mathsf L^{-1}\bigr)\le1/2 .
\end{equation}
This is possible because \(J_\gamma\) is fixed once \(\gamma\) is chosen.
Now decrease \(\delta,r_0\) to meet the chart margins,
\eqref{geo:chart-slopes}, and \eqref{eq:AU}. Since the sums are
finite for \(\tau>0\), the last contribution can be absorbed in
\eqref{eq:shell-before-absorption}, uniformly in the admissible smoothing.
\end{proof}

\subsection{The Hessian outside the \texorpdfstring{\(\eta_*\)}{eta-star}-stopped core}
On a regular ball, the Hessian integral is bounded in terms of the square root of the
energy. If \(u\) is smooth and harmonic on \(B_{2a}\) and
\(a\|\nabla u\|_{L^\infty(B_{2a})}\le K_0\), then
\begin{equation}\label{eq:ballhess}
 \begin{aligned}
 \int_{B_a}|\nabla^2 u|\,\mathrm{d}X
 &\le C a^{m/2}\left(a^{-1}\|\nabla u\|_{L^2(B_{2a})}
                           +\||\nabla u|^2\|_{L^2(B_{2a})}\right)\\
 &\le C a^{d/2}\mu(B_{2a})^{1/2}.
 \end{aligned}
\end{equation}
Indeed, apply the interior \(W^{2,2}\) estimate to \(u\) minus its
mean on \(B_{2a}\), using Poincar\'e's inequality and the harmonic
map equation \cite[Theorem~9.11]{GT}. Cauchy--Schwarz on \(B_a\)
gives the first line, with \(C=C(m,N)\). The gradient bound gives
the second, whose constant also depends on \(K_0\).

\begin{proposition}
\label{prop:annular-hessian}
Assume the unit annular data \eqref{jet:annular-data} and fix
\(0<\eta_*\le1\). There is \(\delta_*>0\) and a constant \(C\),
both depending only on \(\eta_*,\epsilon_0^{\mathrm{ann}},\Lambda_*,m,{N}\),
such that
\(\delta\le\delta_*\) implies
\begin{equation}\label{eq:neckresult}
 \int_{\mathcal A_{\eta_*}^{\mathrm{vert}}} |\nabla^2 u|\,\mathrm{d}X\le C.
\end{equation}
The auxiliary profiles and upper scale \(r_0>0\) are fixed from
these data. At radius \(r_a\) the corresponding bound is \(Cr_a^{m-2}\).
\end{proposition}

\begin{proof}
We choose the curved chart and then estimate the integrals in the
inner, middle, and outer depth ranges.

\emph{Step 1. Chart and parameters.}
Choose \(B,\gamma,\mathsf L \) satisfying \eqref{geo:child-plateau-margin}
and the absorption conditions
\eqref{eq:shell-absorption-ratio}--\eqref{eq:shell-absorption-width}.
Take \(M_1\ge8M_c\) and \(M\) with \(4M_1/M<c_B/2\) as in
\eqref{eq:angular-layer-parameters}, meeting the chart stopping
condition in Definition~\ref{def:curved-chart-parameters}.
Take \(M_0\ge4B^2M\) and the covering radius factor in
\eqref{eq:annular-cover-choices}.
Take
\[
 V=B_1^d,\quad V_{\mathrm{ang}}=B_{13/8}^d,\quad
 U_0=B_{7/4}^d,\quad U_1=B_3^d .
\]
Choose \(0\le\eta\le1\) equal to one on \(B_{5/4}^d\) and
compactly supported in \(B_{3/2}^d\). For the angular cutoff in
\eqref{jet:test-cutoff}, take \(\eta_{\mathrm{ang}}\) equal to
one on \(V_{\mathrm{ang}}\) and compactly supported in \(U_0\).
The positive separations of these sets let us choose \(r_0>0\)
satisfying the chart margins, including \eqref{geo:angular-margin}
and \eqref{eq:annular-cover-margin}, and the cutoff conditions in
\eqref{eq:circle-cutoff-margins}. Finally take \(\delta_*\)
small enough for the slope, shell, and angular estimates.
All these choices use only the stated data.

\emph{Step 2. The middle band.}
The following argument applies to any horizontal set \(V\) with
\(\overline V\subset B_2^d\cap\operatorname{int}\{\eta=1\}\). Use
the choices and margin
\begin{equation}\tag{\ref*{eq:ballhess}a}\label{eq:annular-cover-choices}
 M_0\ge4B^2M,\quad c_{d,B}=\frac1{64B},\quad
 M c_{d,B}\sqrt d\,\operatorname{Lip}(\stopgraph )\le\frac1{4B}.
\end{equation}
\begin{equation}\tag{\ref*{eq:ballhess}b}\label{eq:annular-cover-margin}
 (\sqrt d+2)c_{d,B}r_0<
 \operatorname{dist}\bigl(\overline V,\R^d\setminus
        (B_2^d\cap\operatorname{int}\{\eta=1\})\bigr).
\end{equation}
Under \eqref{eq:X} and \eqref{jet:shell}, we claim that
\begin{equation}\tag{\ref*{eq:ballhess}c}\label{eq:annular-middle-bound}
 \int_{\substack{X=(y,z)\in\Omega,\ y\in V\\
                  M_0\stopgraph (y)<\mathcal D(X)<r_0/B^2}}
             |\nabla^2 u|\,\mathrm{d}X\le C.
\end{equation}
We cover the middle band by regular balls. On each doubled ball
we use the true-shell energies of the neighboring layers.

\emph{Step 1. A regular cover.}
Fix \(\tau>0\) and first restrict the integral to
\(M_0\stopgraphtau(y)<\mathcal D(X)<r_0/B^2\), with \(\stopgraphtau\) from
\eqref{eq:stress-active-centers}. Let
\(S_j=\{X\in\Omega:r_{j+1}<\mathcal D(X)\le r_j\}\).
At each \(j\ge2\), partition the horizontal variables into
cubes \(I\) of side \(a=c_{d,B}r_j\) and retain those meeting \(V\).
Over each \(I\), the selected part of \(S_j\) has horizontal
diameter \(\sqrt d\,a\) and vertical diameter \(\le C_dr_j\)
by the Lipschitz bound for \(\graphheight \). A maximal \(a\)-separated
set there has \(\le C_{d,B}\) points. The balls of radius \(a\)
centered at those points cover the selected part.

By \eqref{eq:annular-cover-margin}, \(\eta=1\) on \(I\) and the
horizontal projections of the doubled balls lie in \(B_2^d\).
For a ball centered above \(y_0\in I\), its doubled ball has
\(r_{j+1}/2\le\mathcal D<Br_j\), since \(\mathcal D\) is
\(2\)-Lipschitz and \(4a<r_{j+1}/2\). Thus it meets only
the shells of upper radii \(r_{j+1},r_j,Br_j\).
For \(X'=(y',z')\) in the doubled ball, the center condition
and \eqref{eq:annular-cover-choices} give
\[
 \stopgraph (y')\le r_j/M_0+2a\operatorname{Lip}(\stopgraph )
        \le r_{j+1}/2\le\mathcal D(X') .
\]
By \eqref{jet:shell}, each doubled ball
is regular and satisfies the gradient hypothesis of
\eqref{eq:ballhess} with fixed \(K_0\).

\emph{Step 2. Estimate and sum the Hessian integrals.}
For a covering ball \(\mathcal B\) over \(I\) and any
\(X'=(y',z')\in2\mathcal B\cap S_k\), we have, for every \(x\in I\),
\[
 M\stopgraphtau(x)\le (M/M_0)r_j+M\operatorname{Lip}(\stopgraph )\sqrt d\,a
 \le r_{j+1}\le r_k,\quad
 |y'-x|_\infty\le3a<\mathsf L r_k/8 .
\]
Here \(r_k\ge r_{j+1}\) and \eqref{eq:annular-cover-choices} ensure
both bounds. By \eqref{eq:flux-true-shell},
\[
 \vartheta_{\mathrm{sh},k}(x)\ge (\mathsf L r_k)^{-d}\mu(2\mathcal B\cap S_k)\quad(x\in I).
\]
Apply \eqref{eq:ballhess}, split the mass of \(2\mathcal B\)
among its neighboring shells, and integrate the last inequality
after taking square roots in \(x\). Since \(|I|=a^d\)
and \(r_k/a\le B/c_{d,B}\) by \eqref{eq:annular-cover-choices},
this gives
\[
 \int_{\mathcal B}|\nabla^2 u|\,\mathrm{d}X
 \le C_{B,\mathsf L }\sum_{k:\,2\mathcal B\cap S_k\ne\varnothing}
                  \int_I\sqrt{\vartheta_{\mathrm{sh},k}(x)}\,\mathrm{d}x .
\]
For fixed \(j\), the cubes \(I\) are disjoint, each with
\(\le C_{d,B}\) covering balls. In the sum at a fixed \(k\)
only \(j=k-1,k,k+1\) occur. Also \(I\subset X_k\cap\{\eta=1\}\)
for these terms. Thus summing the ball integrals gives
\[
 \int_{\substack{X=(y,z)\in\Omega,\ y\in V\\
                  M_0\stopgraphtau(y)<\mathcal D(X)<r_0/B^2}} |\nabla^2 u|\,\mathrm{d}X
 \le C_{B,\mathsf L }\sum_k\int_{X_k}\eta(x)\sqrt{\vartheta_{\mathrm{sh},k}(x)}\,\mathrm{d}x
 = C_{B,\mathsf L }U_{\mathrm{sh}} .
\]
Equation \eqref{eq:X} is uniform in \(\tau\). Monotone
convergence as \(\tau\downarrow0\) gives the stated result.

\emph{Step 3. The two remaining depth ranges.}
For \(X=(y,z)\in\mathcal A_{\eta_*}^{\mathrm{vert}}\), we have
\(y\in B_1^d\) and \(0<\mathcal D(X)\le2\).
On the inner band \(\mathcal D(X)\le M_0\stopgraph (y)\), we have
\(\stopgraph (y)>0\). By \eqref{jet:shell}, vertical polar integration
about \(\graphheight (y)\) bounds the integral at each fixed \(y\) by
\[
 \int_{\{z:(y,z)\in B_1,\ \eta_*\stopgraph (y)\le\mathcal D(y,z)\le M_0\stopgraph (y)\}}
             |\nabla^2 u(y,z)|\,\mathrm{d}z
 \le C\int_{\eta_*\stopgraph (y)}^{M_0\stopgraph (y)}\frac{\mathrm{d}t}{t}
 =C\log(M_0/\eta_*).
\]
Integrate in \(y\in B_1^d\). On the middle band
\(M_0\stopgraph (y)<\mathcal D(X)<r_0/B^2\), apply
\eqref{eq:annular-middle-bound} with \(V=B_1^d\).
On the remaining region
\(\mathcal D(X)>M_0\stopgraph (y)\), \(\mathcal D(X)\ge r_0/B^2\),
equation \eqref{jet:shell} gives
\(|\nabla^2 u(X)|\le C(B^2/r_0)^2\). Integrating over this subset of
\(B_1\) gives the third bound.

Adding the three bounds proves \eqref{eq:neckresult}. Rescaling
the Hessian and volume gives the factor \(r_a^{m-2}\).
\end{proof}

\section{Covering and the global Hessian estimate}\label{sec:global}

The annular bound \eqref{eq:neckresult} leaves the region
near the reference graph where the scales have stopped.
Proposition~\ref{prop:intro-cover} gives two ways to continue
the estimate there. A lower energy ceiling permits induction
on the rescaled ball, and a small sum of \(d\)-th powers of
the radii permits absorption at the same ceiling. We prove
the cover, find the balls on which it applies by compactness,
and obtain a bound independent of the Hessian truncation.
We then identify the resulting integrable Hessian with the
distributional Hessian.

\subsection{A cover at a fixed energy ceiling}

Let \(E_0\) denote the hard-ball energy bound and \(E\) the
heat-energy ceiling in \eqref{eq:local-covering-data}. Let \(E_{\max}\) be a fixed upper bound for \(E\), chosen in
\eqref{eq:global-heat-ceiling} for the global argument.
The induction starts at the small-energy ceiling \(E_\dagger\)
chosen before Definition~\ref{def:covering-data}.
The first lemma rules out a concentration
measure spread along an \((m-1)\)-plane under simultaneous
smallness of the tangential and radial derivatives.

\begin{lemma}\label{lem:extra-translation}
For each \(b_0>0\), there is \(b_1>0\), depending only on
\(m,{N},E_0,b_0\), with the following property. Let \(u\)
be stationary harmonic on \(B_{10}\), and let \(V\) be a linear
\((m-1)\)-plane. Write \(\pi_V\nabla u=\nabla u|_V\) and assume
\[
 \int_{B_{10}}|\nabla u|^2\,\mathrm{d}X\le10^d E_0,\quad
 \int_{B_{10}}\bigl(|\pi_V\nabla u|^2+|\nabla u(X)[X]|^2\bigr)\,\mathrm{d}X<b_1.
\]
Then \(\int_{B_1}|\nabla u|^2\,\mathrm{d}X<b_0\).
\end{lemma}

\begin{proof}
Assume the claim fails and rotate the domain of each counterexample
so that \(V\) is fixed. The resulting maps \(u_j\) satisfy
\[
 \int_{B_{10}}|\nabla u_j|^2\,\mathrm{d}X\le10^dE_0,\quad
 \int_{B_{10}}\bigl(|\pi_V\nabla u_j|^2+|\nabla u_j(X)[X]|^2\bigr)\,\mathrm{d}X
   \le j^{-1},\quad \int_{B_1}|\nabla u_j|^2\,\mathrm{d}X\ge b_0 .
\]
Pass to a subsequence with \(|\nabla u_j|^2\,\mathrm{d}X\rightharpoonup\mu\)
on \(B_{10}\). The last bound gives \(\mu(\overline B_1)\ge b_0\).

\emph{Step 1. The limiting measure on \(V\).}
Since \(V^\perp\) is one-dimensional, writing \(X=X_V+X_{V^\perp}\)
gives
\[
 \operatorname{dist}(X,V)^2|\nabla u_j|^2
 \le C\bigl(|\nabla u_j(X)[X]|^2+|X|^2|\pi_V\nabla u_j|^2\bigr).
\]
Integrating over \(B_{10}\) shows that \(\mu\) is supported on \(V\).
For \(e\in V\) and \(\phi\in C_c^\infty(B_{10})\), test
\eqref{eq:harmonic-and-stationary} with the field \(Y=\phi e\).
This gives
\[
 \int_{B_{10}}|\nabla u_j|^2\partial_e\phi\,\mathrm{d}X
   =2\int_{B_{10}}\langle \nabla u_j[e],\nabla u_j[\nabla\phi]\rangle\,\mathrm{d}X
   \to 0,
\]
by Cauchy--Schwarz and the bounds on \(\pi_V\nabla u_j\) and \(\nabla u_j\).
Thus the tangential distributional derivatives of \(\mu\) vanish.
Since \(V\cap B_{10}\) is connected, \(\mu\) is a constant multiple
of Lebesgue measure on this plane.

\emph{Step 2. A contradiction from small-energy regularity.}
For \(y\in\overline B_1\cap V\) and \(0<a<1\), we have
\(a^{-d}\mu(B_a(y))=O(a)\) because \(\dim V=d+1\).
Fix \(a\) so this quantity is \(<\epsilon_{\mathrm{reg}}/2\),
with \(\epsilon_{\mathrm{reg}}\) from \eqref{eq:small-energy-threshold}.
The spheres have
\(\mu\)-null boundary, so for each such \(y\)
\[
 \theta(u_j;y,a)\to a^{-d}\mu(B_a(y)).
\]
Select finitely many centers so that the smaller regularity balls
cover \(\overline B_1\cap V\). For large \(j\), the small-energy
derivative estimate on these balls gives \(|\nabla u_j|\le C\), with
\(C\) depending on \(m,{N}\) and \(a\). This is the
small-energy estimate used in Lemma~\ref{lem:shell-regularity}.
The resulting measure \(\mu\) is absolutely continuous on the cover.
Since it is supported on \(V\), its mass on \(\overline B_1\)
vanishes, contradicting \(\mu(\overline B_1)\ge b_0\).
\end{proof}

Comparing the ball energy with the heat energy of
Definition~\ref{def:heat-pinching}, the lower bound for \(\rho\)
on \([0,1/2]\) yields
\[
 \theta(q,s)\le C_\rho\vartheta(q,s),\quad
 C_\rho=\Bigl(\min_{[0,1/2]}\rho\Bigr)^{-1}.
\]
Fix \(E_\dagger>0\) with \(C_\rho E_\dagger<\epsilon_{\mathrm{reg}}\).
This gives small-energy regularity on a smaller concentric ball
whenever \(\vartheta(q,s)\le E_\dagger\).

\begin{definition}\label{def:covering-data}
Let \(W>10\), \(E_\dagger<E\le E_{\max}\), and \(\epsilon>0\).
Assume that \(u\) is stationary harmonic on \(B_{(2+Q_\rho)W}\),
with \(Q_\rho\) the support factor in
Definition~\ref{def:heat-pinching}. Let \(L\) be a linear \(d\)-plane,
and write \(X_L=\pi_LX\), \(X_\perp=\pi_{L^\perp}X\). The \emph{local covering data} require
\begin{equation}\label{eq:local-covering-data}
 \begin{gathered}
 \theta(q,s)\le E_0,\quad \vartheta(q,s)\le E
     \quad(q\in B_W,\ 0<s\le W),\\
 \int_{B_W}\bigl(|\pi_L\nabla u|^2+|\nabla u(X)[X]|^2\bigr)\,\mathrm{d}X\le\epsilon .
 \end{gathered}
\end{equation}

The last inequality in \eqref{eq:local-covering-data} is the
unmollified integral symmetry test used in the covering argument.
It controls the tangential and radial derivatives, the directions in
the heat-mollified \((d,\epsilon)\)-symmetry condition of
\cite[Definition~2.13]{NV}.

Fix the largest \emph{witness radius} \(0<r_{\mathrm w}\le1\), a parameter
used in this covering argument, and the energy decrement
\(0<\kappa<E_\dagger/4\). A \emph{high-energy center} is a point of \(B_8\) where the heat
energy exceeds \(E-\kappa\) at some radius at most \(r_{\mathrm w}\).
For each such center \(y\), let \(t_y\) be the infimum of these radii.
\begin{equation}\tag{\ref*{eq:local-covering-data}a}\label{eq:cap-witness-radii}
 \begin{aligned}
 \mathcal H&\coloneqq\{y\in B_8:\ \vartheta(y,t)>E-\kappa
                  \text{ for some }0<t\le r_{\mathrm w}\},\\
 t_y&\coloneqq\inf\{0<t\le r_{\mathrm w}:\vartheta(y,t)>E-\kappa\}
                \quad(y\in\mathcal H).
 \end{aligned}
\end{equation}
When \(\mathcal H\ne\varnothing\), project its centers to \(L\) and
define
\begin{equation}\tag{\ref*{eq:local-covering-data}b}\label{eq:cap-stopping-envelope}
 f(x)\coloneqq\inf_{y\in\mathcal H}\bigl(t_y+\ell|x-y_L|\bigr),
       \quad x\in L,\quad 0<13\ell<r_{\mathrm w} .
\end{equation}
\end{definition}

\begin{figure}[htbp]
\centering
\iflatexml
\includegraphics[width=\linewidth]{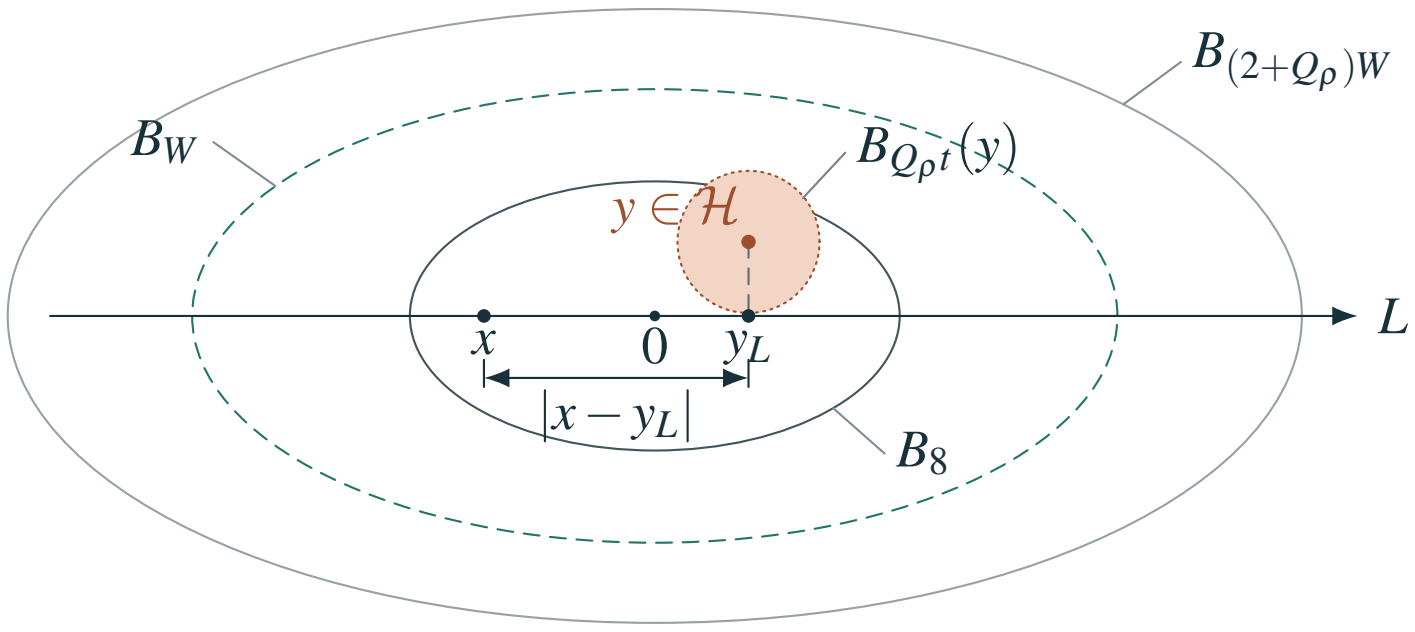}%
\else
\begin{tikzpicture}[annular figure,x=1cm,y=1cm,font=\small,line cap=round,line join=round]
 \draw[winInk!45] (0,0) ellipse (4.28 and 2.03);
 \draw[winTeal,densely dashed] (0,0) ellipse (3.06 and 1.50);
 \draw[winInk!82] (0,0) ellipse (1.62 and .89);
 \draw[thin,winInk!55] (3.10,1.40)--(3.48,1.68);
 \node[anchor=west,inner sep=2pt] at (3.48,1.68) {\(B_{(2+Q_\rho)W}\)};
 \draw[thin,winInk!55] (-2.51,.86)--(-2.92,1.15);
 \node[anchor=east,inner sep=2pt] at (-2.92,1.15) {\(B_W\)};
 \draw[thin,winInk!55] (1.18,-.61)--(1.52,-.91);
 \node[anchor=west,inner sep=2pt] at (1.52,-.91) {\(B_8\)};
 \draw[->] (-4.0,0) -- (4.65,0) node[right] {\(L\)};
 \fill (0,0) circle (1pt) node[below,inner sep=2pt] {\(0\)};
 \fill (-1.13,0) circle (1.28pt) node[below,inner sep=2.6pt] {\(x\)};
 \filldraw[fill=winBand,draw=winRust,densely dotted] (.62,.49) circle (.47);
 \draw[winInk!70,densely dashed] (.62,.49)--(.62,0);
 \fill (.62,0) circle (1.28pt) node[below,inner sep=2.6pt] {\(y_L\)};
 \fill[winRust] (.62,.49) circle (1.35pt)
   node[above left,inner sep=1.4pt] {\(y\in\mathcal H\)};
 \draw[thin,winInk!60] (.98,.78)--(1.26,1.08);
 \node[anchor=west,inner sep=2pt] at (1.26,1.08)
     {\(B_{Q_\rho t}(y)\)};
 \draw[thin] (-1.13,-.29)--(-1.13,-.47) (.62,-.29)--(.62,-.47);
 \draw[<->,thin] (-1.13,-.41)--(.62,-.41)
   node[midway,below,inner sep=2pt] {\(|x-y_L|\)};
\end{tikzpicture}
\fi
\caption{A heat test at \(y\in\mathcal H\) with witness radius \(t\)
and support in \(B_{Q_\rho t}(y)\). The projected separation
\(|x-y_L|\), weighted by \(\ell\), enters the stopping envelope
in \eqref{eq:cap-stopping-envelope}.}
\label{fig:local-covering-regions}
\end{figure}

A heat test at \(q\in B_W\) and \(s\le W\) has its support in
\(B_{(1+Q_\rho)W}\), inside the domain of \(u\).
At a center \(y\in\mathcal H\), a witness radius \(t\) satisfies the
heat threshold in \eqref{eq:cap-witness-radii}. The term this center
contributes to \(f(x)\) uses the distance from
\(y_L=\pi_Ly\) to \(x\in L\), as in Figure~\ref{fig:local-covering-regions}.

By \eqref{eq:cap-witness-radii} and monotonicity,
\(\vartheta(y,s)>E-\kappa\) for \(y\in\mathcal H\) and \(t_y<s\le W\).
The envelope \eqref{eq:cap-stopping-envelope} satisfies
\[
 \operatorname{Lip}f\le\ell,\quad f\le2r_{\mathrm w}\quad\text{on }B_5\cap L.
\]
For the second bound, any center of \(\mathcal H\) gives
\(t_y+\ell|x-y_L|\le r_{\mathrm w}+13\ell<2r_{\mathrm w}\).

High-energy centers stay near \(L\), and small radial energy at those
centers lets us compare their positions.

\begin{lemma}\label{lem:cap-centers}
Assume \eqref{eq:local-covering-data}, and let \(\mathcal H,t_y\)
be as defined in \eqref{eq:cap-witness-radii}. If \(W\ge30\),
\(0<\xi<1\), \(Q_\rho r_{\mathrm w}<\xi/4\), and \(\epsilon\) is
sufficiently small, then
\[
 |y_\perp|<\xi\quad(y\in\mathcal H).
\]
For the radial estimate, let \(b>0\), \(y\in\mathcal H\), and
\(s>0\) with \(t_y\le s\). If \(S\) is a fixed multiple of \(s\)
with \(S>\max\{1,b/2\}s\) and \(2S\le W\), then
\begin{equation}\label{eq:cap-pinching}
 \int_{B_{bs}(y)}|\nabla u(X)[X-y]|^2\,\mathrm{d}X\le C_b\kappa s^{d+2}
\end{equation}
The threshold for \(\epsilon\) in the localization depends only
on \(m,{N},\rho,\xi\). For a choice of \(S/s\) depending
only on \(b\), the constant \(C_b\) in \eqref{eq:cap-pinching}
depends only on \(m,b,\rho\).
\end{lemma}

\begin{proof}
We first locate the high-energy centers, then bound the radial
energy at those centers.

\emph{Localization.}
For \(W\ge30\), use \(X_\perp=X-X_L\) and the integral bound
in \eqref{eq:local-covering-data} to obtain
\[
 \int_{B_{30}}\bigl(|\pi_L\nabla u|^2+|\nabla u[X_\perp]|^2\bigr)\,\mathrm{d}X\le C\epsilon .
\]
Apply part~(ii) of Lemma~\ref{lem:chord-energy} with the plane \(L\), \(r=1\),
\(q_0=0\), and \(a=5\). It gives
\[
 \int_{B_{10}\cap\{|X_\perp|>\xi/2\}}|\nabla u|^2\,\mathrm{d}X
 \le C_\xi\epsilon.
\]
Each ball of radius \(\xi/8\) centered in
\(B_9\cap\{|X_\perp|\ge3\xi/4\}\) lies in this region. For small
\(\epsilon\), its normalized energy is below the small-energy
threshold. The gradient estimate used in Lemma~\ref{lem:shell-regularity}
gives
\[
 \sup_{B_9\cap\{|X_\perp|\ge3\xi/4\}}|\nabla u|
 \le C_{m,{N},\rho,\xi}\sqrt{\epsilon}.
\]

If \(y\in B_8\) has \(|y_\perp|\ge\xi\) and \(0<t\le r_{\mathrm w}\), the
kernel support \(B_{Q_\rho t}(y)\) lies in the region of this bound.
Since \(m-d=2\) and \(E-\kappa>3E_\dagger/4\), we have
\[
 \vartheta(y,t)
 \le Ct^2\sup_{B_{Q_\rho t}(y)}|\nabla u|^2
 \le C_{m,{N},\rho,\xi}\epsilon<E-\kappa
\]
for small enough \(\epsilon\). Thus \(y\notin\mathcal H\).

\emph{Pinching.}
For \(t\in[S,2S]\) and \(X\in B_{bs}(y)\), the inequality
\(S>bs/2\) puts \(|X-y|^2/(2t^2)\) in \([0,2]\), where
\(-\rho'\ge c_\rho>0\). Integrate \eqref{jet:heat-identity}
from \(S\) to \(2S\) with measure \(\mathrm{d}t/t\).
Since \(S>t_y\), the threshold \eqref{eq:cap-witness-radii}
and the ceiling \eqref{eq:local-covering-data} give
\[
 \kappa\ge\vartheta(y,2S)-\vartheta(y,S)
 \ge \frac{2c_\rho\log2}{(2S)^m}
        \int_{B_{bs}(y)}|\nabla u(X)[X-y]|^2\,\mathrm{d}X .
\]
This is \eqref{eq:cap-pinching}, since \(S/s\) is fixed and \(m=d+2\).
\end{proof}

The next lemma bounds the total \(d\)-content of balls with large
longitudinal energy. It also identifies the comparison balls where
that energy is small.

\begin{lemma}\label{lem:cap-axial}
Assume \eqref{eq:local-covering-data} and \(\mathcal H\ne\varnothing\).
Let \(f,\ell\) be as defined in \eqref{eq:cap-stopping-envelope}.
Let \(B\ge1\) and \(J\) be the local comparison factors, with
\(J\ge2B\) and \(J>4\). Assume
\(\epsilon_T>0\), \(0<a\le r_{\mathrm w}\), and \(\epsilon\le\epsilon_T r_{\mathrm w}^d\).
There are disjoint balls \(B_{t_j}(Z_j)\subset B_W\) with
\(\sum_j t_j^d\le\epsilon/\epsilon_T\). For \(x\in L\), set
\begin{equation}\tag{\ref*{eq:cap-axial}a}\label{eq:cap-stopping-maximum}
 \sigma(x)\coloneqq\sup_j(t_j-\ell|x-(Z_j)_L|)_+,\quad
 p(x)\coloneqq\max(f(x),\sigma(x),a),
\end{equation}
with \(\sigma=0\) for an empty family. Then \(p\) is
\(\ell\)-Lipschitz, with \(p\le2r_{\mathrm w}\) on \(B_5\cap L\).
If \(s\ge p(x)\), \(|Z_L-x|\le Bs\), and \(B_{Js}(Z)\subset B_W\),
then
\begin{equation}\label{eq:cap-axial}
 \int_{B_{Js}(Z)}|\pi_L\nabla u|^2\,\mathrm{d}X\le\epsilon_T(Js)^d .
\end{equation}
\end{lemma}

\begin{proof}
We select disjoint balls with large axial energy. The stopping
radius then excludes every remaining comparison ball with large axial energy.

Call a ball \(B_t(Z)\subset B_W\) \emph{bad} when
\[
 \int_{B_t(Z)}|\pi_L\nabla u|^2\,\mathrm{d}X>\epsilon_T t^d.
\]
Select a maximal disjoint subfamily in decreasing dyadic radius
classes. Each bad ball \(B_t(Z)\) then meets a selected ball
\(B_{t_j}(Z_j)\) with \(t_j\ge t/2\).
Disjointness and \eqref{eq:local-covering-data} give
\[
 \sum_j t_j^d\le\epsilon/\epsilon_T\le r_{\mathrm w}^d.
\]
In particular \(\sigma\le r_{\mathrm w}\). Each term in the maximum
\eqref{eq:cap-stopping-maximum} is \(\ell\)-Lipschitz and bounded
by \(2r_{\mathrm w}\) on \(B_5\cap L\).

Suppose \(B_{Js}(Z)\) is bad. It meets a selected ball with
\(t_j\ge Js/2\), and hence
\[
 |(Z_j)_L-x|\le Bs+Js+t_j\le\left(\frac{2B}{J}+3\right)t_j .
\]
Since \(J\ge2B\) and \(\ell<1/13\) by
\eqref{eq:cap-stopping-envelope}, the selected ball gives
\[
 \sigma(x)\ge(1-4\ell)t_j\ge t_j/2>s ,
\]
where \(t_j/2>s\) follows from \(t_j\ge Js/2\) and \(J>4\).
This contradicts \(p(x)\le s\).
\end{proof}

A large transverse separation of two high-energy centers would
supply the additional direction excluded by Lemma~\ref{lem:extra-translation}.

\begin{lemma}\label{lem:cap-direction}
Assume \eqref{eq:local-covering-data} and the conditions of
Lemma~\ref{lem:cap-axial}, with \(J\ge10\). Let \(\mathcal H,t_y\)
and \(p\) be as defined in \eqref{eq:cap-witness-radii} and
\eqref{eq:cap-stopping-maximum}. Fix \(x\in B_4\cap L\) and
write \(p=p(x)\). Let \(x_i,x_j\in L\) satisfy
\(|x_i-x|,|x_j-x|\le p\). Choose \(y_i,y_j\in\mathcal H\) with
\begin{equation}\label{eq:cap-center-choice}
 t_{y_i}+\ell|x_i-(y_i)_L|\le2p(x_i)
\end{equation}
Require \eqref{eq:cap-center-choice} at \(x_j\) as well, with
\(i\) replaced by \(j\).
Fix \(\alpha>0\) and set \(C_1\coloneqq\max\{10,6Q_\rho+1\}\) and
\(s_{\max}\coloneqq C_1(16+2r_{\mathrm w}/\ell)\). Assume
\(W>\max\{22s_{\max},8+Js_{\max}\}\).
If \(\kappa,\epsilon_T\) are sufficiently small, then
\begin{equation*}\tag{\ref*{eq:cap-center-choice}a}\label{eq:cap-transverse-direction}
 |(y_i-y_j)_\perp|<\alpha\left(|y_i-y_j|+\frac{p}{\ell}\right).
\end{equation*}
The lower bound on \(W\) depends on \(m,J,\ell,r_{\mathrm w},\rho\).
The smallness thresholds for \(\kappa,\epsilon_T\) depend on
\(m,{N},E_0,\rho,\alpha,J\), uniformly in \(a,E\).
\end{lemma}

\begin{proof}
If the transverse bound fails, the two radial tests give an extra
direction, contradicting Lemma~\ref{lem:extra-translation}.
We compare the radial energies at \(y_i\) and \(y_j\) on one ball.
The Lipschitz bound on \(p\) and \eqref{eq:cap-center-choice} give
\[
 t_{y_i},t_{y_j}\le3p,\quad
 |(y_i)_L-x|,\ |(y_j)_L-x|\le3p/\ell .
\]
Set \(s\coloneqq C_1(|y_i-y_j|+p/\ell)\). Then
\[
 |y_i-y_j|\le s/10,\quad t_{y_i},t_{y_j}<s/(2Q_\rho).
\]
We have \(s\le s_{\max}\). With \(S=11s\) in
\eqref{eq:cap-pinching}, the bound on \(W\) gives \(2S\le W\)
and \(8+Js<W\), independently of \(a,E\).
The kernel at \(s/(2Q_\rho)\) is supported in \(B_{s/2}(y_i)\).
Since \(s/(2Q_\rho)>t_{y_i}\), its heat energy exceeds \(E-\kappa\).
Thus
\[
 \int_{B_s(y_i)}|\nabla u|^2\,\mathrm{d}X\ge cE_\dagger s^d.
\]
Suppose \eqref{eq:cap-transverse-direction} fails. We have
\(B_{10s}(y_i)\subset B_{11s}(y_j)\), so \eqref{eq:cap-pinching}
with \(b=11\) bounds both radial energies on \(B_{10s}(y_i)\).
For \(Z=y_i\), the earlier bound and the choice of \(s\) give
\[
 |Z_L-x|\le3p/\ell\le3s/C_1\le Bs,\quad s\ge C_1p/\ell\ge p(x).
\]
Hence \eqref{eq:cap-axial} on \(B_{Js}(y_i)\) bounds the axial
energy on \(B_{10s}(y_i)\).

The assumed failure of the transverse estimate gives
\[
 |(y_i-y_j)_\perp|\ge \alpha s/C_1>0.
\]
Write \(e=(y_i-y_j)_\perp/|(y_i-y_j)_\perp|\).
Linearity gives
\[
 |(y_i-y_j)_\perp|\nabla u[e]
   =\nabla u[X-y_j]-\nabla u[X-y_i]-\nabla u[(y_i-y_j)_L].
\]
The axial bound controls the last term. Dividing by the normal
separation and using the radial bounds gives
\[
 \int_{B_{10s}(y_i)} |\nabla u[e]|^2\,\mathrm{d}X
     \le C_\alpha(\kappa+\epsilon_T)s^d .
\]
For \(v(Y)=u(y_i+sY)\) on \(B_{10}\), write \(X=y_i+sY\).
Then \(\nabla v(Y)[Y]=\nabla u(X)[X-y_i]\) and \(\pi_{L+\R e}\nabla v=s\pi_{L+\R e}\nabla u\).
The corresponding integral factors are \(s^{-m}\) and \(s^{-d}\).
Hence the sum of the rescaled derivative integrals is
\(\le C(\kappa+\epsilon_T)\), where \(C\) depends only on \(m,\rho,
\alpha,J\). The rescaled hard-ball energy on \(B_{10}\) is
\(\le10^d E_0\) by \eqref{eq:local-covering-data}, since \(10s\le W\).
Choose \(b_0=cE_\dagger\) in
Lemma~\ref{lem:extra-translation} and take
\(C(\kappa+\epsilon_T)<b_1\) from that lemma. The lower energy
bound on \(B_s(y_i)\) gives the contradiction.
\end{proof}

For the graph construction we need the normal separation on the
local scale \(p\). The choices in \eqref{eq:cap-center-choice}
give \(|(y_i-y_j)_L|\le6p/\ell\). Thus \eqref{eq:cap-transverse-direction}
and the triangle inequality imply
\((1-\alpha)|(y_i-y_j)_\perp|\le7\alpha p/\ell\).
For any \(\varepsilon_h>0\), choose \(0<\alpha\le1/2\) with
\(14\alpha\le\ell\varepsilon_h\). With the thresholds of
Lemma~\ref{lem:cap-direction} for this choice, uniformly in \(a,E\),
\begin{equation}\label{eq:cap-witness}
                    |(y_i-y_j)_\perp|\le\varepsilon_h p.
\end{equation}

The nearby witnesses can now be averaged to produce a smooth
graph and stopping radius.

\begin{lemma}\label{lem:cap-graph}
Assume the localization of Lemma~\ref{lem:cap-centers} and the
height comparison \eqref{eq:cap-witness}. Let \(p\) be the
stopping function in \eqref{eq:cap-stopping-maximum}.
Here \(\xi\) is the localization radius and \(\varepsilon_h\) is the
constant in \eqref{eq:cap-witness}. For \(A>6\), there are smooth maps
\(\graphheight :B_4\cap L\to L^\perp\) and
\(\stopgraph :B_4\cap L\to(0,\infty)\) with
\begin{equation}\label{eq:cap-radius-comparison}
          \frac{Ap(x)}{2}\le \stopgraph (x)\le 2Ap(x).
\end{equation}
The size and slope bounds are
\begin{equation}\tag{\ref*{eq:cap-radius-comparison}a}\label{eq:cap-graph-derivatives}
 |\graphheight |\le\xi,\quad \stopgraph \le4Ar_{\mathrm w},\quad |D\graphheight |\le CA\varepsilon_h,\quad |D\stopgraph |\le CA^2\ell .
\end{equation}
At each \(x\), one center \(y_i\) in the average satisfies
\begin{equation}\tag{\ref*{eq:cap-radius-comparison}b}\label{eq:cap-graph-witness}
 t_{y_i}\le3p(x),\quad |(y_i)_L-x|\le Cp(x)/\ell,\quad
 |(y_i)_\perp-\graphheight (x)|\le\varepsilon_h p(x).
\end{equation}
The constants \(C\) in \eqref{eq:cap-graph-derivatives} and
\eqref{eq:cap-graph-witness} depend only on \(m\).
\end{lemma}

\begin{proof}
We build a partition at the stopping scale and average the witness
data. We then estimate derivatives and transfer the witness bounds.

\emph{Partition at the stopping scale.}
Select disjoint balls \(B_{p(x_i)/100}(x_i)\) with centers in
\(B_4\cap L\) whose fivefold dilates cover it. Take smooth bumps
equal to one on the fivefold dilates and supported in the tenfold
dilates. Divide each bump by their sum to obtain a partition of
unity \(\chi_i\).

On \(\operatorname{supp}\chi_i\), \(|x_i-x|\le p(x_i)/10\).
Since \(\operatorname{Lip}p\le\ell\), we have \(p(x_i)\sim p(x)\)
and \(|x_i-x|\le p(x)\). Disjointness of the original balls
bounds the overlap. Therefore
\[
 |D\chi_i(x)|\le C/p(x).
\]
Choose \(y_i\) by \eqref{eq:cap-center-choice} and set
\[
 \graphheight (x)\coloneqq\sum_i\chi_i(x)(y_i)_\perp,\quad
 \stopgraph (x)\coloneqq A\sum_i\chi_i(x)p(x_i).
\]
The partition of unity and \(|p(x_i)-p(x)|\le\ell p(x)\)
on each support give \eqref{eq:cap-radius-comparison}. These
also give \(\stopgraph \le4Ar_{\mathrm w}\) since \(p(x_i)\le2r_{\mathrm w}\).

\emph{Derivatives and witness bounds.}
Fix a support index \(i_0\) at \(x\). Since \(\sum_iD\chi_i=0\),
we may subtract \((y_{i_0})_\perp\) and \(p(x_{i_0})\) in the
differentiated sums for \(\graphheight ,\stopgraph \), respectively.
By \eqref{eq:cap-witness}, \(\operatorname{Lip}p\le\ell\), and the
bounds on the partition and its overlap, we have
\[
 |D\graphheight (x)|\le C\varepsilon_h,\quad |D\stopgraph (x)|\le CA\ell .
\]
Also \(|\graphheight |\le\xi\) because all the witness
heights have norm \(\le\xi\).
The height comparison in \eqref{eq:cap-witness} gives
\[
 |(y_i)_\perp-\graphheight (x)|\le\varepsilon_h p(x)\quad(\chi_i(x)>0).
\]
Finally \(p(x_i)\le(1+\ell)p(x)\) and \eqref{eq:cap-center-choice}
give the threshold and axial-distance bounds in
\eqref{eq:cap-graph-witness}.
\end{proof}

The graph and stopping radius have the required geometry.
It remains to check pinching and positive density on the graph.

Assume \eqref{eq:local-covering-data} and the hypotheses of
Lemma~\ref{lem:cap-graph}. Let \(\graphheight ,\stopgraph \) be the functions in that
lemma, and fix \(0<\delta\le1/2\) with \(\xi+4Ar_{\mathrm w}<\delta/2\).
Let \(C_{\mathrm{wit}}\) be the constant in
\eqref{eq:cap-graph-witness} and set
\(b_\ell\coloneqq Q_\rho+C_{\mathrm{wit}}/\ell+1\). Choose
\begin{equation*}\tag{\ref*{eq:cap-radius-comparison}c}\label{eq:cap-annulus-radii}
 B\ge C_{\mathrm{wit}}/\ell,\quad
 J\ge\max\{2B,10,Q_\rho\},\quad W>\max\{8+20J,40b_\ell\}.
\end{equation*}
Assume also
\begin{equation*}\tag{\ref*{eq:cap-radius-comparison}d}\label{eq:cap-annulus-smallness}
 \begin{aligned}
 C(A\varepsilon_h+A^2\ell)&\le\delta/2,\\
 C_\ell(\kappa+\epsilon_T)+C\varepsilon_h^2 E_0&<\delta,\\
 C_\ell\sqrt{E_0\epsilon_T}+C\varepsilon_h E_0&\le E_\dagger/2 .
 \end{aligned}
\end{equation*}
Here \(C\ge1\) can be chosen in terms of \(m,\rho\), and \(C_\ell\)
also uses \(A,\ell,J\). Thus \(\ell,\varepsilon_h\) can be fixed before
\(B,J\), and \(\kappa,\epsilon_T\) can be reduced after \(J\) is
fixed, also meeting the thresholds of the height comparison \eqref{eq:cap-witness}.

\begin{lemma}\label{lem:cap-annulus}
Under the preceding hypotheses, including \eqref{eq:cap-annulus-radii}
and \eqref{eq:cap-annulus-smallness}, the graph of \(\graphheight \) and the stopping function \(\stopgraph \) give annular
data in the sense of Definition~\ref{def:annular-data}, with
\(\epsilon_0^{\mathrm{ann}}=E_\dagger/4\) and \(\Lambda_*=E_0\).
The choices are uniform in \(a,E\).
\end{lemma}

\begin{proof}
We first verify the graph bounds, then estimate the pinching and
lower density on the graph.

The size and slope bounds in \eqref{eq:cap-graph-derivatives},
together with \eqref{eq:cap-annulus-smallness}, give the geometric
conditions in \eqref{jet:annular-data}.
Fix \(x\in B_4\cap L\) and set \(q\coloneqq(x,\graphheight (x))\).
We verify pinching and the lower density bound at \(q\).

\emph{Pinching.}
Let \(\stopgraph (x)\le r\le20\). Choose \(y_i\) as in
\eqref{eq:cap-graph-witness}. Using \eqref{eq:cap-radius-comparison}
and \(A>6\), we have
\[
 |(y_i-q)_L|\le\frac{Cp}{\ell},\quad
 |(y_i-q)_\perp|\le\varepsilon_h p,\quad t_{y_i}\le3p<r.
\]
In the monotonicity formula use
\[
 X-q=(X-y_i)+(y_i-q)_L+(y_i-q)_\perp .
\]
The displacement bounds and \(p\le2r/A\), with \(\varepsilon_h\le1\)
by \eqref{eq:cap-annulus-smallness}, give
\[
 B_{Q_\rho r}(q)\subset B_{b_\ell r}(y_i).
\]
In \eqref{jet:heat-identity}, bound the square by three times the
sum of the squared terms. Equation \eqref{eq:cap-pinching} at
\(y_i\), with \(S=b_\ell r\), bounds the radial term by
\eqref{eq:cap-annulus-radii}. For the axial term, set \(s=r\)
and \(Z=q\) in \eqref{eq:cap-axial}. Here \(r\ge \stopgraph (x)>p\)
and \(Z_L=x\). By \eqref{eq:cap-annulus-radii} the ball
\(B_{Jr}(q)\) contains the heat support and lies in \(B_W\)
because \(q\in B_8\) and \(r\le20\).
For the normal term, \eqref{eq:cap-graph-witness} bounds the
displacement by \(\varepsilon_h p\le 2\varepsilon_h r/A\). Its square offsets
the factor \(r^{-2}\) in \(r^{-m}=r^{-d-2}\) in
\eqref{jet:heat-identity}. The hard-ball
ceiling \eqref{eq:local-covering-data} then gives
\[
 r\partial_r\vartheta(q,r)
 \le C_\ell(\kappa+\epsilon_T)+C\varepsilon_h^2E_0<\delta
\]
by \eqref{eq:cap-annulus-smallness}.

\emph{Lower density.}
Fix \(r=\stopgraph(x)\). Since \(r>t_{y_i}\) by
\eqref{eq:cap-radius-comparison} and \eqref{eq:cap-graph-witness},
\eqref{eq:cap-witness-radii} and monotonicity give
\(\vartheta(y_i,r)>E-\kappa\).

Move the center from \(y_i\) to \((x,(y_i)_\perp)\) in \(L\)
and then to \(q\) in \(L^\perp\). The first path has length
\(\le Cp/\ell\) by \eqref{eq:cap-graph-witness}. It satisfies
\(|Z_L-x|\le Br\) at each center \(Z\) by
\eqref{eq:cap-radius-comparison} and \eqref{eq:cap-annulus-radii}.
Both segments lie in \(B_8\), and \(r\le20\). At each
center \(Z\), \eqref{eq:cap-annulus-radii} gives
\(B_{Q_\rho r}(Z)\subset B_{Jr}(Z)\subset B_W\).
The hard-ball bound \eqref{eq:local-covering-data} gives
\(\theta(Z,Q_\rho r)\le E_0\), and \eqref{eq:cap-axial}
at \(s=r\) controls the tangential energy on the kernel ball.

For the normal segment, differentiating the translated heat kernel
gives \(|\nabla_Z\vartheta(Z,r)|\le C_{m,\rho}E_0/r\). For a unit vector \(e\in L\), testing stationarity
with \(\rho_r(X-Z)e\) gives the sharper identity
\[
 \partial_e\vartheta(Z,r)
 =-2r^2\int\langle\nabla u[e],\nabla u[\nabla\rho_r(X-Z)]\rangle\,\mathrm dX .
\]
Here \(\rho_r\) is the scaled heat kernel of
Definition~\ref{def:heat-pinching}. Since \(|\nabla\rho_r|\le Cr^{-m-1}\),
Cauchy--Schwarz bounds the derivative by
\(C_{m,\rho}r^{-1}(E_0 r^{-d}\int_{B_{Q_\rho r}(Z)}|\pi_L\nabla u|^2)^{1/2}\).
Integrate this bound along the tangential segment and the full
gradient bound along the normal segment of length \(\le\varepsilon_h p\).
The changes in heat energy are bounded by \(C_\ell\sqrt{E_0\epsilon_T}\)
and \(C\varepsilon_h E_0\), respectively. Hence
\[
 \vartheta(q,r)\ge E-\kappa-C_\ell\sqrt{E_0\epsilon_T}-C\varepsilon_h E_0
                 \ge \frac{E_\dagger}{4}
\]
by \eqref{eq:cap-annulus-smallness} and \(\kappa<E_\dagger/4\).
\end{proof}

\begin{proof}[Proof of Proposition~\ref{prop:intro-cover}]
We first fix the comparison parameters. If \(\mathcal H=\varnothing\),
we use a cover at one radius. If \(\mathcal H\ne\varnothing\), we
combine the annular estimate with the cover of the stopped core.

\emph{Parameter choices.}
Rotate so that \(L=\R^d\times\{0\}\). Fix \(A>6\) and
choose \(\eta>0\) with \(16A\eta<1/10\). Apply Proposition~\ref{prop:annular-hessian}
with \(\epsilon_0^{\mathrm{ann}}=E_\dagger/4\) and \(\eta_*=\eta\) to determine the
admissible size of \(\delta\). Take \(\delta\le\min(\delta_*,1/2)\).
Choose \(\xi,r_{\mathrm w}\) with
\[
 \xi+4Ar_{\mathrm w}<\delta/2,\quad Q_\rho r_{\mathrm w}<\xi/4,\quad 0<r_{\mathrm w}\le1 .
\]
Next choose \(\ell,\varepsilon_h\) with \(0<13\ell<r_{\mathrm w}\) and with the
bounds on \(\ell,\varepsilon_h\) in \eqref{eq:cap-annulus-smallness}.
Take \(0<\alpha\le1/2\) with \(14\alpha\le\ell\varepsilon_h\).
Choose \(B\) and \(J\) by the first two inequalities in
\eqref{eq:cap-annulus-radii}, taking \(C_{\mathrm{wit}}\ge1\).

With \(J\) fixed, choose \(\kappa,\epsilon_T\) to satisfy
\eqref{eq:cap-annulus-smallness}, \(\kappa<E_\dagger/4\),
and the threshold in the height comparison \eqref{eq:cap-witness}.
Take \(W\ge30\) with the lower bounds in
Lemma~\ref{lem:cap-direction} and \eqref{eq:cap-annulus-radii}.
Finally choose \(\epsilon\) below the localization threshold
of Lemma~\ref{lem:cap-centers} and with
\[
 \epsilon\le\epsilon_T r_{\mathrm w}^d,\quad
 C_\ell\epsilon/\epsilon_T\le\zeta,\quad
 C_\ell(\epsilon/\epsilon_T)^{1/d}<1 .
\]

\emph{The cover.}
If \(\mathcal H=\varnothing\), cover \(B_{1/2}\) by
\(\le C_mr_{\mathrm w}^{-m}\) balls of radius \(r_{\mathrm w}/10\) centered there.
Their total \(d\)-content is \(\le C_mr_{\mathrm w}^{-2}\). The centers of
their heat tests are in \(B_8\), and the radii are in \((0,r_{\mathrm w}]\).
Since \(\mathcal H\) is empty, \eqref{eq:cap-witness-radii} gives
the ceiling \(E-\kappa\) on all these tests.

If \(\mathcal H\ne\varnothing\), Lemmas~\ref{lem:cap-centers}
through \ref{lem:cap-annulus} give the annular data.
Proposition~\ref{prop:annular-hessian} bounds the Hessian on
\(B_{1/2}\cap\{\mathcal D(X)\ge\eta \stopgraph (x)\}\) by \eqref{eq:neckresult}.
There \(\mathcal D>0\) because \eqref{eq:cap-radius-comparison} and
\eqref{eq:cap-stopping-maximum} give \(\stopgraph \ge Aa/2>0\).
It remains to cover the stopped core. By \eqref{eq:cap-stopping-maximum}
there are three possibilities for the stopping scale,
\[
 p(x)=f(x),\quad p(x)=\sigma(x)>f(x),\quad
 p(x)=a>\max\{f(x),\sigma(x)\}.
\]
These cases include ties by giving priority to \(f\), then to \(\sigma\).

\noindent\emph{Case I. \(p(x)=f(x)\).}
Select disjoint disks in \(L\) of radii \(\eta \stopgraph (x)\). Each
original disk of radius \(r_{\mathrm{disk}}\) meets a selected one
of radius \(r_{\mathrm{sel}}\ge r_{\mathrm{disk}}/2\).
The slope bound shows that the corresponding eightfold physical
balls cover this part of the core. Disjointness of the disks
bounds the sum of the \(d\)-th powers of their radii.

At a selected center, \eqref{eq:cap-radius-comparison} gives
\[
 s\le16A\eta f(x)<f(x)/10.
\]
Suppose \(q'\in B_{2s}((x,\graphheight (x)))\)
has \(\vartheta(q',t)>E-\kappa\) for some \(0<t\le s\).
Since \(q'\in B_8\) and \(s<r_{\mathrm w}\), \eqref{eq:cap-witness-radii}
gives \(q'\in\mathcal H\) and \(t_{q'}\le s\). By
\eqref{eq:cap-stopping-envelope},
\[
 f(x)\le t_{q'}+\ell |x-(q')_L|\le(1+2\ell)s<f(x).
\]

\noindent\emph{Case II. \(p(x)=\sigma(x)>f(x)\).}
Choose \(j\) with \(t_j-\ell|x-(Z_j)_L|\ge\sigma(x)/2\).
Then
\[
 |x-(Z_j)_L|\le t_j/\ell,\quad \eta \stopgraph (x)\le4A\eta t_j .
\]
These bounds and the
graph slope bound show that one ball of radius \(C_\ell t_j\),
centered at any graph point assigned to \(j\), covers the part
assigned to \(j\). The bound for the selected balls in
Lemma~\ref{lem:cap-axial} gives
\[
 \sum_j(C_\ell t_j)^d\le C_\ell\epsilon/\epsilon_T,
 \quad C_\ell t_j\le C_\ell(\epsilon/\epsilon_T)^{1/d}.
\]

\noindent\emph{Case III. \(p(x)=a>\max\{f(x),\sigma(x)\}\).}
Equation \eqref{eq:cap-radius-comparison} gives \(\eta \stopgraph (x)\le2A\eta a\).
The normal fibers have dimension
two, giving a volume bound \(Ca^2\).

The first family has total \(d\)-content bounded by a dimensional constant, the
second has \(d\)-content at most \(C_\ell\epsilon/\epsilon_T\le\zeta\),
and the remainder has volume at most \(C_m a^2\). The balls may be
centered at the assigned graph points over the projection of the
core in \(B_{1/2}\), hence in \(B_1\) by the graph height bound.
The first family has radii below \(r_{\mathrm w}\). For the second use
\eqref{eq:cap-axial} and the choice \(C_\ell(\epsilon/\epsilon_T)^{1/d}<1\).
\end{proof}

The parameter \(a\) can be chosen after \(\kappa,\zeta\).
This allows the volume error to be made small at any fixed Hessian
truncation height.

\subsection{Approximately symmetric balls at concentration points}
\label{subsec:concentration}

For sequences \(u_j:B_{R_*}\to{N}\) in the energy class of
Definition~\ref{def:energy-ceiling}, we find rescalings with the
small radial and axial energies in \eqref{eq:local-covering-data}.

\begin{definition}\label{def:energy-ceiling}
Fix \(R_*>4+2Q_\rho\). The class \(\mathcal C(E)\) with \emph{heat-energy ceiling} \(E\) consists of
stationary harmonic maps \(u\) on \(B_{R_*}\) with
\[
 \theta(u;x,t)\le E_0\quad\text{for }B_t(x)\subset B_{R_*},
\]
and
\[
 \vartheta(u;x,t)\le E\quad (x\in B_2,\ 0<t\le1).
\]
\end{definition}

The kernel in Definition~\ref{def:heat-pinching} at \((x,t)\)
is supported in \(B_{Q_\rho t}(x)\). The hard-ball bound of
Definition~\ref{def:energy-ceiling} gives
\[
 \vartheta(x,t)\le \|\rho\|_{L^\infty([0,\infty))}Q_\rho^d E_0
 \quad (x\in B_2,\ 0<t\le1).
\]
Choose the fixed upper heat-energy ceiling by
\begin{equation}\tag{\ref*{eq:local-covering-data}c}\label{eq:global-heat-ceiling}
 E_{\max}\ge \|\rho\|_{L^\infty([0,\infty))}Q_\rho^d E_0 .
\end{equation}

For \(u\in\mathcal C(E)\), take
\[
 0<s\le1,\quad B_{2s}(y)\subset B_2,\quad
 B_{R_*s}(y)\subset B_{R_*}.
\]
Set \(v(Y)\coloneqq u(y+sY)\) on
\(B_{R_*}\). Its normalized energies satisfy
\[
 \theta(v;q,t)=\theta(u;y+sq,st),\quad
 \vartheta(v;q,t)=\vartheta(u;y+sq,st).
\]
Thus the hard-ball bound \(\theta\le E_0\) and the heat ceiling
\(\vartheta\le E\) of Definition~\ref{def:energy-ceiling} pass to \(v\).

The concentration set provides the measure for the packing
argument and locates the region of uniform smoothness.

\begin{lemma}\label{lem:limit-concentration}
Let \(u_j\in\mathcal C(E)\) with \(\mathcal C(E)\) as defined in
Definition~\ref{def:energy-ceiling}. After passing to a subsequence,
the maps have a weak \(W^{1,2}_{\mathrm{loc}}\) limit \(u_\infty\)
and the energy measures \(\mu_j\coloneqq |\nabla u_j|^2\,\mathrm{d}X\)
converge weakly to a measure \(\mu\) on \(B_{R_*}\).
With the small-energy threshold \(\epsilon_{\mathrm{reg}}\) from
\eqref{eq:small-energy-threshold}, set
\[
 {S}\coloneqq\left\{x\in B_{3/2}:
 \lim_{t\downarrow0}t^{-d}\mu(B_t(x))\ge\epsilon_{\mathrm{reg}}\right\}.
\]
The set \({S}\) is
relatively closed, \(d\)-rectifiable, and has finite \(\mathcal H^d\)-measure.
On \(B_{3/2}\), the defect measure has the representation
\[
 \bigl(\mu-|\nabla u_\infty|^2\,\mathrm{d}X\bigr)\lfloor B_{3/2}
   =e\mathcal H^d\lfloor S,
\]
where \(e\) is bounded below by a positive constant almost everywhere.
For each \(x\in S\) and all sufficiently small \(t\), we have
\[
 \mu(B_t(x))\ge c t^d
\]
with \(c>0\) depending only on \(m,{N}\), as does the lower
bound for \(e\). On each compact \(K\subset B_{3/2}\setminus S\)
the maps \(u_j\) are smooth for all sufficiently large \(j\), with
\[
 \sup_K|\nabla^2 u_j|\le C_{K,\mu,m,{N}}.
\]
\end{lemma}

\begin{proof}
To apply Lin's Lemmas 1.5--1.6 and Theorem C \cite{Lin}, set
\(\widetilde u_j(Y)=u_j(3Y/2)\). These maps are stationary
harmonic on \(B_2\), and the hard-ball bound gives
\[
 \int_{B_2}|D\widetilde u_j|^2\,\mathrm{d}Y
  =(3/2)^{-d}\int_{B_3}|\nabla u_j|^2\,\mathrm{d}X\le2^dE_0 .
\]
Lin's \(B_1\) corresponds to \(B_{3/2}\). At continuity radii
the normalized energies converge to the normalized masses of \(\mu\).
By monotonicity, Lin's concentration set in the original coordinates
is defined by limiting density at least \(\epsilon_{\mathrm{Lin}}\).
If the density is below \(\epsilon_{\mathrm{Lin}}\), choose a
continuity radius \(t>0\) with \(B_t(x)\subset\!\subset B_{3/2}\) at which
the normalized mass is below that threshold. For large \(j\),
the gradient bound used in Lin's Lemma~1.5 applies on \(B_{t/2}(x)\)
with a bound uniform in \(j\). The limit measure has bounded
density there, so \(s^{-d}\mu(B_s(x))\le Cs^2\) for \(0<s<t/2\).
Thus the positive threshold \(\epsilon_{\mathrm{reg}}\) in
\eqref{eq:small-energy-threshold} defines the same set \({S}\).
Scaling back gives the stated measure representation and density
bounds.

At \(x\in B_{3/2}\setminus S\), choose \(t>0\) with
\(\mu(\partial B_t(x))=0\)
and \(t^{-d}\mu(B_t(x))<\epsilon_{\mathrm{reg}}\).
Weak convergence gives \(\theta(u_j;x,t)<\epsilon_{\mathrm{reg}}\)
for large \(j\). Small-energy regularity gives smoothness and
a uniform Hessian bound on a smaller ball. A finite subcover gives
the stated bound on each compact subset.
\end{proof}

\begin{lemma}\label{lem:symmetric-cover}
Let \(u_j\in\mathcal C(E)\), with \(\mathcal C(E)\) as defined in
Definition~\ref{def:energy-ceiling}. Fix \(W>1\), \(\epsilon>0\), and \(r_*>0\). After passing to a subsequence,
there are finitely many balls \(B_{s_i/2}(x_i)\) and
\(B_{t_k}(y_k)\), with centers in \(B_{5/4}\) and
\(s_i,t_k<r_*\), for which
\[
 \sum_i s_i^d\le C_{\rm pack},\quad \sum_k t_k^d<\epsilon .
\]
The constant \(C_{\rm pack}\) depends only on \(m,{N},E_0\).
For all large \(j\) the maps \(u_j(x_i+s_i\,\cdot)\) satisfy the
integral bound \eqref{eq:flat-linear-energy} for fixed planes \(L_i\).
On the compact set \(K\) of \(\overline B_1\) left outside these
balls, the maps \(u_j\) are smooth and
\(\sup_K|\nabla^2 u_j|\le C_{K,\mu,m,{N}}\).
The cover and starting index may depend on the sequence and
on \(W,\epsilon,r_*\). The Hessian bound uses the
remaining compact set and the limit measure, as in
Lemma~\ref{lem:limit-concentration}.
\end{lemma}

\begin{proof}
Pass to the subsequence of Lemma~\ref{lem:limit-concentration}
and denote its concentration set by \(S\).
At \(\mathcal H^d\)-almost every \(x\in S\) there is a \(d\)-plane
\(L\) with the following property. For \(W>1\), \(\epsilon>0\),
and each sufficiently small fixed \(s>0\), the maps
\(v_j(X)\coloneqq u_j(x+sX)\) satisfy
\begin{equation}\label{eq:flat-linear-energy}
 \int_{B_W}\bigl(|\pi_L\nabla v_j|^2+|\nabla v_j(X)[X]|^2\bigr)\,\mathrm{d}X<\epsilon
\end{equation}
for all sufficiently large \(j\).
The upper threshold for \(s\) depends on \(x,\mu,W,\epsilon\)
and the fixed \(m,\rho,R_*\). The starting index may also depend
on the sequence and the fixed \(s\).

At \(\mathcal H^d\)-almost every \(x\in S\), the measures
\(s^{-d}\mu(x+s\,\cdot)\) tend to a positive multiple of
\(\mathcal H^d\lfloor L\) for a \(d\)-plane \(L\). For each fixed \(s\),
the measures of \(v_j\) are \(s^{-d}\mu_j(x+s\,\cdot)\) and
converge weakly to \(s^{-d}\mu(x+s\,\cdot)\) wherever the maps
are defined. The tangent measure assertion uses
rectifiability, differentiation of \(e\), and the vanishing
\(d\)-density of the absolutely continuous part at
\(\mathcal H^d\)-almost every point of \({S}\).

\emph{Radial tests at \(d+1\) centers.}
Let \(e_1,\ldots,e_d\) be an orthonormal basis of \(L\) and \(e_0=0\).
Fix \(b>W+1\), and take \(s(1+Q_\rho b)<3/2-|x|\) so the
tests are contained in \(B_{3/2}\).
Differentiating the heat average in Definition~\ref{def:heat-pinching}
shows that \(\pinch{e_i}{b}\) for \(v_j\) integrates the kernel
\[
 b^{-d}\bigl(-d\rho(\zeta)-2\zeta\rho'(\zeta)\bigr),
 \qquad \zeta=|X-e_i|^2/(2b^2),
\]
against the energy measure of \(v_j\). This continuous, compactly
supported kernel also pairs with the rescaled weak and tangent
measures. Its integral against the flat tangent
measure is zero because dilation about \(e_i\in L\) leaves
the normalized heat average constant.

For \(X\in B_W\), we have \(|X-e_i|<b\), so the weight
\(-\rho'\) in \eqref{jet:heat-identity} has a positive lower
bound there. Choose \(s\) small to make the scale derivatives
small on the rescaled limit and then take \(j\) large for the
fixed \(s\). Equation \eqref{jet:heat-identity} gives
\[
 \max_{0\le i\le d}\int_{B_W}|\nabla v_j(X)[X-e_i]|^2\,\mathrm{d}X
 <\frac{\epsilon}{4d+1}.
\]
The test at \(e_0=0\) bounds the radial term. For \(i\ge1\),
\(\nabla v_j[e_i]=\nabla v_j[X]-\nabla v_j[X-e_i]\), so
\[
 \int_{B_W}|\nabla v_j[e_i]|^2\,\mathrm{d}X
 \le 2\int_{B_W}\bigl(|\nabla v_j[X]|^2+|\nabla v_j[X-e_i]|^2\bigr)\,\mathrm{d}X
 <\frac{4\epsilon}{4d+1}.
\]
Sum over the \(d\) basis vectors and add the radial term to obtain
\eqref{eq:flat-linear-energy}.

At each point satisfying \eqref{eq:flat-linear-energy}, called good
below, take arbitrarily small symmetric windows. Choose the radii
small enough that the lower density bound
in Lemma~\ref{lem:limit-concentration} gives
\(\mu(B_{s/10}(x))\ge c(s/10)^d\) at each center \(x\).
Select disjoint \(B_{s_i/10}(x_i)\) with fivefold dilates covering
all good points of \({S}\cap\overline B_1\). The density bounds
and disjointness give
\[
 \sum_i s_i^d\le 10^d c^{-1}\mu(B_{3/2})
 \le 10^d c^{-1}(3/2)^d E_0 .
\]
For the last inequality, use weak convergence of the energy measures
and the hard-ball bound of Definition~\ref{def:energy-ceiling}.
This makes \(C_{\rm pack}\) independent of \(W,\epsilon,r_*\).

\emph{The remaining concentration set.}
Almost every point of \({S}\cap\overline B_1\) is good, so a
finite subfamily leaves arbitrarily small \(\mathcal H^d\)-measure
uncovered. The remainder is compact. Its Hausdorff measure gives
an open ball cover with radii \(t_k<r_*\) and \(\sum_k t_k^d<\epsilon\).
The centers can be in the remainder, since recentering costs at
most a factor two in the radii. Compactness gives a finite subcover.

The part of \(\overline B_1\) outside both families is a compact
subset of \(B_{3/2}\setminus S\), where
Lemma~\ref{lem:limit-concentration} gives the smooth bounds.
\end{proof}

\subsection{Absorption at a fixed energy bound}
\label{subsec:cap-induction}

For \(0<E\le E_{\max}\), the two radius sums of
Proposition~\ref{prop:intro-cover} give descent to \(E-\kappa\) and
absorption at \(E\) for the truncated Hessian of maps in \(\mathcal C(E)\).
For a Sobolev map \(u\) on \(\Omega\), let \(\mathcal R(u)\) be
the open set of points near which \(u\) has a smooth representative.
Write \(\operatorname{Sing}(u)=\Omega\setminus\mathcal R(u)\) for
its \emph{singular set}.

\begin{definition}\label{def:truncated-hessian}
For \(H\ge1\), define the \emph{truncated Hessian bound} at ceiling \(E\) by
\[
 T_H(E)\coloneqq
 \sup_{u\in\mathcal C(E)}
 \int_{B_1\cap\mathcal R(u)}\min\{|\nabla^2 u|,H\}\,\mathrm{d}X .
\]
For each fixed \(H\), we have
\(0\le T_H(E)\le H\mathcal L^m(B_1)\).
\end{definition}

For \(u\in\mathcal C(E)\), take a center \(y\) and radius \(s\)
such that
\[
 0<s\le1,\quad B_{2s}(y)\subset B_2,\quad
 B_{R_*s}(y)\subset B_{R_*}.
\]
The map \(v(X)\coloneqq u(y+sX)\) belongs to \(\mathcal C(E)\).
Changing variables gives
\begin{equation}\label{eq:trunc-rescale}
 \begin{aligned}
 &\int_{B_s(y)\cap\mathcal R(u)}\min\{|\nabla^2 u|,H\}\,\mathrm{d}X=
 s^d\int_{B_1\cap\mathcal R(v)}
        \min\{|\nabla^2 v|,s^2 H\}\,\mathrm{d}X
 \le s^d T_H(E).
 \end{aligned}
\end{equation}
When \(v\in\mathcal C(E-\kappa)\), the last bound uses
\(T_H(E-\kappa)\).

\begin{lemma}\label{lem:global-trunc}
The truncations of Definition~\ref{def:truncated-hessian} satisfy
\[
 \sup_{H\ge1}T_H(E_{\max})\le C .
\]
Here \(C\) depends only on \(m,{N},E_0,E_{\max},\rho,R_*\).
\end{lemma}

\begin{proof}
Choose \(\zeta\) with \(C_{\rm pack}\zeta\le1/4\), where \(C_{\rm pack}\) is the packing
bound of Lemma~\ref{lem:symmetric-cover}, and fix the corresponding
decrement \(\kappa\) of Proposition~\ref{prop:intro-cover}.

\emph{Initial ceiling.}
Let \(E\le E_\dagger\) and \(u\in\mathcal C(E)\).
The heat ceiling gives \(\vartheta(x,1/4)\le E_\dagger\) for
\(x\in B_1\). By the heat comparison,
\(\theta(x,1/4)\le C_\rho E_\dagger<\epsilon_{\mathrm{reg}}\),
so small-energy regularity applies on smaller concentric balls. Cover \(B_1\) by
finitely many such balls to obtain
\(\sup_{B_1}|\nabla^2 u|\le C_{m,{N},\rho}\).

\emph{Estimate on one rescaled ball.}
Let \(W,\epsilon,\kappa\) be the parameters for \(\zeta>0\)
in Proposition~\ref{prop:intro-cover}. Let \(u\in\mathcal C(E)\) with
\(E_\dagger<E\le E_{\max}\), and assume \(x\in B_{5/4}\) and \(s>0\) satisfy
\begin{equation*}\tag{\ref*{eq:trunc-rescale}a}\label{eq:trunc-parent-radii}
 Ws<\frac34,\quad s\max\{(2+Q_\rho)W,R_*+1\}<R_*-\frac54 .
\end{equation*}
Assume \(v(Y)\coloneqq u(x+sY)\) satisfies
\eqref{eq:flat-linear-energy} for a \(d\)-plane \(L\).
Then, for \(H\ge1\),
\begin{equation}\label{eq:rescaled-truncated-bound}
 \begin{aligned}
 &\int_{B_{s/2}(x)\cap\mathcal R(u)}
    \min\{|\nabla^2 u|,H\}\,\mathrm{d}X\le s^d\left(C+CT_H(E-\kappa)
                 +\zeta T_H(E)\right).
 \end{aligned}
\end{equation}
The constants \(C\) in the estimate depend only on
\(m,{N},E_0,\rho,\zeta\) and are uniform in \(E,H\).
The bounds \eqref{eq:trunc-parent-radii} give
\(B_{(2+Q_\rho)Ws}(x)\subset B_{R_*}\), \(B_{Ws}(x)\subset B_2\),
and \(Ws<1\). Hence the hard-ball bound and heat ceiling for \(u\)
pass to \(v\) for \(q\in B_W\) and \(0<t\le W\).
Together with \eqref{eq:flat-linear-energy}, this gives
\eqref{eq:local-covering-data}. Apply Proposition~\ref{prop:intro-cover}.
A child \(B_\sigma(q)\) corresponds to \(B_{s\sigma}(x+sq)\)
in the original coordinates. Since \(|q|<1\) and \(\sigma<1\),
\eqref{eq:trunc-parent-radii} gives
\[
 B_{2s\sigma}(x+sq)\subset B_2,\quad
 B_{R_*s\sigma}(x+sq)\subset B_{R_*}.
\]
On \(B_{R_*}\) set \(\widetilde v(Y)=u(x+sq+s\sigma Y)\).
The domain inclusions give its hard-ball bound. For
\(y'\in B_2\) and \(0<t\le1\),
\[
 \vartheta(\widetilde v;y',t)=\vartheta(v;q+\sigma y',\sigma t).
\]
Here \(q+\sigma y'\in B_{2\sigma}(q)\) and \(\sigma t\le\sigma\),
so item~(2) of Proposition~\ref{prop:intro-cover} gives the lower
ceiling \(E-\kappa\) for these children. The two families therefore contribute
\(\le Cs^dT_H(E-\kappa)\) and
\(\le\zeta s^dT_H(E)\) by \eqref{eq:trunc-rescale}
and their radius sums.

The annular contribution is at most \(Cs^d\). All covering bounds
are uniform in \(a\), so take \(a\le H^{-1/2}\). The remainder costs
at most \(CHa^2s^{d+2}\le Cs^d\), proving
\eqref{eq:rescaled-truncated-bound}.

\emph{Induction step.} For \(E_\dagger<E\le E_{\max}\), assume
\(\sup_{H\ge1}T_H(E-\kappa)\le C_-\).
If the bound fails, choose \(H_j\to\infty\) with
\(T_{H_j}(E)\to\infty\). By Definition~\ref{def:truncated-hessian},
there are \(u_j\in\mathcal C(E)\) with
\[
 \int_{B_1\cap\mathcal R(u_j)}\min\{|\nabla^2 u_j|,H_j\}\,\mathrm{d}X
 \ge T_{H_j}(E)-1.
\]
Use the radius \(W\) from Proposition~\ref{prop:intro-cover} and decrease
its threshold \(\epsilon\) to be less than \(1/4\). Choose \(r_*>0\)
so that \eqref{eq:trunc-parent-radii} holds at \(s=r_*\), then
apply Lemma~\ref{lem:symmetric-cover}. Summing
\eqref{eq:rescaled-truncated-bound} over its symmetric balls bounds
their total contribution by
\[
 C C_{\rm pack}+C C_{\rm pack} T_{H_j}(E-\kappa)+C_{\rm pack}\zeta T_{H_j}(E).
\]
By \eqref{eq:trunc-rescale}, the exceptional contribution is bounded by
\(\epsilon T_{H_j}(E)\). Lemma~\ref{lem:symmetric-cover} gives
\(\sup_K|\nabla^2 u_j|\le C_{K,\mu,m,{N}}\) on the compact set
\(K\) outside both families. Since \(C_{\rm pack}\zeta+\epsilon\le1/2\), we have
\[
 T_{H_j}(E)-1\le C+C C_{\rm pack} T_{H_j}(E-\kappa)+\frac{1}{2}T_{H_j}(E).
\]
The regular-region bound in \(C\) may depend on the chosen sequence
and its limiting measure. It is independent of \(j\).
The assumed bound \(T_{H_j}(E-\kappa)\le C_-\) therefore gives
\[
 T_{H_j}(E)\le 2(1+C+C C_{\rm pack} C_-).
\]
This contradicts \(T_{H_j}(E)\to\infty\).

Thus the bound passes from \(E-\kappa\) to \(E\).
The same \(\kappa\) works at each step. Monotonicity in the ceiling
and at most \(\lceil(E_{\max}-E_\dagger)/\kappa\rceil\) steps give
the stated bound.
\end{proof}

\begin{proof}[Proof of Theorem~\ref{thm:main}]
Normalize to \(R=1\), \(a=0\), and write
\(\int_{B_2}|\nabla u|^2\le\Lambda\).
Cover \(B_1\) by finitely many balls \(B_\lambda(x_i)\) of fixed radius
whose \(2R_*\)-enlargements stay in \(B_{3/2}\).
Set \(v_i(Y)\coloneqq u(x_i+\lambda Y)\) on \(B_{R_*}\).
For its hard-ball tests, the original centers lie in \(B_{3/2}\)
and the radii are \(<1/2\). Comparing by monotonicity at radius
\(1/2\) gives \(\theta(v_i;q,t)\le2^d\Lambda\).
Thus \(v_i\in\mathcal C(E_{\max})\) for
\(E_0\ge2^d\Lambda\) and
\eqref{eq:global-heat-ceiling}.
Lemma~\ref{lem:global-trunc} and monotone convergence give
\[
 \int_{B_\lambda(x_i)\cap\mathcal R(u)}|\nabla^2 u|\,\mathrm{d}X
 =\lambda^d\int_{B_1\cap\mathcal R(v_i)}|\nabla^2 v_i|\,\mathrm{d}Y
 \le C\lambda^d.
\]
Summing over this finite cover gives the \(L^1\) estimate on
\(B_1\cap\mathcal R(u)\), with constant depending only on \(m,N,\Lambda\).
By B\'ethuel's partial regularity
theorem, \(\mathcal H^d(B_1\cap\operatorname{Sing}(u))=0\) \cite{Bethuel}.
Set \(G=B_1\cap\mathcal R(u)\). To identify the distributional Hessian,
fix \(\varphi\in C_c^\infty(B_1)\). Cover
\((B_1\setminus G)\cap\operatorname{supp}\varphi\) by finitely
many balls \(B_{r_i}(x_i)\) with
\[
 \max_i r_i\to0,\quad \sum_i r_i^d\to0 .
\]
Fix a smooth \(0\le\chi\le1\), equal to one on \(B_1\) and
supported in \(B_2\).
Set \(\zeta(X)\coloneqq\max_i\chi((X-x_i)/r_i)\).
Choose the doubled balls inside \(B_1\), and set \(\zeta=0\)
if the cover is empty. Almost everywhere, the gradient of the
maximum is the gradient of a maximizing cutoff. Hence
\[
 \mathcal L^m(\operatorname{supp}\zeta)\le C(\max_i r_i)^2\sum_i r_i^d\to0,
 \quad \|D\zeta\|_{L^2(B_1)}^2\le C\sum_i r_i^{m-2}\to0.
\]
The Lipschitz test \((1-\zeta)\varphi\) has compact support in \(G\).
Approximate it in \(W^{1,2}\) by smooth tests supported in a
compact subset of \(G\). Integration by parts gives
\[
 -\int_{B_1}\partial_i u\,\partial_j((1-\zeta)\varphi)\,\mathrm{d}X
 =\int_G (1-\zeta)\varphi\,\partial_j\partial_i u\,\mathrm{d}X .
\]
The term with \(\partial_j\zeta\) is bounded by
\(\|\varphi\|_{L^\infty(B_1)}\|\nabla u\|_{L^2(B_1)}\|D\zeta\|_{L^2(B_1)}\)
and tends to zero. The remaining terms converge by integrability
and the vanishing volume of the cutoff support. This gives the
distributional identity.
The energy bound and compactness of \({N}\) give
\(u,\nabla u\in L^1(B_1)\). Rescaling proves the theorem.
\end{proof}

\section*{Acknowledgments}
We thank Professors Fanghua Lin and Zhifei Zhang for their helpful suggestions.
This work was partially supported by the National Key R\&D Program of China
under Grant No.~2023YFA1008801 and by the National Natural Science
Foundation of China under Grant No.~12271476.

\section*{AI use declaration}
We used ChatGPT (GPT-6.2, including Astra and Sol) to help develop and
check arguments, revise the exposition, verify references, and draw
schematic figures. We take responsibility for the mathematical content
and the references.

\section*{Note added.}
While revising this manuscript, we learned of two preprints, one by
Guo and Xiang (arXiv:2612.09906) and the other by Li
(arXiv:2612.13666), both of which establish the interior \(W^{2,1}\)
estimate for stationary harmonic maps into general closed targets.
Our approach is described in detail in the introduction.
\bibliographystyle{plain}
\bibliography{stationary-hessian}
\end{document}